\documentclass[11pt,a4paper]{amsart}
\usepackage[T1]{fontenc}
\usepackage[utf8]{inputenc}
\usepackage{lmodern,microtype}
\usepackage{amsmath,amssymb,amsthm,mathtools,mathrsfs}
\usepackage{booktabs,tabularx,array}
\usepackage{tikz}
\usetikzlibrary{arrows.meta}
\definecolor{rootshort}{RGB}{28,94,145}
\definecolor{rootmid}{RGB}{45,117,99}
\definecolor{rootlong}{RGB}{159,91,28}
\tikzset{rd/.style={line width=.55pt},rootdot/.style={circle,draw,fill=white,inner sep=1.25pt},
  rshort/.style={circle,draw=rootshort,fill=rootshort,inner sep=1.45pt},
  rmid/.style={rectangle,draw=rootmid,fill=rootmid,inner sep=1.45pt},
  rlong/.style={circle,draw=rootlong,fill=rootlong,inner sep=1.3pt}}
\usepackage[a4paper,margin=29mm]{geometry}
\usepackage[hidelinks]{hyperref}
\hypersetup{pdftitle={Killing tensors and moment-image normalization for classical and exceptional symmetric spaces},pdfauthor={Tillmann Jentsch}}
\newtheorem{theorem}{Theorem}[section]
\newtheorem{lemma}[theorem]{Lemma}
\newtheorem{proposition}[theorem]{Proposition}
\newtheorem{corollary}[theorem]{Corollary}
\theoremstyle{definition}
\theoremstyle{remark}\newtheorem{remark}[theorem]{Remark}
\newcommand{\C}{\mathbb C}

\newcommand{\R}{\mathbb R}
\newcommand{\K}{\mathcal K}
\newcommand{\g}{\mathfrak g}
\newcommand{\uf}{\mathfrak u}
\newcommand{\hf}{\mathfrak h}
\newcommand{\m}{\mathfrak m}
\newcommand{\af}{\mathfrak a}
\newcommand{\Ad}{\operatorname{Ad}}
\newcommand{\Spec}{\operatorname{Spec}}
\newcommand{\Frac}{\operatorname{Frac}}
\newcommand{\Cent}{\operatorname{Cent}}
\newcommand{\Sym}{\operatorname{Sym}}
\newcommand{\Spin}{\operatorname{Spin}}
\newcommand{\Nor}{\operatorname{Nor}}
\newcommand{\im}{\operatorname{im}}

\title[Killing tensors and moment-image normalization]{Killing tensors and moment-image normalization\\for classical and exceptional symmetric spaces}
\author{Tillmann Jentsch}
\date{30 November 2026}
\ExplSyntaxOn
\newcommand{\suppref}[1]{[\group_begin: \bool_set_true:N \l_tmpa_bool \clist_map_inline:nn {#1} {\bool_if:NF \l_tmpa_bool {,\space} \bool_set_false:N \l_tmpa_bool \hyperlink{proof-supp-##1}{##1}}\group_end:]}
\ExplSyntaxOff
\begin{document}

\begin{abstract}
We study the graded algebra of Killing tensors on simply connected Riemannian symmetric
spaces. For the compact models considered here, we identify the complexified Killing
algebra with the normalization of the moment algebra in its own function field. The proof
combines Knop's Poisson commutant theorem with a proof of geometric integrality of the
generic moment-map fibre based on Bulois's orbit identity. We describe the moment images
and determine generators for the classical and exceptional models in the classification,
drawing on Broer's results on decomposition varieties in several cases. Cartan duality
transfers the normalization and generator results to the simply connected noncompact
duals. We give explicit formulas for the three hidden exceptional generators on both the
compact models and their noncompact duals. Together with the de Rham decomposition, the
tensor-product theorem gives the graded Killing algebra for products of compact,
noncompact, and Euclidean factors. We also determine which simply connected Riemannian
symmetric spaces have top-slot spanning in every degree.
\end{abstract}
\maketitle
\tableofcontents

\section{Introduction}\label{sec:intro}
Killing vector fields give linear first integrals of geodesic flow. Their products generate
the moment algebra \(\mathcal{D}\), the coordinate ring of the reduced closure of the complex moment
image. For the compact symmetric pairs considered here, Theorem~\ref{thm:main} identifies
the complexified graded Killing tensor algebra with the normalization of \(\mathcal{D}\) in its own
function field. The proof combines Knop's integrality theorem for the Poisson commutant
with a description of the original geometric generic moment fibre.

The classification in Section~\ref{sec:generator-summary} lists the generators
and their hypotheses for each family. Section~\ref{sec:topslot} studies the span
of the translates of the top slot, including the Weyl criterion and the first
defect for compact group type. The normalization describes all polynomial
Killing integrals and identifies the additional generators over the Noether algebra.

References labelled \textup{[S1]} etc. link to Appendix~\ref{sec:electronic-proof-guide}. Data and code are listed on the arXiv ancillary-files page for this version.

\section{The original moment map and its coordinate rings}
\label{sec:setting}
We fix the symmetric pair and the cotangent moment map before passing to its image algebra.

Let $U$ be a connected compact semisimple Lie group, $\theta$ an
involution, and
\begin{equation}\label{eq:global}
 (U^\theta)^\circ\subseteq K\subseteq U^\theta.
\end{equation}
Give $M=U/K$ the normal metric induced by an $\Ad(U)$-invariant
positive definite inner product $Q$ on $\uf$.  We first choose an
\emph{involution-compatible ambient representative} of this same
quotient metric.  Write $Q^{\vee}$ for the inverse positive form
on $\uf^*$.  Set
\begin{equation}\label{eq:r62-theta-cometric}
 \widehat Q^{\vee}(\lambda,\eta)
 =\frac12\bigl(Q^{\vee}(\lambda,\eta)
 +Q^{\vee}(\theta^*\lambda,\theta^*\eta)\bigr),
 \qquad \widehat Q=(\widehat Q^{\vee})^{-1}.
\end{equation}
The average is positive, invariant under both $U$ and $\theta$, and has the same restriction as $Q^\vee$ to $\operatorname{ann}(\mathfrak k_{\R})$, on which $\theta^*=-1$. It therefore induces the original quotient cometric. We henceforth write $Q$ for $\widehat Q$; the symmetric decomposition is then orthogonal. For the standard exceptional pairs the negative Killing form already has this property.
Let
\[
 \uf=\mathfrak k_{\R}\oplus\m_{\R},\qquad
 \g=\hf\oplus\m
\]
be the real and complex symmetric decompositions.  Write $G$ and
$H$ for the algebraic complexifications of the actual compact groups
$U$ and $K$, and $X=G/H$.  The group $H$ is reductive, hence $X$ is
smooth affine by Matsushima's criterion~\cite{Arzhantsev2008}.
We use the fixed invariant pairing to identify cotangent fibres with
$\m$, so that
\begin{equation}\label{eq:mu}
 Z=T^*X\simeq G\times_H\m,\qquad
 \mu([g,v])=\Ad(g)v\in\g\simeq\g^*.
\end{equation}
In particular, $\mu$ is always the \emph{original vector-valued}
moment map.
Set
\begin{equation}\label{eq:rings}
 \begin{gathered}
 \mathcal{B}=\C[Z],\qquad \mathcal{A}=\mathcal{B}^G,\qquad F=\Frac(\mathcal{B}),\\
 \mathcal{D}=\mu^*\C[\g^*]\subseteq\mathcal{B},\qquad k=\Frac(\mathcal{D}),\qquad
 \mathcal{N}=\overline{\mathcal{D}}^{\,k}.
 \end{gathered}
\end{equation}
Thus $Y=\Spec \mathcal{D}$ is the reduced image closure in $\g^*$, and $\mathcal{B}$ is normal by smoothness of $Z$.
Consequently $\mathcal{D}\subseteq\mathcal{N}\subseteq\mathcal{B}$.
We reserve $\mathcal{A},\mathcal{B},\mathcal{D},\mathcal{N}$ throughout for these four algebras of the symmetric pair under consideration.
For the twelve standard examples below, the global convention is
$U$ simply connected, $K=U^\theta$ the actual full fixed subgroup,
and the metric induced by the negative Killing form.  The action is the
full symmetric transvection action, possibly with finite central kernel;
using only the isotropy Lie algebra would not fix this convention.
The cotangent-fibre dilation gives all relevant algebras their natural
nonnegative grading.  We write
\[
 \K^\bullet(M)=\bigoplus_{d\ge0}\K^d(M),
\]
where $\K^d(M)$ denotes smooth symmetric Killing tensors of degree
$d$, interpreted as homogeneous fibre-polynomial first integrals of
the geodesic Hamiltonian.  Multiplication of these integrals makes the
direct sum a graded algebra.

\begin{theorem}[Uniform normalization theorem]\label{thm:main}
For every compact normal symmetric pair satisfying
\eqref{eq:global}, with the full action and moment map
\eqref{eq:mu}, there is a natural equality of graded complex algebras
\begin{equation}\label{eq:main}
 \boxed{
 \K^\bullet(M)\otimes_{\R}\C
 =\Cent_{\{\, ,\,\}}(\mathcal{A},\mathcal{B})
 =\mathcal{N}.}
\end{equation}
The last term means the ordinary normalization of $\mathcal{D}$
\emph{inside $k=\Frac(\mathcal{D})$}.
Thus every polynomial Killing integral satisfies a monic
polynomial relation over the Noether momenta, and every
rational function of those momenta satisfying such a relation
extends to a polynomial Killing integral on the cotangent bundle.
In particular, the full complex Killing algebra is normal,
finitely generated, and finite over $\mathcal{D}$.
\end{theorem}

Define also the \emph{real Noether algebra}
$\mathcal{D}_{\R}\subset\K^\bullet(M)$ as the real polynomial algebra
in the moment components $\langle\mu_\R,\xi\rangle$
for $\xi\in\uf$ (taken modulo their actual polynomial relations).
Then $\mathcal{D}_{\R}\otimes_{\R}\C=\mathcal{D}$.  In
Corollary~\ref{cor:real-normalization} we strengthen
\eqref{eq:main} to the intrinsically real assertion
\[
 \K^\bullet(M)=\overline{\mathcal{D}_{\R}}^{\,\Frac(\mathcal{D}_{\R})}.
\]

\section{The Knop--Bulois normalization theorem}
\label{sec:proof}
The proof has two complementary ingredients. The dynamics on maximal flats identifies the Killing algebra with a Poisson centralizer, to which Knop's finiteness theorem applies. Bulois's orbit identity, supplemented by a tangent-space computation, then shows that the finite extension takes place in the original moment function field. Write $C=\Cent_{\{\,,\,\}}(\mathcal{A},\mathcal{B})$ for this centralizer.

\subsection*{Killing tensors as regular fibre-polynomial functions}
\begin{lemma}\label{lem:algebraize}
Restriction to the compact real form identifies smooth homogeneous
Killing integrals with a graded subalgebra of regular fibre-polynomial
functions on $Z=T^*X$.  Every compact Killing integral of fixed degree
has a unique such regular extension.
\end{lemma}
\begin{proof}
The principal symbol of the Killing operator $\operatorname{Kill}_d=\operatorname{sym}\nabla$ is symmetric multiplication by a nonzero covector, hence injective. By ellipticity of $\operatorname{Kill}_d^*\operatorname{Kill}_d$ and compactness, its kernel is a finite-dimensional $U$-module. Its complexification is an algebraic $G$-module, and evaluation at $o=eK$ is $H$-equivariant by Zariski density of $K$ in $H$. Thus
\[
 f_A([g,v])=(g^{-1}A)_o(v,\ldots,v)
\]
is a regular function on $G\times_H\m$ extending the Killing integral associated with $A$. Density of the real cotangent bundle gives uniqueness. Conversely, the restriction of a regular homogeneous first integral is a complex Killing tensor. The construction respects products and degrees.
\end{proof}

\subsection*{The full Poisson centralizer}
\begin{lemma}\label{lem:centralizer}
The regular extensions of compact homogeneous Killing integrals
constitute precisely $C=\Cent_{\{\,,\,\}}(\mathcal{B}^G,\mathcal{B})$.
\end{lemma}
\begin{proof}
First restrict a Killing integral $f$ to a compact maximal flat
$T\subseteq M$ with tangent space a maximal abelian subspace
$\af_{\R}\subseteq\m_{\R}$.  For a fixed $v\in\af_{\R}$ its
geodesic is $x\mapsto x+tv$.  Thus
\[
 (v\cdot\partial_x)f(x,v)=0.
\]
The restriction of $f$ is smooth and fibre-polynomial, so its
Fourier series in the periodic variable $x\in T$ has coefficients
$\widehat f_\ell(v)$ which are polynomials in $v$.  Each nonzero
frequency satisfies
\[
 \langle\ell,v\rangle\widehat f_\ell(v)=0
 \quad\hbox{for all }v\in\af_{\R}.
\]
It follows that $\widehat f_\ell=0$ for $\ell\ne0$. Thus $f$ is independent of the base point along each maximal flat at fixed velocity.

Now take $q\in \mathcal{A}=\mathcal{B}^G$.  Its restriction to the fibre over $o$
is an $H$-invariant polynomial on $\m$.  At a restricted-regular
$v\in\af$, $H$-invariance forces
\[
 \nabla_v q\perp[\hf,v],\qquad
 ([\hf,v])^\perp\cap\m=\mathfrak z_\m(v)=\af.
\]
The canonical symplectic form on $G\times_H\m$ at $[1,v]$ is
\[
 \omega((\xi,\eta),(\xi',\eta'))
 =\langle\eta',\xi\rangle-\langle\eta,\xi'\rangle,
 \quad\xi,\xi',\eta,\eta'\in\m.
\]
The potentially present bracket term vanishes because
$[\m,\m]\subseteq\hf$ and $v\perp\hf$.
The Hamiltonian vector field of $q$ is therefore, up to the
chosen sign convention for $\omega$,
$(\nabla_v q,0)$ at $[1,v]$.  Its base direction lies in
$\af$ and its fibre direction is zero.  It is exactly a tangent
direction to the maximal flat at fixed velocity.

The Fourier argument gives $\{f,q\}=0$ on the restricted-regular real locus, and hence on $Z$ by equivariance and density. Conversely the geodesic Hamiltonian $E(v)=\frac12\langle v,v\rangle$ belongs to $\mathcal{A}$, so every element of $C$ is a first integral. Its homogeneous components are first integrals separately, since the bracket with $E$ raises fibre degree by one. Lemma~\ref{lem:algebraize} completes the identification.
\end{proof}

\subsection*{Finiteness over the original moment image}
\begin{lemma}\label{lem:knop}
The Poisson centralizer $C$ is a finite, hence integral,
$\mathcal{D}$-algebra.
\end{lemma}
\begin{proof}
For the smooth affine homogeneous space $X$, Knop's canonical factorization is
\[
 T^*X\xrightarrow{\ \pi\ }M_X\xrightarrow{\ \nu\ }\g^*,
 \qquad \mu=\nu\circ\pi,
\]
with $\nu$ finite. His Poisson commutant theorem \cite[Lemma~9.3 and Theorem~9.4(a)]{Knop1994} gives
\[
 C=\Cent_{\{\,,\,\}}(\mathcal{B}^G,\mathcal{B})=\C[M_X].
\]
In particular the rational-invariant hypothesis used in the proof of the theorem holds by Lemma~9.3. The finiteness of $\nu$ now gives the assertion over $\mathcal{D}=\im(\mu^*)$.
\end{proof}

\subsection*{The geometrically integral generic fibre}
\begin{lemma}\label{lem:generic}
For the \emph{original} morphism $\mu:Z\to Y=\Spec \mathcal{D}$,
the geometric generic fibre is integral.  More precisely, for
every restricted-regular semisimple $s\in\af$, the scheme-theoretic
fibre is smooth, geometrically irreducible, and isomorphic
(noncanonically) to an algebraic torus of dimension
$r=\dim\af$.
\end{lemma}
\begin{proof}
Let $s\in\af$ be restricted-regular semisimple and $L=Z_G(s)$. Bulois's orbit identity \cite[Proposition~6.6]{Bulois2011} gives
\begin{equation}\label{eq:bulois}
 G\cdot s\cap\m=(G^\theta)^\circ\cdot s=H\cdot s.
\end{equation}
Indeed the central isogeny to the adjoint group preserves adjoint orbits and identifies the connected isotropy image with the subgroup in Bulois's statement; enlarging the isotropy within $G^\theta$ does not change the intersection. Every point $[g,v]$ of the fibre can therefore be represented with $v=s$ and $g\in L$. The homogeneous $L$-orbit of $[1,s]$ exhausts its geometric points, giving an isomorphism of reduced schemes
\begin{equation}\label{eq:fibre}
 (\mu^{-1}(s))_{\rm red}\simeq L/(L\cap H).
\end{equation}
The centralizer $L$ is connected reductive. Restricted regularity gives
\[
 \mathfrak l=\mathfrak z_\hf(s)\oplus\af,
 \qquad [\mathfrak l,\mathfrak l]\subseteq\hf.
\]
Hence $L^{\rm der}\subseteq H$, and the homogeneous quotient is a torus of dimension $r=\dim\af$.

To identify the full fibre, differentiate the original moment map at $[1,s]$:
\[
 d\mu_{[1,s]}(\xi,\eta)=[\xi,s]+\eta,
 \qquad (\xi,\eta)\in\m\oplus\m.
\]
Since the summands lie in $\hf$ and $\m$, respectively,
\[
 \ker d\mu_{[1,s]}=\mathfrak z_\m(s)\oplus\{0\}=\af\oplus\{0\}.
\]
The tangent dimension equals the dimension of the reduced fibre, so the local ring is regular. By transitivity this holds throughout the fibre, yielding
\begin{equation}\label{eq:generic-torus}
 \mu^{-1}(s)\simeq(\C^\times)^r.
\end{equation}

It remains to pass from these fibres to the geometric generic fibre. Compact polar conjugacy and Zariski density give $\overline{H\cdot\af}=\m$, hence $Y=\overline{G\cdot\af}$. The morphism $G\times\af_{\rm reg}\to Y$ is dominant and its constructible image contains a nonempty open set. Over an algebraic closure $\bar k$ of $k$, the geometric generic point thus has a lift $(g,s)$ with $s\in\af_{\rm reg}(\bar k)$. The orbit and tangent-space arguments above hold over algebraically closed fields of characteristic zero, giving
\begin{equation}\label{eq:geometric-generic-torus}
 Z\times_Y\operatorname{Spec}(\bar k)\simeq(\mathbb G_{m,\bar k})^r.
\end{equation}
This proves geometric integrality, without claiming that the generic fibre is split over $k$ itself.

\end{proof}

\begin{remark}[Invariant Hamiltonian fields along the moment fibre]
\label{rem:flow-span}
For restricted-regular $s\in\af$ the gradients of
$H$-invariant fibre polynomials span $\af$: polar Chevalley
restriction gives
$\C[\m]^H\simeq\C[\af]^{W_{\rm res}}$, and the
finite reflection quotient is etale away from its reflecting
hyperplanes.  Their Hamiltonian fields fill
$\ker d\mu_{[1,s]}=\af$.  Hence centralizing all of $\mathcal{A}$
forces a regular function to be constant on the connected
geometric generic fibre; this explains the function-field conclusion geometrically.
This differential observation does \emph{not} establish
integrality over $\mathcal{D}$, which is supplied by Knop.
\end{remark}

\subsection*{Restricted roots and the differential along the walls}
\label{sec:r138-root-wall}
The root system used here is the \emph{restricted} root system
$\Sigma$ on the Cartan subspace $\af$, rather than the ordinary root
system of $\g$. Use real restricted-root coordinates on the compact
Cartan subspace (suppressing the common factor $i$). For each
positive restricted root $\alpha$ put $m_\alpha=\dim\m_\alpha$, with
$\m_\alpha$ the tangent part of the pair of opposite root spaces.
The Cartan decomposition gives
\[
 \m=\af\oplus\bigoplus_{\alpha\in\Sigma^+}\m_\alpha,
 \qquad n=r+\sum_{\alpha\in\Sigma^+}m_\alpha.
\]
For $s\in\af$ the map $[s,-]$ takes $\m_\alpha$ isomorphically onto
its isotropy partner when $\alpha(s)\ne0$, and vanishes there when
$\alpha(s)=0$. In compatible fixed bases the individual blocks have
a scalar factor $\alpha(s)$ (up to nonzero constant factors).
The actual moment differential in Lemma~\ref{lem:generic} therefore
satisfies, including on the mirrors,
\begin{equation}\label{eq:r138-root-jump}
 \dim\ker d\mu_{[1,s]}=r+\sum_{\substack{\alpha\in\Sigma^+\\
                                     \alpha(s)=0}}m_\alpha.
\end{equation}
The determinant of the restricted orbit-direction block, with the
permanent kernel removed, is a nonzero constant times
$\prod_{\alpha\in\Sigma^+}\alpha(s)^{m_\alpha}$.
In particular the tangent dimension jump on a generic single mirror
$\ker\ell$ is the sum of the multiplicities of all positive roots
proportional to $\ell$. The roots $\ell$ and $2\ell$ contribute
separately to this sum, but give the same reflection hyperplane.

This calculation is useful in two different ways: it specifies the
regular locus used in the generic-fibre proof, and it identifies the
walls along which covariant restriction and extension must later
be checked. It is a statement about the tangent space of the actual
scheme fibre at $[1,s]$. In singular strata it is not by itself a
formula for the dimension of every fibre component, nor does it
establish normality of the image or a local-ring identification.
Those require the separate orbit and scheme arguments below.

\begin{corollary}[All actual semisimple moment fibres]
\label{cor:r138-semisimple-fibre}
For every $s\in\af$ the original fibre $\mu^{-1}(s)$ is smooth
and connected, and is isomorphic to $Z_G(s)/(Z_G(s)\cap H)$.
In particular its dimension is the right-hand side of
\eqref{eq:r138-root-jump}.
\end{corollary}
\begin{proof}
Bulois's orbit identity in \cite[Proposition~6.6]{Bulois2011}
holds for every semisimple element, not just a restricted-regular
one. As in \eqref{eq:fibre}, the reduced fibre is a single orbit
of $Z_G(s)$, with stabilizer $Z_G(s)\cap H$. The centralizer of
this semisimple Lie-algebra element is connected: it is the
centralizer of the torus obtained as the algebraic closure of its
one-parameter exponential, or equivalently the Levi defined by
its vanishing ordinary roots. Its Lie algebra has isotropy part
$\mathfrak z_\hf(s)$ and tangent part $\mathfrak z_\m(s)$.
The reduced homogeneous fibre therefore has dimension
$\dim\mathfrak z_\m(s)$, equal to the tangent dimension of the
actual fibre at $[1,s]$ by \eqref{eq:r138-root-jump}.
Its local ring is regular, and the centralizer action proves this
at every closed point. Over $\C$ the whole scheme fibre is thus
smooth and is its reduced homogeneous space. This proves the
claim; it is not a claim that the moment morphism is smooth or
flat in a neighbourhood of the fibre.
\end{proof}

\begin{proposition}[Codimension of the actual semisimple wall strata]
\label{prop:r138-wall-codim}
For an intersection $L\subset\af$ of restricted-root hyperplanes
let $L^\circ$ be the locus where precisely the roots vanishing
identically on $L$ are zero. Put
\[
 k=\operatorname{codim}_{\af} L,\qquad
 M_L=\sum_{\substack{\alpha\in\Sigma^+\\\alpha|_L=0}}m_\alpha.
\]
Then the constructible semisimple stratum $G\cdot L^\circ$ in
$Y$ has codimension $k+2M_L$. In particular a nonregular
semisimple wall stratum has codimension at least three in $Y$.
\end{proposition}
\begin{proof}
In the restricted-root decomposition of $\g$, the two root
spaces for $\pm\alpha$ each have dimension $m_\alpha$.
Consequently the dimension of the adjoint centralizer jumps from
its restricted-regular value by $2M_L$ on $L^\circ$. A
complex Cartan subalgebra of $\g$ containing $\af$ meets any
semisimple adjoint orbit in a finite ordinary Weyl orbit; hence
an adjoint orbit meets $L^\circ$ in at most finitely many points.
The fibres of the map $G\times L^\circ\to G\cdot L^\circ$ have
therefore the dimension of the indicated centralizer. Applying
this also to $\af_{\rm reg}$, whose saturation is dense in $Y$,
and subtracting dimensions gives $k+2M_L$. For a nonregular
stratum, $k\ge1$ and $M_L\ge1$.
\end{proof}

For a single generic mirror $k=1$. Its tangent jump in
\eqref{eq:r138-root-jump} is $M_L$, whereas its codimension in
the moment image is $1+2M_L$. This is a useful warning for
the $R_1$ proof: no codimension-one component of the complement
of the restricted-regular semisimple locus in $Y$ can be generically a
nonregular semisimple stratum. Indeed, all the semisimple points
of $Y$ are conjugate into $\af$: the image of $\af$ in the
ordinary adjoint quotient is closed (the quotient of an ordinary
Cartan subalgebra by its finite Weyl group is finite), and
semisimple orbits are separated by the quotient. Thus boundary
divisors, if present, must have nonsemisimple generic points.
The codimension estimate concerns the semisimple strata.
Normality along a boundary divisor requires a separate argument at its
generic point.

\subsection*{The normalization identity}
\begin{lemma}[Abstract Poisson-normalization lemma]
\label{lem:sandwich}
Let $B$ be a normal Poisson domain, $D\subseteq B$ a domain
with fraction field $k$, and $A\subseteq B$ a subalgebra with
$\{A,D\}=0$.  Suppose (a) the Poisson centralizer
$C=\Cent_{\{\,,\,\}}(A,B)$ is integral over $D$ and
(b) $k$ is algebraically closed in $F=\Frac B$.  Then
\[
 \boxed{C=\overline D^{\,k}}
\]
without any separate normality assumption on $C$.
\end{lemma}
\begin{proof}
For $c\in C$, integrality over $D$ makes $c$ algebraic
over $k$.  Since $c\in B\subseteq F$ and $k$ is algebraically
closed in $F$, we have $c\in k$; integrality now implies
$c\in\overline D^{\,k}$.  Hence $C\subseteq\overline D^{\,k}$.

Conversely, let $a\in\overline D^{\,k}$.  It belongs to
$k\subseteq F$ and is integral over $D$, therefore also integral
over $B$.  The integrally closed domain $B$ contains $a$.
Every Hamiltonian derivation $\{q,-\}$ with $q\in A$
annihilates $D$, hence by the quotient rule annihilates $k$:
\[
 \left\{q,\frac{u}{v}\right\}
 =\frac{v\{q,u\}-u\{q,v\}}{v^2}=0,
 \qquad u,v\in D,\ v\ne0.
\]
In particular $\{q,a\}=0$ for every $q\in A$ and
every $a\in\overline D^{\,k}$.  Thus
$\overline D^{\,k}\subseteq C$, proving equality.
\end{proof}

\begin{lemma}\label{lem:normalization}
For the symmetric cotangent data of Section~\ref{sec:setting},
the Poisson centralizer is the ordinary normalization
$C=\mathcal{N}$ inside $F=\Frac \mathcal{B}$.
\end{lemma}
\begin{proof}
By Lemma~\ref{lem:knop}, $C$ is integral over $\mathcal{D}$.
By Lemma~\ref{lem:generic}, the generic fibre of
$\mu:Z\to\Spec \mathcal{D}$ is geometrically integral.  Equivalently,
for the finitely generated characteristic-zero extension
$k\subseteq F$, the extension is regular, so $k$ is
algebraically closed in $F$.  We have already observed that
$\mathcal{B}$ is normal; moreover $\mathcal{D}$ consists of components of the
moment map, and all such components Poisson-commute with
$G$-invariants, giving $\{\mathcal{A},\mathcal{D}\}=0$.
All hypotheses of Lemma~\ref{lem:sandwich} hold.
\end{proof}

\begin{proof}[Proof of Theorem~\ref{thm:main}]
Lemma~\ref{lem:algebraize} identifies the compact homogeneous
Killing tensors with their regular complexified extensions.
Lemma~\ref{lem:centralizer} identifies those extensions with
$C$.  Lemmas~\ref{lem:knop} and \ref{lem:generic} provide the
two independent hypotheses of Lemma~\ref{lem:sandwich};
Lemma~\ref{lem:normalization} therefore yields
\[
 \K^\bullet(M)\otimes_\R\C
 =\Cent_{\{\,,\,\}}(\mathcal{A},\mathcal{B})
 =\mathcal{N}.
\]
Finiteness comes from Knop.  Normality of the full Killing
algebra is a \emph{consequence} of this identification, not an
extra geometric assumption on a separately proposed ring.
\end{proof}

\begin{corollary}[Real normalization of the Noether algebra]
\label{cor:real-normalization}
For every pair in Theorem~\ref{thm:main},
\begin{equation}\label{eq:real-normalization}
 \boxed{\quad\K^\bullet(M)
       =\overline{\mathcal{D}_{\R}}^{\,\Frac(\mathcal{D}_{\R})}\quad}
\end{equation}
as graded real algebras, where $\mathcal{D}_{\R}$ is the algebra generated
by the real linear momenta of the full compact transvection action.
In particular $\K^\bullet(M)$ is a finite normal algebra over
$\mathcal{D}_{\R}$, and all Killing tensors are Noether tensors precisely when
$\mathcal{D}_{\R}$ is normal.
\end{corollary}
\begin{proof}
Since $\mathcal{D}=\mathcal{D}_{\R}[i]$ is a domain, $\Frac \mathcal{D}=\Frac(\mathcal{D}_{\R})(i)$ and the fixed field of conjugation is $\Frac(\mathcal{D}_{\R})$. The conjugation-fixed elements of the complex normalization lie in this real field and are integral over $\mathcal{D}_{\R}$ by transitivity. Conversely, every element of the real field integral over $\mathcal{D}_{\R}$ belongs to the complex normalization and is fixed by conjugation. Finiteness descends along $\R\to\C$, and the grading is preserved.
\end{proof}

\begin{corollary}[One common Noether denominator in all degrees]
\label{cor:conductor}
There exists a nonzero homogeneous element $q\in \mathcal{D}_{\R}$ such that
\begin{equation}\label{eq:conductor}
 q\,\K^\bullet(M)\subseteq \mathcal{D}_{\R},
 \qquad
 \K^\bullet(M)[q^{-1}]=\mathcal{D}_{\R}[q^{-1}].
\end{equation}
Equivalently, the conductor ideal
$(\mathcal{D}_{\R}:\K^\bullet(M))$ is a nonzero homogeneous ideal.
\end{corollary}
\begin{proof}
By Corollary~\ref{cor:real-normalization}, the full Killing algebra
is a finite $\mathcal{D}_{\R}$-module with the same fraction field.
Choose finitely many homogeneous module generators $f_j$.
Each $f_j\in\Frac(\mathcal{D}_{\R})$ admits an expression
$f_j=a_j/b_j$ with homogeneous $a_j,b_j\in \mathcal{D}_{\R}$ and $b_j\ne0$.
To see the homogeneous choice, decompose any nonzero denominator
into its homogeneous components and compare the homogeneous terms
in $f_jb_j=a_j$; any nonzero denominator component gives a ratio.
The product $q=\prod_j b_j$ is nonzero and homogeneous, and it
clears all generators simultaneously.  Localizing this inclusion at
$q$ proves the asserted equality of localized algebras.
\end{proof}

The conductor has a direct interpretation in terms of Killing tensors.
Put $\mathcal{N}_{\R}=\K^\bullet(M)$ for the pairs under
consideration. Then
\[
 \mathfrak c_{\R}=(\mathcal{D}_{\R}:\mathcal{N}_{\R})=\operatorname{Ann}_{\mathcal{D}_{\R}}(\mathcal{N}_{\R}/\mathcal{D}_{\R}).
\]
Thus a Noether tensor belongs to the conductor precisely when its
symmetric product with every Killing tensor is again a Noether tensor.
Equivalently, the conductor annihilates the graded module of Killing
tensors modulo Noether tensors. The preceding corollary shows that a
single nonzero homogeneous Noether tensor can annihilate this entire
module, in all degrees. Determining the conductor explicitly refines
this existence statement.

\begin{corollary}[The Noether criterion]\label{cor:noether}
For an intrinsic normal symmetric model, all real Killing tensors are
polynomials in the real linear Noether momenta if and only if
$\mathcal{D}_{\R}$ is normal.  Equivalently, after complexification, the full
\emph{vector-valued} moment-image ring $\mathcal{D}$ is normal.
\end{corollary}
\begin{proof}
The real Noether algebra is $\mathcal{D}_{\R}$ by definition and the full
Killing algebra is its normalization by
Corollary~\ref{cor:real-normalization}.  The complex version is
Theorem~\ref{thm:main}; normality descends and ascends under the
finite etale field extension $\C/\R$.
\end{proof}

\section{The compact group-type symmetric spaces (Type II)}
\label{sec:group-type}
A compact Lie group with a bi-invariant metric is itself a symmetric
space.  This gives the first case in which we can see the whole story
without any abstract generators left unnamed.  A geodesic conserves
both its left and right momenta.  These momenta are related, because
they represent the same element of the Lie algebra up to conjugation.
The invariant polynomials detect exactly that relation.  Their common
level-set variety is normal, so in this case normalization adds
nothing.  Here is the calculation.

Let $K$ be a compact connected semisimple group equipped with
any bi-invariant metric $Q$. The involution on $K\times K$
interchanging its factors has full fixed subgroup
$\operatorname{diag}K$, and the quotient map
$[(a,b)]\mapsto ab^{-1}$ identifies the resulting normal
symmetric space with $K$. On the horizontal space
$(X,-X)$ the product metric $2Q\oplus2Q$ gives length
squared $4Q(X,X)$, equal to the length of $2X$ downstairs.
Thus it induces precisely $Q$, for every connected central
isogeny form of $K$.

Using left trivialization of $T^*K$ and $Q$ to identify
covectors, define $L=\operatorname{Ad}_hX$ and $R=X$.
The actual $K\times K$ moment is $(L,-R)$; the sign-adjusted
pair $(L,R)$ gives the same polynomial source algebra.
Let $G=K_{\C}$, $\mathfrak g=\operatorname{Lie}G$,
$\chi:\mathfrak g\to\mathfrak c=\mathfrak g//G$ the
adjoint quotient, and $p_1,\ldots,p_r$ a system of
homogeneous basic invariant polynomials of degrees $d_i$.
The Cartan subspace of the diagonal symmetric pair is
$\{(h,-h):h\in\mathfrak t\}$ for a Cartan subalgebra $\mathfrak t$.
Its restricted root system is the ordinary root system of $K$,
with every multiplicity equal to two: the two factors supply the
same restricted weights. Thus each simple compact group uses its
ordinary diagram in Figure~\ref{fig:r138-coxeter-atlas}, and the
scalar quotient is $\mathfrak t/W$.

\begin{lemma}[Normality of the full group-type moment image]
\label{lem:r64-typeii-image}
The sign-adjusted moment-image closure, with its reduced and
scheme-theoretic image structures, is the \emph{normal integral}
complete intersection
\[
 Y_{\rm lr}=\mathfrak g\times_{\mathfrak c}\mathfrak g
 =\operatorname{Spec}
 \frac{\C[\mathfrak g\oplus\mathfrak g]}
 {(p_i(L)-p_i(R):1\le i\le r)}.
\]
The sign change on the second factor identifies $Y_{\rm lr}$ with the
original moment image $Y$, and $\C[Y_{\rm lr}]$ with $\mathcal{D}$.
In particular the displayed ideal is prime and the
$r$ invariant differences form a regular sequence.
\end{lemma}
\begin{proof}
Kostant's adjoint quotient is flat with pure fibres of
dimension $\dim\mathfrak g-r$, and its regular locus
intersects each fibre in one adjoint orbit. The nonregular
locus in a semisimple Lie algebra has codimension three
\cite{Kostant1963,Veldkamp1972}. Hence $Y_{\rm lr}$ has pure
dimension $2\dim\mathfrak g-r$, the $r$ equations form a
complete intersection and $Y_{\rm lr}$ is Cohen--Macaulay.
The locus where both entries are regular is smooth by the
Jacobian criterion; its complement has codimension at least
three by flat base change. This open locus equals the image
of $G\times\mathfrak g_{\rm reg}$ under
$(g,X)\mapsto(\operatorname{Ad}_gX,X)$, so it is irreducible.
Purity of dimension implies that every component meets it;
therefore $Y_{\rm lr}$ is irreducible and generically reduced. Its
Cohen--Macaulay property gives reducedness and $S_2$;
regularity in codimension one gives $R_1$. Thus $Y_{\rm lr}$ is
normal and integral. Since the moment image lies in $Y_{\rm lr}$
and contains the dense regular-pair open, the equality holds
for the actual scheme-theoretic image ideal as well.
\end{proof}

\begin{theorem}[All-degree group-type classification]
\label{thm:r64-typeii}
For any such $K$, if $q_1,\ldots,q_r$ are the corresponding
real basic adjoint invariants, then
\begin{equation}\label{eq:r64-typeii-present}
 \K^\bullet(K)\cong
 \frac{\R[\mathfrak k\oplus\mathfrak k]}
 {(q_i(L)-q_i(R):1\le i\le r)}
 \quad\text{and}\quad
 \operatorname{Hilb}_{\K^\bullet(K)}(t)
 =\frac{\prod_{i=1}^r(1-t^{d_i})}
 {(1-t)^{2\dim K}}.
\end{equation}
In particular, all smooth Killing tensors are sums of
symmetric products of left- and right-invariant Killing
vector fields. These are the full defining relations, not
merely relations of a subalgebra.
\end{theorem}
\begin{proof}
We give the direct argument of the standalone group-type theorem
[\hyperlink{proof-supp-S49}{S49}, Theorems~2.4 and~2.6]; it does not use
Theorem~\ref{thm:main}. The trivial group has only constants. Write
$A=\C[\g]$, $C=A^G$, $R_{\rm lr}=A\otimes_C A$ and
$\mathcal{B}=\C[G]\otimes A$ in the left trivialization. Put
$\delta F(h,X)=\left.\frac{d}{dt}\right|_{0}F(h\exp(tX),X)$.
We claim that the sign-adjusted moment pullback identifies $R_{\rm lr}$
with $\mathcal{D}=\ker\delta$ in $\mathcal{B}$.

Let $V=\g_{\rm reg}$, $Y_{\rm lr}=\Spec R_{\rm lr}$ and $Y_{\rm lr}^\circ=V\times_{\Spec C}V$.
Kostant's freeness and pure fibre dimension imply that $Y_{\rm lr}$ is pure
of dimension $2\dim\g-\operatorname{rank}\g$; the invariant differences
form a regular sequence. Thus $R_{\rm lr}$ is Cohen--Macaulay. The complement
of $Y_{\rm lr}^\circ$ has codimension at least three by flat base change of the
nonregular locus. Local cohomology in degrees zero and one with this
support vanishes by depth, so
$R_{\rm lr}\simeq\Gamma(Y_{\rm lr}^\circ,\mathcal O)$. This does not use normality of $Y_{\rm lr}$.
The regular transporter $q:G\times V\to Y_{\rm lr}^\circ$ and the full regular
centralizer $I_V\to V$ are smooth, with $q$ surjective
\cite[Corollary~3.3.6 and proof of Proposition~3.3.9]{MR147Riche}.
These statements apply to the actual connected isogeny form.

For $F\in\ker\delta$, choose a maximal torus $T$ with Lie algebra
$\mathfrak t$. Set $\Psi(h,a,Y)=F(ha^{-1},\Ad_aY)$ for
$(h,a,Y)\in G\times G\times\mathfrak t$. Its finite right-$T$ weight
expansion in $h$ satisfies $d\lambda(Y)\Psi_\lambda=0$ for each
character $\lambda$. The coordinate ring is a domain, and in
characteristic zero the differential of a nontrivial character is
nonzero. Thus only weight zero survives. It follows that
$F(hc,X)=F(h,X)$ on the regular semisimple centralizer. That open is
dense in the smooth full regular centralizer (smoothness gives an open
map to $V$ and reducedness); the identity therefore holds on
$G\times I_V$ as an equality of regular functions, including after
arbitrary base change. The transporter fibre product is isomorphic to
$(G\times V)\times_V I_V$, by $(h,h',X)\mapsto(h,X,h^{-1}h')$.
The identity is precisely the equality of the two descent pullbacks.
Faithfully flat descent gives a unique $f^\circ\in\Gamma(Y_{\rm lr}^\circ,\mathcal O)$;
the depth isomorphism extends it uniquely to $f\in R_{\rm lr}$. Equality of the
pullbacks on dense $G\times V$ gives equality on $G\times\g$.
Conversely each moment polynomial is killed by $\delta$, and a class
in $R_{\rm lr}$ with zero pullback vanishes by the same descent and extension.
This proves the claim, respecting the grading because moment pullback
commutes with scalar dilation in $X$.

For clarity the smooth-to-algebraic comparison in this direct proof
uses finite jets rather than any global normalization assumption.
For bidegree $(k,p)$ prolonged symbols set
$e=\sum_i v_i\partial_{x_i}$ and $f=\sum_i x_i\partial_{v_i}$.
For the Fischer inner product $e^*=f$, so $eP=0$ implies
$(p-k)\|P\|^2=\|fP\|^2$; no symbol kernel remains for $k>p$.
The differentiated equation therefore expresses the $(p+1)$st
derivatives of a solution in terms of its $p$-jet by a left inverse.
The resulting linear jet ODE along paths gives uniqueness and
finite-dimensionality. The left translation representation on the
space of degree-$p$ solutions is continuous by injective jet evaluation,
and extends algebraically to $G$ by the compact representation theorem
(also used in Lemma~\ref{lem:algebraize}). If $S$ is a complexified
solution and $\pi(a)S=(L_{a^{-1}})^*S$, its regular extension is
$F_S(h,X)=E(\pi_G(h^{-1})S)(X)$, where $E$ evaluates on repeated
vectors at the identity. It is homogeneous of degree $p$ in $X$.
Geodesics for the chosen bi-invariant metric are $h\exp(tX)$, so
$\delta F_S=0$ by compact real density. The algebraic claim gives its
unique moment class. Conversely every moment polynomial gives a
smooth Killing tensor by polarization. Compact conjugation preserves
both the moment and invariant-difference ideal; real descent by
faithful scalar extension proves the real graded statement. Central
deck translations preserve both moment families, so no simply connected
restriction is needed. Finally the regular sequence gives the stated
Hilbert series. Lemma~\ref{lem:r64-typeii-image} is compatible with
this proof, but normality is not an additional generation hypothesis.
\end{proof}

\begin{center}
\begin{tabular}{@{}lrl@{}}\toprule
Group type & Degree-one generators & Defining relation degrees \\\midrule
$G_2$ & $28$ & $2,6$\\
$F_4$ & $104$ & $2,6,8,12$\\
$E_6$ & $156$ & $2,5,6,8,9,12$\\
$E_7$ & $266$ & $2,6,8,10,12,14,18$\\
$E_8$ & $496$ & $2,8,12,14,18,20,24,30$\\\bottomrule
\end{tabular}
\end{center}
If $R_{\rm act}=-R$ denotes the actual second action
moment, the equations read
$q_i(L)-(-1)^{d_i}q_i(R_{\rm act})=0$.
Thus the degree-five and degree-nine $E_6$ relations have
\emph{plus} signs in the actual right-action convention.
All constructions use the full compact group form; no
simply-connected replacement is made silently.

\begin{remark}[The multi-factor bi-invariant metric convention]
\label{rem:r65-bi-invariant-product}
The direct group-type proof already works for every positive
bi-invariant form on the compact semisimple Lie algebra: in velocity
coordinates the flow is always $h\exp(tX)$, and the chosen form
identifies $\mathfrak k$ with $\mathfrak k^*$ equivariantly.
Thus the left--right moment presentation is independent of the
positive scalar on each simple ideal, while the actual
velocity--covector identification uses that scalar. The common
Poisson-centralizer theorem gives a compatible description in its
symmetric metric scope; it is not an additional prerequisite for
Theorem~\ref{thm:r64-typeii}.
\end{remark}

\section{Classical symmetric spaces}
\label{sec:classical-bridge}

The group-type case reduces to the adjoint quotient. For the classical spaces of Type I, the corresponding image equations reflect the structure of the isotropy representation: determinantal rank bounds, paired spectra, and, in the quaternionic case, an orientation distinction that produces additional generators. We start with the familiar matrix models before treating their boundary strata.

\subsection*{The classical compact groups: the Type-II answer in coordinates}
A compact group $K$ with a bi-invariant metric is a symmetric space
$(K\times K)/\operatorname{diag}K$.  We have already proved in
Theorem~\ref{thm:r64-typeii} that the algebra of all Killing tensors
is generated by the left and right momenta.  The defining relations say that both momenta have the same point
of the adjoint quotient. On the regular locus this is the same
adjoint orbit; at singular values equality of invariants is weaker.

For the classical simple groups this can be read directly from the
characteristic polynomial.  In the table below $r$ denotes the rank
of the compact group, and the listed numbers are the degrees of a
basic set of adjoint-invariant polynomials 
\cite{Helgason2001,KraftCIT}.
\begin{center}
\small
\begin{tabular}{@{}ll@{}}\toprule
Classical group & Degrees of fundamental adjoint invariants\\\midrule
$SU(r+1)$, type $A_r$ & $2,3,\ldots,r+1$\\
$SO(2r+1)$, type $B_r$ & $2,4,\ldots,2r$\\
$Sp(r)$, type $C_r$ & $2,4,\ldots,2r$\\
$SO(2r)$, type $D_r$ & $2,4,\ldots,2r-2,r$\\\bottomrule
\end{tabular}
\end{center}
The last entry includes the Pfaffian of degree $r$; when $r$ is
even, its degree can coincide with one of the other degrees.
If $L$ and $R_{\rm act}$ denote the actual left and right action
momenta, the relation associated with a homogeneous invariant $q_d$
is
\[
               q_d(L)-(-1)^d q_d(R_{\rm act})=0.
\]
The sign follows from the fact that the actual right moment is the
negative of the right-trivialized momentum; it is not a convention we
are free to change after writing the formulas.  Thus the classical
Type-II result is already an explicit all-degree presentation.  It
does \emph{not} assert that an arbitrary quotient $U/K$ built from a
classical group has the same presentation.

\subsection*{Seven families of non-group-type spaces}
We now let $U/K$ be a compact irreducible symmetric quotient rather
than a compact group in disguise.  Apart from low-rank coincidences,
Cartan's classical list has the following seven families
\cite{Helgason2001}:
\begin{center}
\small
\setlength{\tabcolsep}{5pt}
\begin{tabular}{@{}lll@{}}\toprule
Family & Compact symmetric space & Symmetric rank\\\midrule
$\mathrm{AI}$ & $SU(m)/SO(m)$ & $m-1$\\
$\mathrm{AII}$ & $SU(2m)/Sp(m)$ & $m-1$\\
$\mathrm{AIII}$ & $SU(p+q)/S(U(p)\times U(q))$ & $\min(p,q)$\\
$\mathrm{BDI}$ & $SO(p+q)/(SO(p)\times SO(q))$ & $\min(p,q)$\\
$\mathrm{CI}$ & $Sp(m)/U(m)$ & $m$\\
$\mathrm{CII}$ & $Sp(p+q)/(Sp(p)\times Sp(q))$ & $\min(p,q)$\\
$\mathrm{DIII}$ & $SO(2m)/U(m)$ & $\lfloor m/2\rfloor$\\\bottomrule
\end{tabular}
\end{center}
The following restricted-root data use $p\le q$, $d=q-p$ in
the Grassmannian families. In types $B,C,BC,D$ we write $b$ for the
multiplicity of $e_i\pm e_j$, $a$ for that of $e_i$, and $c$ for
that of $2e_i$; a zero means absent roots. In $A_{m-1}$ we use
$e_i-e_j$ on the trace-zero subspace. Root systems and multiplicities
are in the compact-dual convention of \cite{Helgason2001}; see also
\cite[Table 1]{R138BiquardDelcroix} for the rank-two cases.
\begin{center}
\small
\begin{tabular}{@{}lll@{}}
\toprule
Family & $\Sigma$ & multiplicities\\\midrule
AI & $A_{m-1}$ & $1$\\
AII & $A_{m-1}$ & $4$\\
AIII & $C_p$ ($d=0$), $BC_p$ ($d>0$) & $(b,a,c)=(2,2d,1)$\\
BDI & $D_p$ ($d=0$), $B_p$ ($d>0$) & $(1,d,0)$\\
CI & $C_m$ & $(1,0,1)$\\
CII & $C_p$ ($d=0$), $BC_p$ ($d>0$) & $(4,4d,3)$\\
DIII & $C_r$ ($m=2r$), $BC_r$ ($m=2r+1$) & $(4,4(m-2r),1)$\\
\bottomrule
\end{tabular}
\end{center}
In rank one ignore empty two-index root families; use the usual
low-rank identifications (the flat $SO(2)$ case is separate).
For group type the restricted root system is the ordinary system of
the simple factor, with multiplicity two. In the signed-permutation
families the two possible types of generic mirror are $s_i=0$ and
$s_i=\pm s_j$. Equation~\eqref{eq:r138-root-jump} gives their
respective tangent jumps $a+c$ and $b$, whenever those mirrors occur.
This is why zero-primary and collision-primary comparisons below
have different sizes even when their reflection groups agree.

Here and below we fix the actual moment morphism, not just the abstract
Lie algebra. An equivariant finite homogeneous Riemannian covering
with the same transvection Lie algebra leaves the reduced ordinary
moment image unchanged: its differential identifies tangent and
cotangent spaces and is surjective on the total cotangent bundle.
A changed embedding, involution, orientation branch, or arbitrary
locally symmetric quotient is not covered by this observation.

The rank-one members of AIII and BDI are complex projective spaces and spheres. AI, CI and balanced BDI have full moment image. For the remaining families we must identify the image equations and prove normality of their ring, or determine its normalization. The quaternionic projective spaces already exhibit hidden quadratic tensors; the CII normalization below explains their origin. The family-level results retain the hypotheses and qualifications in their individual statements.

\subsection*{Why normality is worth checking}
\begin{lemma}[Normality passes to a ring of invariants]
\label{lem:r110n-invariants-normal}
Let a group $H$ act by automorphisms on a normal domain $P$.
Then $P^H$ is normal in its own fraction field.
\end{lemma}
\begin{proof}
Take $f\in\operatorname{Frac}(P^H)$ integral over $P^H$.
Its monic equation is also an equation over $P$, so the normality
of $P$ puts $f$ in $P$.  But $f$ is a quotient of invariant
elements; hence $f$ is invariant and belongs to $P^H$.
\end{proof}

We shall apply the lemma to familiar matrix invariant rings.  The
standard First Fundamental Theorems for $SL_2$ and $GL_2$ identify
\emph{which} polynomials generate these rings; the elementary lemma
then supplies their normality \cite{Sturmfels2008,KraftCIT}.  This
separates a classical invariant-theory input from the additional
geometry of the moment map.

\subsection*{Round spheres: all angular momenta, in every degree}
On the round sphere $S^{m-1}\subset\mathbb R^m$ the momentum for a
rotation in the $(i,j)$-plane is
\[
           L_{ij}=x_ip_j-x_jp_i.
\]
As a single bivector this reads $L=x\wedge p$.  The point of this
notation is that $L$ has rank at most two, no matter how large $m$
becomes.  Consequently the momenta obey the Pluecker relations
\begin{equation}\label{eq:r110n-pluecker}
 L_{ij}L_{k\ell}-L_{ik}L_{j\ell}+L_{i\ell}L_{jk}=0
 \qquad(i<j<k<\ell).
\end{equation}
There is more to say: these are \emph{all} the defining equations,
and the resulting moment image is normal.

\begin{theorem}[The complete moment algebra of a round sphere]
\label{thm:r110n-sphere}
For $m\ge3$, take the round normal symmetric metric on
$S^{m-1}=SO(m)/SO(m-1)$.  Its complex original Noether algebra is
\[
 \mathcal{D}_{S^{m-1}}\cong
 \frac{\mathbb C[L_{ij}:1\le i<j\le m]}
      {(L_{ij}L_{k\ell}-L_{ik}L_{j\ell}+L_{i\ell}L_{jk})_{i<j<k<\ell}}.
\]
The ring is normal.  Hence, by Theorem~\ref{thm:main}, every
polynomial Killing tensor on the round sphere is a sum of symmetric
products of Killing fields.
\end{theorem}
\begin{proof}
After complexification the cotangent space is described by
$\langle x,x\rangle=1$ and $\langle x,p\rangle=0$.
Its moment map is $(x,p)\mapsto x\wedge p$.  Every nonzero
decomposable bivector whose two-plane contains a nonisotropic
vector can be written in this form: normalize that vector to length
one and subtract from the second vector its component along the
first.  Such planes form a nonempty dense open subset of the cone
of decomposable bivectors.  Thus the closure of the \emph{original}
moment image is precisely the Pluecker cone.

Consider now a generic $2\times m$ matrix with rows $(u_i)$ and
$(v_i)$.  Its $2\times2$ minors are the same expressions
$u_iv_j-u_jv_i$.  The $SL_2$ First and Second Fundamental Theorems
identify the ring of these minors with the Pluecker coordinate ring
and assert that \eqref{eq:r110n-pluecker} generates its ideal
\cite[\S3.2]{Sturmfels2008}.  This coordinate ring is therefore
\[
        \mathbb C[\operatorname{Mat}_{2\times m}]^{SL_2}.
\]
The ambient polynomial ring is normal, so
Lemma~\ref{lem:r110n-invariants-normal} proves normality of the
Noether ring.  The uniform normalization theorem now gives
$\mathcal K^\bullet(S^{m-1})_{\mathbb C}=\mathcal{D}_{S^{m-1}}$.
Real conjugation gives the assertion for real Killing tensors.
\end{proof}

For $S^2$ the three components of angular momentum are algebraically
independent; for $S^3$ the six components satisfy one quadratic
Pluecker equation.  Thus \emph{no hidden Killing tensors} does not
mean \emph{no relations among Noether integrals}.  This is the first
place where the ring viewpoint explains a familiar geometric fact
more precisely than simply counting Killing fields.

\subsection*{A second complete family: complex projective spaces}
The complex projective space $\mathbb{CP}^{m-1}$ has the symmetric
presentation $SU(m)/S(U(1)\times U(m-1))$.  Its tangent space at the
base point complexifies to the matrices
\[
  X=\begin{pmatrix}0&a\\b&0_{m-1}\end{pmatrix},
  \qquad a\in\operatorname{Mat}_{1\times(m-1)}(\mathbb C),
  \quad b\in\operatorname{Mat}_{(m-1)\times1}(\mathbb C).
\]
Such a matrix has trace zero and rank at most two.  These two
conditions, unlike a mere eigenvalue calculation, actually describe
the \emph{whole closure} of the moment image.

\begin{theorem}[The complete moment algebra of $\mathbb{CP}^{m-1}$]
\label{thm:r110n-cpn}
Let $m\ge2$, and equip $\mathbb{CP}^{m-1}$ with its normal
Fubini--Study metric.  In $\mathfrak{sl}_m(\mathbb C)$ let $I_3(X)$
denote the ideal generated by the $3\times3$ minors of the generic
matrix $X$.  Then the original complex moment-image ring is
\[
 \mathcal{D}_{\mathbb{CP}^{m-1}}
   \cong \mathbb C[\mathfrak{sl}_m]/I_3(X).
\]
It is normal, and the full Killing-tensor algebra in every degree
is generated by the linear Noether momenta.  When $m=3$ this is
the familiar hypersurface $\det X=0$ inside $\mathfrak{sl}_3$.
\end{theorem}
\begin{proof}
We first identify the image without assuming its normality.  The
matrix above has rank at most two.  Conversely, take a rank-two
trace-zero matrix $X$ with $\operatorname{tr}(X^2)\ne0$.  Its only
nonzero eigenvalues are $\lambda,-\lambda$; the remaining zero
eigenvalues are semisimple because the geometric and algebraic
multiplicities of zero both equal $m-2$.  It is therefore conjugate
under $SL_m$ to a matrix of the displayed off-diagonal form.  These
matrices form a dense open subset of the trace-free rank-at-most-two
variety: that variety is irreducible, as we now see from a matrix
factorization.  Thus its closure is exactly the original image
closure.

Let $P$ be the polynomial ring on the entries of two independent
matrices $U\in\operatorname{Mat}_{m\times2}$ and
$V\in\operatorname{Mat}_{2\times m}$.  The group $GL_2$ acts by
$U\mapsto Uh^{-1}$ and $V\mapsto hV$.  The matrix $UV$ is invariant,
and the $GL_2$ First Fundamental Theorem identifies
\[
          P^{GL_2}\cong
          \mathbb C[X_{ij}]/I_3(X)
\]
\cite[\S2]{KraftCIT}.  The trace condition is the invariant
quadratic polynomial $f=\operatorname{tr}(UV)$.
The hypersurface $P/(f)$ is normal: $f$ is a nondegenerate quadratic
form in $4m$ variables, and its singular locus is just the origin,
of codimension at least two.  It is also irreducible.  In
characteristic zero, taking $GL_2$-invariants is an exact functor;
because $f$ is invariant and a nonzerodivisor,
\[
 (P/(f))^{GL_2}\cong P^{GL_2}/(f)
       \cong \mathbb C[\mathfrak{sl}_m]/I_3(X).
\]
In particular the trace-free determinantal variety is irreducible,
and Lemma~\ref{lem:r110n-invariants-normal} makes its coordinate
ring normal.  Finally Theorem~\ref{thm:main} identifies that ring
with the complex Killing algebra, and real conjugation returns the
real tensor statement.  This agrees with Eastwood's independent
all-rank theorem \cite{EastwoodCP2023}.
\end{proof}

At this point two important sources of intuition agree.  The round
sphere gives the Pluecker cone, while complex projective space gives
a trace-free determinantal variety.  Both have singularities, but
both coordinate rings are normal.  A singular moment image need not
carry any additional hidden Killing tensor.

\subsection*{An immediate maximal-rank consequence}
There is another way for a classical image to be normal: it can fill
the entire Lie algebra.  This happens whenever the symmetric rank
of $U/K$ equals the ordinary rank of $U$.

\begin{proposition}[Classical maximal-rank cases]
\label{prop:r110n-maxrank}
Under the global and metric hypotheses of Theorem~\ref{thm:main},
all Killing tensors are Noether-generated on the classical families
AI and CI, and on the BDI subfamilies with $|p-q|\le1$ in the
semisimple range.
\end{proposition}
\begin{proof}
When the symmetric rank equals the rank of $G$, a maximal abelian
subspace $\mathfrak a\subset\mathfrak p$ is an ordinary Cartan
subalgebra of $\mathfrak g$.  Its $G$-conjugates contain a dense set
of regular semisimple elements of $\mathfrak g$.  Thus the original
moment-image closure is $\mathfrak g$, and
$\mathcal{D}=\mathbb C[\mathfrak g^*]$ is a polynomial ring, hence normal.
Apply Theorem~\ref{thm:main}.  The equal-rank assertion follows
from the table: AI has symmetric rank $m-1=\operatorname{rk}SU(m)$,
CI has rank $m=\operatorname{rk}Sp(m)$, and BDI has rank
$\min(p,q)=\lfloor(p+q)/2\rfloor$ precisely in the indicated
balanced cases (apart from the usual low-dimensional coincidences).
\end{proof}

The sphere theorem is not redundant here: most spheres have symmetric
rank one but their rotation groups have rank larger than one.  Their
normality came from the Pluecker invariant ring, not the equal-rank
shortcut.

\subsection*{Spectral equations for the Grassmannians}
For a general complex Grassmannian
$SU(p+q)/S(U(p)\times U(q))$, with $p\le q$, the complex tangent
space is represented by
\[
 X=\begin{pmatrix}0&A\\ B&0\end{pmatrix},
 \qquad A\in\operatorname{Mat}_{p\times q}(\mathbb C),
 \quad B\in\operatorname{Mat}_{q\times p}(\mathbb C).
\]
A determinant calculation, valid over the polynomial ring in the
entries of $A,B$, gives
\begin{equation}\label{eq:r110n-aiii-charpoly}
 \det(tI_{p+q}-X)=t^{q-p}\det(t^2I_p-AB).
\end{equation}
In particular $\operatorname{rank}X\le2p$ and every odd-degree
adjoint trace invariant vanishes on the moment image.  Formula
\eqref{eq:r110n-aiii-charpoly} is a \emph{necessary} family of
moment relations.  For $p>1$ it is not, without further argument,
a complete set of equations for the entire moment image.

For the real Grassmannian $SO(p+q)/(SO(p)\times SO(q))$ the
corresponding skew-symmetric tangent block has the form
\[
 X=\begin{pmatrix}0&A\\-A^t&0\end{pmatrix},
 \qquad
 \det(tI_{p+q}-X)=t^{q-p}\det(t^2I_p+AA^t).
\]
Again the rank bound is $2p$, but the transpose constraint changes
the determinantal geometry.  The analogous symplectic and
orthogonal constraints in AII, CII and DIII likewise deserve their
own moment-image analysis.  A block-matrix identity is a first step,
not an all-degree classification.

\subsection*{AIII: the actual determinantal image and its transverse rings}
\label{sec:r114-aiii}
We use an actual rank-chart argument for the standard connected complex AIII pair. The main theorem of this
paper is applied to the compact normal symmetric metric, not to a
finite noncentral quotient or a deformed metric.

The geometry explains why the two restrictions on a moment value
are inseparable: its nonzero eigenvalues come in opposite pairs,
and the excess dimension of the larger tangent block contributes
zero eigenvalues. At maximal matrix rank one can remember the image
subspace and express the endomorphism as a square matrix on that
subspace plus unconstrained rectangular entries. The entire
normality problem then reduces there to an elementary slice of the
adjoint quotient of a general linear algebra. Smaller-rank strata
are controlled by a dimension estimate; the determinantal
Cohen--Macaulay theorem supplies the missing depth at them. Thus no
normalization is substituted for the actual image ring. The
transverse computations below also explain exactly which part of
this picture is, and which part is not, a Bulois null-fibre model.

\begin{proposition}[The reduced moment image in type AIII]
\label{prop:r114-aiii}
Let $1\le p\le q$, $N=p+q$, $k=2p$, $d=q-p$, and
$G=SL_N(\mathbb C)$, $H=S(GL_p\times GL_q)$. With the trace
pairing identifying the dual Lie algebra with the Lie algebra,
write $Y$ for the closure of the original cotangent moment image
of $G/H$. Write
$\det(tI_N-A)=t^N+c_1(A)t^{N-1}+\cdots+c_N(A)$.
In the affine space $\operatorname{Mat}_N$, one has the prime ideal
and normal coordinate ring
\begin{equation}\label{eq:r114-aiii-ring}
 I(Y)=\bigl(I_{k+1},c_1,c_3,\ldots,c_{k-1}\bigr),\qquad
 \mathbb C[Y]=\frac{\mathbb C[\operatorname{Mat}_N]}
 {\bigl(I_{k+1},c_1,c_3,\ldots,c_{k-1}\bigr)}.
\end{equation}
Here $I_{k+1}$ is the generic minor ideal (zero if $k=N$).
The ring is Cohen--Macaulay and regular in codimension one,
$\dim Y=4pq-p$, and its normalization conductor is the unit ideal.
Consequently all Killing tensors of the compact standard AIII space
are generated in degree one, by the direct compact descent \suppref{S53}.
\end{proposition}
\begin{proof}
We use the generic determinantal theorem of Hochster--Eagon
\cite{R114HochsterEagon}: the ring of the rank-at-most-$k$ locus
$D_k\subset\operatorname{Mat}_N$ is a Cohen--Macaulay domain
of dimension $k(2N-k)$. This is the only determinantal depth
input. All the subsequent spectral equations are imposed on this
ring, not on an abstract normal replacement.

For each integer $s\ge1$, let $Z_s$ be the scheme in
$\operatorname{Mat}_s$ obtained by imposing all odd-indexed
characteristic coefficients $c_1,c_3,\ldots$ up to $s$.
There are $e_s=\lceil s/2\rceil$ such equations. For fixed
characteristic polynomial the Jordan classification gives finitely
many conjugacy orbits; the centralizer dimension is at least $s$,
with equality for a cyclic matrix (one Jordan block for each
eigenvalue). More explicitly, the contribution of an eigenvalue
with block sizes $b_i$ is $\sum_{i,j}\min(b_i,b_j)$, by the
homomorphism spaces between the corresponding cyclic
$\mathbb C[t]$-modules. Its excess over $\sum_i b_i$ is at least
two if there are at least two blocks. Thus the orbit dimensions
are at most $s^2-s$, and at most $s^2-s-2$ for noncyclic
matrices. Since the allowed coefficient space is an affine space
of dimension $\lfloor s/2\rfloor$, the dimension of $Z_s$ is
at most $s^2-e_s$. Equality follows by taking characteristic
polynomials with distinct roots, which exist also for odd $s$
(the extra root is zero), and their cyclic conjugacy classes.
The same counting bounds the noncyclic locus by $s^2-e_s-2$
(or it is empty). These dimension bounds can be seen directly
by stratifying the coefficient space by multiplicity pattern
and using the fibre dimension theorem for the finitely many
Jordan types on each stratum.

In a polynomial ring the $e_s$ homogeneous equations of height
$e_s$ form a regular sequence: extend them to a homogeneous
system of parameters, use Cohen--Macaulayness at the homogeneous
maximal ideal, and localize. Homogeneous associated primes ensure
that this tests regularity of the sequence globally. Thus $Z_s$
is a pure-dimensional Cohen--Macaulay complete intersection.
Over the proper discriminant in its coefficient space, the
same orbit count bounds the dimension by $s^2-e_s-1$; for $s=1$
this exceptional locus is empty. The distinct-root open subset
is irreducible, parametrized surjectively by conjugation of the
diagonal entries $z_1,-z_1,\ldots,z_{\lfloor s/2\rfloor},-z_{\lfloor s/2\rfloor}$
with an additional zero if $s$ is odd. Hence every component
meets a single irreducible open subset and $Z_s$ is irreducible.
At any cyclic matrix all characteristic coefficients have
independent differentials: put the matrix in companion form,
and vary its last column, in which the coefficients are
independent affine coordinates. The Jacobian criterion therefore
makes $Z_s$ smooth at every cyclic point. Generic smoothness
and the absence of embedded primes make the defining ideal
prime. The noncyclic bound gives $R_1$, and the complete
intersection gives $S_2$. In particular $Z_s$ is normal.
Set $Z_0$ to a point, with $e_0=0$.

We next identify the scheme on a rank chart. Choose a coordinate
$s$-plane $U_0$ with complement $W_0$, and choose $s$ columns
whose top $s\times s$ minor is invertible. On this open chart
of $D_s$ the image is the graph of a unique matrix
$P:U_0\to W_0$. Indeed the rank equations, by elimination
using that invertible minor, say precisely that each bottom
row is the corresponding linear combination of the top rows.
Consequently the matrix is
\[
 A=\begin{pmatrix}D&E\\PD&PE\end{pmatrix},\qquad
 \begin{pmatrix}I&0\\-P&I\end{pmatrix}A
 \begin{pmatrix}I&0\\P&I\end{pmatrix}
 =\begin{pmatrix}B&E\\0&0\end{pmatrix},\quad B=D+EP.
\]
Conversely $D=B-EP$ reconstructs the original entries. The
minor condition is an open condition on $(P,B,E)$; these are
mutually inverse ring maps on the corresponding localizations.
In particular $\det(tI_N-A)=t^{N-s}\det(tI_s-B)$ holds in the
coordinate ring of the chart. Thus on the rank-$s$ stratum the
odd spectral equations up to $k-1$ impose exactly the odd
coefficients of $B$ up to $s$, whenever $s\le k$ and $k$ is even.
For $s=k$ this is an isomorphism of schemes, not just a bijection
of points, on the indicated open charts of the proposed image.
At lower rank it is a dimension calculation on the reduced
stratum, not a claim about the transverse scheme there.

Let $J$ be the ideal on the right side of
\eqref{eq:r114-aiii-ring}. The preceding chart description bounds
the dimension of its rank-$s$ stratum by
\[
 m(s)=2s(N-s)+s^2-e_s=s(2N-s)-\lceil s/2\rceil.
\]
For $s=k$ equality holds, since the open chart with invertible
$B$ and distinct paired roots is nonempty. If $k<N$, the numbers
$m(s)$ strictly increase for $0\le s\le k$; moreover
$m(k)-m(k-1)=2(N-k)+1\ge3$. Thus $J/I_{k+1}$ has height $p$.
As above, its $p$ homogeneous generators form a regular sequence
in the determinantal Cohen--Macaulay ring, using a homogeneous
system of parameters. Its quotient is Cohen--Macaulay and pure
of dimension $m(k)=4pq-p$. All components meet rank $k$.
The rank-$k$ locus is irreducible: it is the surjective image
under conjugation of the irreducible open subset of
$GL_N\times Z_k\times\operatorname{Mat}_{k\times(N-k)}$
where the row matrix $[B\ E]$ has full rank, using the block
matrix above. In the rank charts it is smooth where $B$ is
cyclic, in particular on a nonempty dense open subset. This
proves irreducibility and generic reducedness of the entire
quotient; since it has no embedded primes, $J$ is prime.
The noncyclic rank-$k$ locus has codimension at least two by
the same charts and the estimate on $Z_k$, while the lower-rank
locus has codimension at least three. Hence $R_1$ and $S_2$ hold
on the entire ring. When $k=N$ the proposed ring is simply the
already proved normal complete intersection $Z_N$; no assertion
that lower rank has codimension at least three is used in that
case.

Finally $T^*(G/H)=G\times^H\mathfrak p$ and the actual moment
map is $[g,x]\mapsto\operatorname{Ad}(g)x$. The rectangular block
identity above implies every generator of $J$ vanishes there.
Conversely the dense rank-$k$ open locus with distinct nonzero
paired eigenvalues and a semisimple zero eigenspace consists of
conjugates of elements of $\mathfrak p$: on each pair choose the
sum and difference of its two eigenvectors as the two graded
lines, and put the entire $d$-dimensional zero eigenspace into
the larger block. A $GL_N$ conjugating matrix can be rescaled
to determinant one. This open locus is dense in the rank charts
because $B$ is generically invertible with distinct roots; its
invertibility makes the zero block semisimple in the original
matrix. It is also dense when $k=N$. Therefore the closure of
the actual moment image is precisely $V(J)$. Since $J$ is prime
and the source is reduced, this also identifies the
scheme-theoretic image ideal. Serre's criterion proves normality
of this actual ring, not of its normalization. The conductor
is consequently the whole ring. The final Killing assertion is
the application of Theorem~\ref{thm:main} to this pair.
\end{proof}

\paragraph{The generic fibre and the little Weyl group.}
There is a direct check of the generic geometry in the preceding
proof. The homogeneous space parametrizes involutions $J_0$ with
$J_0^2=1$ and eigenvalue multiplicities $(p,q)$, and the cotangent
source is the vector bundle of matrices $A$ anticommuting with
$J_0$. This is the associated-bundle construction itself, since
for the reference involution the anticommuting space is
$\mathfrak p$. On a generic paired semisimple moment value,
anticommutation forces $J_0$ to exchange the two lines of each
nonzero eigenvalue pair. Its two off-diagonal entries have
product one, and on the zero eigenspace $J_0=-I_d$ by the
prescribed multiplicities. These are equations of the scheme:
the off-block entries are eliminated by invertible eigenvalue
sums, and on the zero block the involution scheme splits by
rank of the idempotent $(1+J_0)/2$, whose rank-zero component
is a point. Thus the geometric generic fibre is a torus of
dimension $p$, by the same calculation over an algebraic
closure of the function field. The centralizer in $SL_N$ of
the generic value has dimension $2p+d^2-1$, and its intersection
with $H$ has dimension $p+d^2-1$ (also valid for $d=0$, with
finite components of the determinant equation allowed).
The invariant coordinates on the polar subspace are the
 elementary symmetric polynomials in the $z_i^2$. Indeed the
restriction of the ambient $c_{2i}$ gives these coordinates
up to sign and any invariant on the image is determined on
the dense polar saturation. Permutations of the $p$ pairs
and sign changes are realized in $H$; thus the polar quotient
and the quotient of this normal moment image have the same
coordinate ring. In the Knop factorization of the common
theorem, the finite normal factor is now the original image
itself, and its invariant base is this polar quotient. This
identifies the signed-permutation little Weyl group in the
standard AIII model (restricted roots of type $C_p$ for $d=0$
and $BC_p$ for $d>0$).

\paragraph{Actual completed local rings at the two kinds of mirror.}
We give the local comparison explicitly at a generic semisimple
point of each mirror in the polar arrangement, not just an
analogy with a stable locally free representation. For a
semisimple matrix $S$, split the matrix algebra into its
block-diagonal centralizer and the off-block space $L$.
The map $(T,Z)\mapsto (1+T)(S+Z)(1+T)^{-1}$, with $T\in L$
and $Z$ block diagonal near zero, has differential
$(T,Z)\mapsto[T,S]+Z$ at the origin, an isomorphism. The
formal inverse function theorem therefore identifies the
completed ambient local rings. Conjugation-invariance of $J$
means that in this identification the true defining ideal is
just the ideal pulled back to the block-diagonal slice,
with independent formal orbit variables. Factorization of the
monic characteristic polynomial into its distinct eigenvalue
clusters is unique over the completed local base, by Hensel's
lemma (the factors are pairwise coprime modulo the maximal
ideal). Thus opposite nonzero clusters must have opposite
characteristic factors; the cluster at zero must have the
prescribed even polynomial times $t^d$. This argument works
in the completed quotient ring itself, and conversely these
cluster identities imply the original coefficient equations.

At the zero mirror $z_1=0$, the other $p-1$ pairs are simple
and nonzero. Their blocks are invertible, so the minors in
$J$ reduce, by the Schur complement for the invertible blocks,
to the rank-at-most-two minors of the $(d+2)$-dimensional zero
block. Its characteristic polynomial is then divisible by
$t^d$ as an identity modulo the minors. Evenness of the
remaining quadratic is exactly the trace-zero equation.
The other eigenvalue pairs contribute $p-1$ free parameters.
Hence the actual completed image ring is a power series ring
in orbit variables and these $p-1$ parameters over the
completion at zero of the rank-at-most-two trace-zero matrix
ring of size $d+2$. This is precisely the AIII$(1,d+1)$
image ring, not a guessed model.

For the balanced case $d=0$ that residual ring is the smooth
ring $\mathbb C[\mathfrak{sl}_2]$. The residual involution
has $1+1$ graded dimensions and effective torus action on
the two off-diagonal coordinates, with opposite weights. It
is stable and locally free on the open set where both
coordinates are nonzero. The null scheme of its cotangent
representation, in trace-dual coordinates $(x,y),(u,v)$,
is exactly $xv-yu=0$ (the equation of the commutator).
This is the rank-one stable locally free theta model of
Bulois \cite{R114Bulois2017}; its quotient by the torus has
coordinate ring
\[
 \mathbb C[a,b,c]/(ac-b^2),\qquad
 a=xy,\ b=xv=yu,\ c=uv.
\]
Indeed the four products of opposite-weight coordinates
generate the invariant ring with the rank-one determinant
relation; taking the invariant quotient identifies the two
middle products. This is isomorphic to the zero fibre of
the quadratic invariant on the actual residual image:
write a traceless matrix as
$\left(\begin{smallmatrix}b&a\\-c&-b\end{smallmatrix}\right)$,
whose determinant is $ac-b^2$. The last polar coefficient $c_{2p}$ on the slice is a unit
times the determinant of the zero block, because all remaining
pairs are invertible. Thus, on this mirror, there
is a genuine scheme identification with the \emph{special
fibre} of the transverse invariant, and with the Bulois
\emph{reduction}, not with the full image ring. At the origin
the null scheme before taking the quotient $xv-yu=0$ has
embedding dimension four and dimension three, whereas the
actual transverse image has embedding dimension and dimension
three. Even after adding equal smooth variables their completed
rings cannot be isomorphic. The reduction has dimension two;
it likewise is not the full three-dimensional image. Normality
of a Bulois null scheme therefore does not by itself establish
normality of this image. For $d>0$ the residual effective
AIII$(1,d+1)$ action has generic stabilizer dimension $d^2$;
the stable locally free hypothesis does not hold.

For $p\ge2$, at a nonzero pair-collision mirror $z_1=z_2\ne0$ (the
$z_1=-z_2$ case is equivalent under the Weyl group), the two
opposite clusters have size two, all other nonzero clusters
are simple, and the $d$-dimensional zero block is forced to
be zero by the rank minors, scheme-theoretically, because
the other blocks are invertible of total size $k$. The two
size-two matrices must have equal characteristic polynomials
after changing the sign of the second. Write these sign-adjusted
matrices as $hI+U$ and $hI+V$ with $U,V$ traceless; the
cluster equations are exactly equality of trace (already
used) and $\det U=\det V$. The actual completed ring is
therefore a formal smooth factor over
\[
 \widehat{\mathbb C[\mathfrak{sl}_2\oplus\mathfrak{sl}_2]
 /(\det U-\det V)}_{(0,0)}.
\]
The hypersurface is the nondegenerate quadratic cone in six
variables, with singular locus only its vertex, so is normal
by $R_1$ and $S_2$. Its residual theta representation is the
adjoint representation of the diagonal group on the
anti-diagonal algebra, effectively $PGL_2$ acting on
$\mathfrak{sl}_2$. It is not locally free, since the regular
semisimple stabilizer is one-dimensional. No application of
a stable locally free null-fibre theorem is asserted there.
These two transverse identifications concern the actual
local rings at semisimple mirror points. The proof of the
proposition, including the cyclic-Jacobian estimates, already
covers \emph{all} height-one points, including nonsemisimple
points above the mirror divisors and every other divisor.
The branch divisor of the invariant quotient is not the
singular locus of the image; the global determinantal depth
argument is what supplies $S_2$ away from these charts as well.

The AIII family assertion is subject to independent verification of the stated determinantal and local-ring arguments.

\begin{proposition}[The nonimage locus of the AIII moment map]
\label{prop:r131-aiii-raw-codimension}
Let $Y$ be the normal AIII moment-image closure of
\eqref{eq:r114-aiii-ring}, and set $r=\min(p,q)\geq1$ and
$d=|p-q|$.  The ordinary cotangent moment map is surjective
onto $Y$ exactly in the rank-one cases $(r,d)=(1,0)$ and
$(1,1)$.  In every other case its constructible nonimage locus
has closure of codimension exactly three in $Y$.
\end{proposition}
\begin{proof}
A matrix in the original image has an involution $J$ with
$J^2=1$, $JA=-AJ$, and eigenspace dimensions $p,q$.
For a nonzero eigenvalue $\lambda$, the involution matches the
$\lambda$- and $-\lambda$-primary Jordan chains.  For the nilpotent zero-primary part, take homogeneous Jordan chains for the two eigenspaces of $J$: the filtration by kernels and images of powers of $A$ is graded, and homogeneous representatives of the successive top-of-chain quotients give a Jordan basis by the usual Jordan construction. On each such chain $J$ alternates signs; an even chain contributes
zero to $\operatorname{tr}J$, while each odd chain contributes
$+1$ or $-1$.  Conversely, matching the nonzero chains and
assigning starting signs to the zero chains constructs $J$.
The necessary parity of the trace is automatic because the
number of odd zero chains is congruent to the zero-primary
dimension modulo two.  Thus the exact image criterion is
\[
 \nu_{\lambda}=\nu_{-\lambda}\quad(\lambda\ne0),
 \qquad o(\nu_0)\geq d,
\]
where $o$ counts odd Jordan blocks, with multiplicity.

Stratify $Y$ by its distinct nonzero eigenvalue pairs
$\pm\lambda_i$, $1\leq i\leq s$, with multiplicities $m_i$
on each side; put $a=r-\sum_i m_i\geq0$.  The partitions
$\alpha_i,\beta_i$ of the $\lambda_i$- and $-\lambda_i$-primary
spaces each have size $m_i$.  The zero-primary partition $\gamma$
has size $d+2a$ and length $\ell(\gamma)\geq d$ (the latter
condition is exactly the rank bound on $Y$).  Set
$c(\tau)=\sum_{j\geq1}(\tau'_j)^2$, with $c(\varnothing)=0$.
The minimal centralizer for this spectral pattern is attained
at $\alpha_i=\beta_i=(m_i)$ and at
$\gamma=(2a+1,1^{d-1})$ if $d>0$, or $\gamma=(2a)$ if
$d=0,a>0$.  It has dimension
$2\sum_i m_i+d^2+2a=2r+d^2$; for $d=a=0$ the zero block
is empty.  Indeed $c(\tau)\geq |\tau|$, with equality for a
single chain.  For $\gamma$, its first column has height
$\ell\geq d$ and
\[
 c(\gamma)\geq \ell^2+(d+2a-\ell)\geq d^2+2a,
\]
where, when $d=0$, one uses $\ell\geq1$ if $a>0$.
Equality is attained only by the specified maximal partition.
All strict centralizer excesses are even, since
$c(\tau)\equiv|\tau|\pmod2$.

There are $s$ free, distinct nonzero eigenvalue-pair
parameters.  Since the generic image has dimension
$N^2-(2r+d^2)+r$ for $N=p+q$, the codimension of the
corresponding Jordan stratum is exactly
\begin{equation}\label{eq:r131-aiii-stratum-codim}
 (r-s)+\sum_{i=1}^s
 \bigl(c(\alpha_i)+c(\beta_i)-2m_i\bigr)
 +c(\gamma)-(d^2+2a).
\end{equation}
If the point is not reached, either $\alpha_i\ne\beta_i$
for some $i$ or $o(\gamma)<d$.  In the former case
$m_i\geq2$ and one of its two primary partitions is
noncyclic; in the latter case $a\geq1$ and $\gamma$ is
not the maximal zero partition.  Hence $r-s\geq1$ and at
least one centralizer excess in \eqref{eq:r131-aiii-stratum-codim}
is a positive even integer, so the codimension is at least three.

The bound is sharp if $r\geq2$: collide two nonzero eigenvalue
pairs, take $m_1=2$, $\alpha_1=(2)$, $\beta_1=(1,1)$, and let
all remaining pairs be simple.  Here $r-s=1$ and the
centralizer excess is $2$.  If $r=1,d\geq2$, take the nilpotent
zero partition $\gamma=(2,2,1^{d-2})$ instead of
$(3,1^{d-1})$; again $r-s=1$, and
$c(\gamma)-(d^2+2)=2$.  These matrices satisfy the complete
rank-and-odd-characteristic ideal defining $Y$ but violate
the displayed raw-image criterion.  Finally, for $r=1$ and
$d=0$ or $1$, there is no nonzero pair collision and every
allowed zero partition has at least $d$ odd blocks.  Every
point is reached, as asserted.
\end{proof}

\begin{lemma}[Divisor coverage and removal of poles]
\label{lem:r132-divisor-coverage}
Let $Z=\Spec E\to Y=\Spec D$ be a dominant morphism of affine integral varieties with $D$ normal. If every height-one point of $Y$ lies in the scheme-theoretic point image (equivalently the fibre there is nonempty), then
\[
 E\cap\Frac(D)=D.
\]
In particular this holds if the closure of the constructible complement of the image has codimension at least two.
\end{lemma}
\begin{proof}
At a height-one prime $\mathfrak p$ of $D$, choose a point of the source above it. If $f\in E\cap\Frac D$ has a pole at $\mathfrak p$, write $f=\pi^{-m}u$ with $m>0$, $\pi$ a uniformizer and $u\in D_{\mathfrak p}^{\times}$. In the local source ring above $D_{\mathfrak p}$ the equation $\pi^mf=u$ contradicts $\pi$ being a nonunit. Thus $f\in D_{\mathfrak p}$ at every height-one prime, and $D=\bigcap_{\mathrm{ht}\,\mathfrak p=1}D_{\mathfrak p}$ by normality. The opposite inclusion is immediate. For the last assertion use constructibility of the image: a constructible nonempty complement containing a height-one point would have closure containing its entire divisor.
\end{proof}

\begin{corollary}[A family-specific alternative to the finiteness step]
\label{cor:r132-classical-descent}
Under the family-level normality hypotheses of Proposition~\ref{prop:r114-aiii}, the AIII Killing algebra equals $\mathcal{D}$ also without invoking Knop's finiteness theorem. The same alternative proof applies to AII and BDI in the scopes of their actual image and normality propositions below.
\end{corollary}
\begin{proof}
By Lemmas~\ref{lem:algebraize}, \ref{lem:centralizer}, \ref{lem:generic} and the spanning argument of Remark~\ref{rem:flow-span}, a homogeneous Killing function is regular on the complex cotangent source and constant along the geometrically integral generic fibre. Over $\overline{\Frac \mathcal{D}}$ it is a scalar, since the Hamiltonian fields span its tangent space in characteristic zero; the scalar descends to $\Frac \mathcal{D}$ by faithful field extension (or relative algebraic closedness of the generic fibre). Thus the Killing algebra is contained in $\mathcal{B}\cap\Frac \mathcal{D}$, with the opposite inclusion by conservation of the moment coordinates and the quotient rule. Proposition~\ref{prop:r131-aiii-raw-codimension} supplies divisor coverage. Proposition~\ref{prop:r116-aii} supplies it in AII, and Proposition~\ref{prop:r117-bdi-raw} in BDI. Apply Lemma~\ref{lem:r132-divisor-coverage} using the independently proved actual image normality in each case. No flatness of the ordinary moment morphism is used. In particular the nonimage estimate is not a proof of the normality premise. For example $(x,y)\mapsto(x,xy)$ misses the generic divisor $x=0$ despite a normal target, and $\C[x,y]\cap\Frac\C[x,xy]$ strictly contains $\C[x,xy]$.
\end{proof}

\subsection*{AII: doubled spectra, the actual collision ring and the missed-image locus}
\label{sec:r116-aii}
The AII family tests a different mechanism from the AIII rank charts.
All generic eigenvalues have multiplicity two. The correct image is a
semisimple decomposition-class closure, not the entire inverse image of
the locus of square characteristic polynomials. The published type-A
normality theorem applies to this very closure; its flat spectral
quotient also permits a scheme-theoretic comparison with the matrix
annihilator equations. At a collision the transverse image is a
nine-dimensional Pluecker cone, not the two-dimensional reduction of a
cotangent representation. We give the precise comparison below. The reduced-image description and the descent argument use the constructions in \suppref{S52, S68, S69}; the comparison with the raw matrix-entry ideal is a separate question.

\begin{proposition}[AII actual image, equations and divisors]
\label{prop:r116-aii}
Let $G=SL_{2n}(\mathbb C)$, $H=Sp_{2n}(\mathbb C)$, $n\ge2$, and
$X=G/H$. Identify $\g^*$ with $\g$ by the trace form. On the universal
traceless matrix $A$ define $c_0=1$, and, for $1\le j\le n$,
\[
 j c_j=-\frac12\sum_{i=1}^j c_{j-i}\operatorname{tr}(A^i),
 \qquad q_A(z)=\sum_{j=0}^n c_j z^{n-j}.
\]
The reduced closure $Y$ of the original cotangent moment image has the
following reduced presentation and dimension:
\[
 \mathcal{D}=\mathbb C[\mathfrak{sl}_{2n}]/\sqrt{((q_A(A))_{ij})},
 \qquad \dim Y=4n^2-3n-1.
\]
Primeness of the unradicalized entry ideal is not asserted here.
It is Gorenstein and normal; its conductor in its own normalization is
$\mathcal{D}$. The points of $Y$ not in the ordinary moment image form a
constructible subset of codimension exactly three (codimension means
codimension of its closure). In particular every generic divisor of
$Y$ is reached. The spectral base is $\operatorname{Spec}\mathbb C[c_2,
\ldots,c_n]$ and the geometric generic moment fibre is a torus of
dimension $n-1$. For the standard compact symmetric metric the common
normalization theorem gives $\mathcal K^\bullet_{\mathbb C}=\mathcal{D}$.
\end{proposition}
\begin{proof}
Fix a symplectic form $J$ on $\mathbb C^{2n}$. The orthogonal complement
of $\mathfrak h$ for the trace pairing is the space of trace-free
symplectic self-adjoint operators $A^tJ=JA$. Its generic semisimple
members have $n$ distinct eigenvalues of multiplicity two: eigenspaces
are mutually symplectically orthogonal, and the locus of this spectrum
is nonempty and open dense by the polar theorem. Conversely, every
matrix with this semisimple spectrum admits a nondegenerate alternating
form making it self-adjoint, by choosing one on each two-dimensional
eigenspace. Correcting the determinant of a conjugating matrix by a
scalar does not change conjugation. Thus $Y$ is exactly the trace-free
slice of the $GL_{2n}$ decomposition-class closure with semisimple
primary blocks of size two. The decomposition class is dense in its
irreducible reduced closure. Translation by the scalar trace part
identifies that full closure with $\mathbb A^1\times Y$.

Here Broer's Proposition 9.2 \cite[p.~963]{Broer1998} applies to the
actual decomposition class: every primary dimension $e_i$ is two,
and every nilpotent partition $\lambda_i$ is $(1,1)$. The criterion
for the closure itself, not only its invariant quotient or
normalization, is therefore satisfied. The same proposition gives
Gorensteinness and flatness of the quotient of the normalization,
which is the closure in this case. The spectral quotient is the
polynomial ring of the elementary symmetric functions of the $n$
eigenvalues; the displayed Newton formula recovers them from ambient
traces. Translation identifies the quotient with the product of the
mean eigenvalue line and the trace-free spectral quotient. Base change
at mean zero therefore gives flatness over $S=\mathbb C[c_2,\ldots,c_n]$
and the Gorenstein property descends along the polynomial extension.
In particular $\mathcal{D}$ satisfies $S_2$ at all primes, not just on the
regular spectral open set. Broer also identifies the zero fibre of the
spectral quotient, as a scheme, with the Richardson nilpotent closure
of the parabolic with Levi block sizes $(2,\ldots,2)$; its partition is
$(n,n)$, the transpose of $(2,\ldots,2)$.

For the reduced equations, let $q_A(A)=0$. The Newton identities
identify the half traces through degree $n$ with the power sums of
the roots of $q_A$. If those distinct roots are $\lambda_i$ with
multiplicities $m_i$, the eigenvalues of $A$ must be among them.
Writing their multiplicities as $u_i$ (zero allowed), one has
$\sum_i(u_i-2m_i)\lambda_i^j=0$ for $0\le j\le n$.
The Vandermonde matrix gives $u_i=2m_i$. The annihilator condition
also bounds each primary Jordan block by $m_i$. Its partition is
therefore dominated by $(m_i,m_i)$. Two identical companion blocks
with distinct roots can be specialized to the double primary block;
Jordan orbit closure then gives every dominated partition. Thus
$Y=V(q_A(A))_{\rm red}$, and the two matrix polynomial identities
$q_A(A)=0$ and $\det(zI-A)=q_A(z)^2$ hold on this reduced ring.

There is a logically separate possible strengthening: let $T$ be the
quotient by the raw entry ideal and $L=\ker(T\twoheadrightarrow \mathcal{D})$.
Modulo the positive scalar ideal, $q_A(A)$ becomes $A^n$. If the
raw central-fibre presentation is identified scheme-theoretically
with the reduced Richardson closure, then flatness of $\mathcal{D}$ over $S$
gives $L/S_+L=0$ and degree induction gives $L=0$. This is the
optional comparison with Weyman's equations
\cite{R116Weyman}. The descent argument below uses only the reduced ring.

For distinct eigenvalues $t_i$ on the trace-free hyperplane, the
centralizer in $G$ is $S(GL_2^n)$ and its intersection with $H$ is
$Sp_2^n$. Their quotient is the determinant torus with product one.
The generic orbit intersection with the isotropy representation is a
single $H$-orbit, since each two-plane is symplectic and the eigenvalue
ordering is immaterial. The common differential argument for the
original moment fibre proves smoothness and identifies the geometric
generic scheme with that torus. Thus the image dimension is
$4n^2-4n+(n-1)$, and the little Weyl group is $S_n$, acting on the
trace-free eigenvalue hyperplane. Its discriminant downstairs is
$\operatorname{disc}(q_A)$; we do not identify it with the singular
locus of $Y$.

For an arbitrary image-closure point let the distinct eigenvalues be
$\lambda_i$, of multiplicities $2m_i$, where $\sum m_i=n$. The two
matrix polynomial identities on the reduced ring imply that each primary
Jordan partition $\nu_i$ has size $2m_i$ and largest part at most
$m_i$. Conversely such matrices are in $Y$: their half characteristic
polynomial has the prescribed Newton coefficients and annihilates the
matrix. The dimension of the primary $GL$ centralizer is
$z_i=\sum_j(\nu'_{i,j})^2$; pad the conjugate partition with zeros
through length $m_i$. Cauchy--Schwarz gives $z_i\ge4m_i$, with
equality only for $(m_i,m_i)$. If strict, the excess is an even integer
at least two, since a sum of squares is congruent to its sum modulo
two. If there are $l$ distinct eigenvalues, the corresponding Jordan
stratum has dimension $4n^2-\sum_i z_i+l-1$ (the trace is one
nonzero linear relation among the distinct eigenvalues). Its
codimension is therefore
\[
 n-l+\sum_i(z_i-4m_i).
\]
Every maximal-partition stratum is reached by the original moment map,
using two identical Jordan chains with their chain-reversal pairing
on each primary space. More generally the raw-image criterion of
Classical atlas R3 is even multiplicity of every block size on each
primary space. For necessity, the form
$\omega(u,N^{j-1}v)$ on
$\ker N^j/(\ker N^{j-1}+N\ker N^{j+1})$ is alternating and
nondegenerate (self-adjointness gives the radical exactly the stated
subspace, by orthogonality of kernels and images); its dimension is
the number of chains of size $j$. For sufficiency pair identical
Jordan chains by the alternating block form with off-diagonal
chain-reversal matrix and its negative transpose. A missed point thus
has a nonmaximal partition, and some $m_i\ge2$, so its codimension is
at least three. The one-collision partition $(2,1,1)$ with all other
primary blocks scalar has $z_i=10$ rather than $8$ and is not reached.
It gives equality in the bound. This computation includes $n=2$;
it is a statement about the constructible raw-image complement, not
about the exceptional locus of a normalization map.

We now prove direct global descent, without
assuming smoothness of the whole reduced target or connectivity of
its special fibres. Let $U\subset Y$ be the minimal-centralizer open,
where all primary partitions are $(m_i,m_i)$. The preceding count
gives $\operatorname{codim}(Y\setminus U)\ge3$. The actual cotangent
source is the incidence of alternating nondegenerate forms $\Omega$
with prescribed Pfaffian one and $A^t\Omega=\Omega A$, obtained from
the homogeneous space of such forms by the $Sp_{2n}$-torsor. Over $U$
let $\mathcal R=\mathcal O_U[z]/(q_A(z))$ and make the trivial
rank-$2n$ bundle $\mathcal E$ an $\mathcal R$-module via $z\mapsto A$.
Every geometric fibre is free of rank two by its two companion
chains. Lifting a basis and using the ordinary determinant over
$\mathcal O_U$ gives $\mathcal E\simeq\mathcal R^2$ locally.
With $\ell$ the coefficient of $z^{n-1}$, the pairing $\ell(ab)$
is perfect (its Gram determinant in the power basis is $\pm1$).
The balanced alternating forms are uniquely
$\Omega_h((a,b),(c,d))=\ell(h(ad-bc))$ with $h\in\mathcal R$.
Their Pfaffian divided by that of $\Omega_1$ is the relative norm
of $h$. Thus the original form incidence over $U$ is locally
$N_{\mathcal R/\mathcal O_U}(h)=u$ for a unit $u$; Euler's identity
for this homogeneous norm gives relative Jacobian rank one and
scalar $n$th roots give every geometric fibre a point. Hence this
is a smooth surjective, in particular fpqc, morphism.

On the geometric generic fibre the form scales are units $z_i$
with $\prod_i z_i=1$; the geodesic derivation on a Laurent character
has weight $-2\sum_i a_i\lambda_i$. The generic ordered eigenvalues
have only the trace relation, so the only regular invariants are
scalars. If $F$ is a global regular invariant on the cotangent
source, the difference of its two pullbacks to the fpqc fibre
product over $U$ is zero generically. This fibre product is flat
over the integral $U$; restriction to the generic point is injective
on affine charts. The difference vanishes everywhere, hence $F$
descends to $\Gamma(U,\mathcal O_U)$. The local descent can also be
written explicitly in the actual norm chart. On an integral affine
trivialization with coordinate ring $A$, let
$B_A=A[h_0,\ldots,h_{n-1}]/(N(h)-u)$, where
$h=\sum_{j=0}^{n-1}h_jz^j$. The determinant $N(h)$ is monic of degree
$n$ in $h_0$, so $B_A$ is free over $A[h_1,\ldots,h_{n-1}]$ and in
particular $A$-torsion-free. The substitution $h=t$ defines an
$A$-algebra map $B_A\to C_A=A[t]/(t^n-u)$. Since $C_A$ is finite free
of rank $n$, the local descended function is
\[
 f=\frac{1}{n}\operatorname{Tr}_{C_A/A}(F(t))\in A
\]
Here the trace is the trace of multiplication. Over the algebraic
closure of $\operatorname{Frac}(A)$ the generic constancy just proved
makes $F$ a scalar, so the trace divided by $n$ gives that same
scalar. Torsion-freeness implies $F=f$ in $B_A$. The local functions
agree on overlaps by generic equality and glue over $U$. This argument
uses generic constancy, not constancy of arbitrary norm-chart functions
or connectedness of special fibres. Broer's normality and the
codimension bound identify that ring with $\mathcal{D}$. The pullback equality
holds on the dense inverse image of $U$, hence on the whole integral
source. Algebraization of each compact Killing space by
Lemma~\ref{lem:algebraize}, restriction and polarization complete the
graded equality. The unit conductor follows from normality.
This direct argument is independent of the optional unreduced ideal
comparison and of Theorem~\ref{thm:main}.
\end{proof}

\paragraph{The actual completed local ring at a doubled-spectrum collision.}
At a matrix $A_0$ with primary decomposition of dimensions $2m_i$,
choose a basis respecting those summands. For an off-diagonal block
matrix $U$ with zero diagonal blocks and a block diagonal matrix $B$,
the map $(U,B)\mapsto (I+U)B(I+U)^{-1}$ is defined near $(0,A_0)$.
Its differential is the identity on diagonal variations and on each
other block is the Sylvester operator $U_{ij}A_{0,j}-A_{0,i}U_{ij}$.
The latter is invertible for disjoint primary spectra, even at
nonsemisimple matrices. The formal inverse function theorem thus
identifies the completed ambient matrix rings. In these coordinates
Hensel factorization of $q_A$ into monic factors $q_i$ of degrees
$m_i$ is unique with reductions $(z-\lambda_i)^{m_i}$. The
characteristic polynomial identity and uniqueness of Hensel
factorization give $\det(zI-B_i)=q_i(z)^2$. Each other factor is
invertible at $B_i$, so the equation $q_A(A)=0$ is equivalent on
these completed rings to $q_i(B_i)=0$ for every $i$. Conversely
these block identities give both global identities, and the Newton
coefficients recover the product of the monic half-polynomials.
For the reduced image this can be checked first on the primary
spectral open of the etale ambient chart: the closed-point equations
are precisely those of the product of the reduced smaller image
closures, with the mean trace relation. Both schemes are reduced
(the product over $\C$ is geometrically reduced and the trace
condition eliminates one free scalar coordinate; etale pullback
preserves reducedness). The equal reduced closed loci therefore
have the same ideals in that chart, hence the same completed local
rings. This argument does not identify the unradicalized matrix-entry
ideals on arbitrary nonreduced test algebras. The trace-free slice
adds $\sum\operatorname{tr} B_i=0$.

For one collision this gives the trace-free $4\times4$ AII image
$Y_2$ times a formal smooth factor of dimension $4n^2-3n-10$.
The scalar traces of all blocks contribute $n-2$ smooth variables;
the off-diagonal blocks contribute $4n^2-4n-8$. Write $C$ for the
traceless part of the four-dimensional block. The transverse ring is
\[
 \mathbb C[\mathfrak{sl}_4]/
 \sqrt{\bigl((C^2-\tfrac14\operatorname{tr}(C^2)I_4)_{ij}\bigr)}.
\]
At a semisimple collision it is completed at $C=0$; at the dense
Jordan boundary it is completed at the partition $(2,2)$. To identify
this ring geometrically, the action on $\Lambda^2\mathbb C^4$
preserves the symmetric wedge pairing (after choosing a volume).
The infinitesimal action $\mathfrak{sl}_4\to\mathfrak{so}_6$ is
injective by simplicity and nontriviality and hence an isomorphism by
dimension. On $\operatorname{diag}(t,t,-t,-t)$ it has eigenvalues
$2t,-2t,0,0,0,0$. The adjoint saturation of these elements is dense
in the cone of skew forms of rank at most two: the decomposable
two-vectors form an irreducible cone, and the open set where their
support plane is nondegenerate consists of the displayed semisimple
orbits under $SO_6$ (the exterior-square group map is onto).
Consequently the isomorphism identifies the two reduced closed
images, hence their coordinate rings. The latter is the Pluecker
cone over $\operatorname{Gr}(2,6)$, of dimension nine, smooth off
its vertex by the ordinary decomposable-bivector charts. This proves
the smoothness assertion at the generic divisor in the preceding
proof. The spectral special fibre is the square-zero closure of
partition $(2,2)$, of dimension eight, with its actual scheme ring
by Weyman. In particular the semisimple collision locus is not the
generic inverse-discriminant divisor: it has codimension nine.

\paragraph{The transverse theta-representation and its precise limitation.}
For a semisimple isotropy point $s$ with one collision, the normal
slice to its $H$-orbit is $\mathfrak p^s$, since semisimplicity of
$\operatorname{ad}s$ gives the direct sum
$\mathfrak p=[\mathfrak h,s]\oplus\mathfrak p^s$. The actual
slice map from the associated bundle for $H_s$ is etale at $s$ by
this differential identity. Removing the scalar summands leaves the
trace-free symplectic self-adjoint four-dimensional matrix model for
$SL_4/Sp_4$, a five-dimensional representation of $Sp_4$. It is the
primitive alternating two-form representation, with invariant
nondegenerate quadratic form, and $Sp_4\to SO_5$ is a central isogeny
(the nontrivial Lie action is injective and both dimensions are ten).
It is stable, but \emph{not locally free}: the generic stabilizer is
$SO_4$ on the effective representation, of dimension six. Thus the
hypothesis in Bulois's Definition 1.2 and Theorem 4.6
\cite{R114Bulois2017} fails, even after removing the kernel. This
is an actual residual theta-model, not an auxiliary locally free
representation substituted for it. At $s$ the original cotangent
moment fibre has homogeneous reduced model
$S(GL_4\times GL_2^{n-2})/(Sp_4\times Sp_2^{n-2})$, of dimension
$n+3$ (four more than the generic dimension).

There is nevertheless a direct description of its cotangent
representation reduction: on two vectors $x,y$ in the five-dimensional
orthogonal representation the moment-zero equations are
$x_i y_j-x_j y_i=0$ in orthonormal coordinates. Their ideal is the
rank-one determinantal ideal. The orthogonal first fundamental theorem
on two vectors (the special orthogonal group has no additional
volume invariants on only two vectors in dimension five), and
exactness of invariants, give the reduction ring
$\mathbb C[a,b,c]/(ac-b^2)$ with $a=(x,x),b=(x,y),c=(y,y)$.
There are no further relations: all symmetric rank-at-most-one Gram
matrices occur by taking two multiples of a fixed unit vector.
This realizes the rank-one Weyl reduction, but its dimension two
is different from both the actual transverse image dimension nine
and the special spectral fibre dimension eight. There is no
identification of either of the latter rings with this reduction.
The source of the global $S_2$ argument is instead the exact Broer
closure theorem. The argument concerns the reduced coordinate ring; the raw-entry ideal comparison is a separate question.

\subsection*{BDI: actual orthogonal image, boundary fibres and signs}
Let $1\le p\le q$, $n=p+q$, $d=q-p$ and let $X$ be the symmetric
space for $(SO_n,SO_p\times SO_q)$ over $\mathbb C$ (in the
semisimple range, with the global compact-action conventions of
Theorem~\ref{thm:main}). Use the standard symmetric form on
$\mathbb C^n$ and identify the moment map with
$[g,x]\mapsto gxg^{-1}$ on $G\times^H\mathfrak p$, where
\[
 x=\begin{pmatrix}0&Z\\-Z^t&0\end{pmatrix},\qquad
 Z\in\operatorname{Mat}_{p\times q}.
\]
In dimension two the abelian circle case is elementary and needs
no semisimple argument. The orthogonal calculation uses the Pfaffian presentation and the raw-image criterion of \suppref{S17}.

\begin{proposition}[Orthogonal Pfaffian moment image]
\label{prop:r117-bdi}
For the pair above the reduced moment-image closure is
\[
 Y=\{A\in\mathfrak{so}_n:\operatorname{rank}A\le2p\},
 \qquad \mathcal{D}=\mathbb C[a_{ij}:i<j]/\operatorname{Pf}_{2p+2}(A).
\]
Here $\operatorname{Pf}_{2p+2}$ denotes the ideal of the indicated
principal Pfaffians, zero when the size exceeds $n$. The ring
$\mathcal{D}$ is a normal domain of dimension $2pq-p$ and its normalization
conductor is the unit ideal. Hence under the common compact
bridge the Killing algebra is generated by the original Noether
momenta in all degrees.
\end{proposition}
\begin{proof}
The block formula gives the rank bound. Conversely, the space of
skew matrices of rank at most $2p$ is irreducible: it is the image
of the map $L\mapsto LJ_{2p}L^t$, where $J_{2p}$ is an invertible
alternating form and $L$ is an arbitrary $n$ by $2p$ matrix. The
usual normal form for alternating forms proves surjectivity onto
this rank locus. The first and second fundamental theorems for the
symplectic group on $n$ vectors identify its reduced coordinate
ring with
$\mathbb C[L]^{Sp_{2p}}$ and its actual relation ideal with the
indicated Pfaffian ideal \cite{R117DeConciniProcesi}. This identifies
a domain, not just equations for a larger possibly nonreduced
scheme. On the dense open set where the rank is $2p$, the nonzero
eigenvalues are distinct pairs $\pm iz_i$, and zero is semisimple
of multiplicity $d$. The open set is nonempty, as seen on the
rectangular diagonal $Z$. Every point there is orthogonally
conjugate to such a block. If the orthogonal conjugation has
negative determinant, one may change the sign of one $z_i$ (or
reflect a remaining zero vector); the resulting representative is
still in $\mathfrak p$ and the conjugation is special orthogonal.
Thus the dense open set belongs to the original moment image and
the claimed closure follows.

For an invertible principal $2s$-block $D$, write a skew matrix as
$\left(\begin{smallmatrix}D&E\\-E^t&F\end{smallmatrix}\right)$.
Invertible congruence over the localized polynomial ring gives
$D\oplus(F+E^tD^{-1}E)$. Exterior powers (equivalently the
Pfaffian ideal under invertible congruence) identify the localized
rank ideal with the rank-$\le2(p-s)$ Pfaffian ideal for the latter
skew block. In particular the rank-$2p$ open is smooth, of dimension
$\binom{2p}{2}+2pd=2pq-p$. The dimension of the next lower rank
locus is $(p-1)(2q+1)$, of codimension $2d+1$ in $Y$. When
$d\le1$ the whole skew space is the image closure and is smooth;
otherwise the lower rank locus has codimension at least five.
This proves $R_1$ in all cases. For $d\ge2$, the lower-rank
locus is exactly the singular locus: on a rank-$2s$ chart with
$s<p$ the residual proper Pfaffian cone has defining generators
of degrees $p-s+1\ge2$ at its vertex. Its tangent space is the
full skew residual vector space and has larger dimension than
the cone. Thus the singular locus has codimension $2d+1$,
whereas the codimension-three missed stratum of Proposition~\ref{prop:r117-bdi-raw} consists of smooth maximal-rank points.
The actual ring is the invariant
ring of a polynomial ring for a reductive group in characteristic
zero; the Hochster--Roberts theorem
\cite{R117HochsterRoberts} makes it Cohen--Macaulay, hence $S_2$.
Serre's criterion proves normality of $\mathcal{D}$ itself. Alternatively,
normality follows directly by taking invariants of the polynomial
normal domain. In either proof the normalization conductor is
$\mathcal{D}$, not a divisor ideal. Apply the common theorem for the last
assertion.
\end{proof}

\paragraph{The small Weyl group and generic fibre.}
The generic $H$-orbit is obtained by orthogonal diagonalization of
$ZZ^t$ with distinct nonzero eigenvalues and normalization of the
corresponding right-hand vectors. Permutations act simultaneously
on the two diagonal frames. For $d>0$ a spare zero vector permits
any sign change, so the relative Weyl group is $W(B_p)$ (with the
usual rank-one interpretation). For $d=0$ there are only even
sign changes, and the relative group is $W(D_p)$, trivial for
$p=1$. The invariant polynomial
$\operatorname{Pf}(x)=(-1)^{p(p-1)/2}\det Z$ distinguishes the two
balanced sign patterns; they must not be identified by an
orthogonal conjugacy of negative determinant. The invariant
coordinates are the symmetric polynomials in $z_i^2$ for $d>0$;
for $d=0$ use the first $p-1$ elementary symmetric polynomials and
$\prod z_i$. The reflection hyperplanes are $z_i=\pm z_j$ and,
only for $d>0$, $z_i=0$.

For a generic $s$ the centralizer in $G$ is
$(\mathbb C^\times)^p\times SO_d$. Its intersection with $H$ has
identity component $SO_d$ and its remaining part consists of the
compatible simultaneous sign reflections on paired lines. The
special-orthogonal conjugacy calculation, including the Pfaffian
in the balanced case, proves that $G\cdot s\cap\mathfrak p$ is one
$H$-orbit. The moment fibre is therefore the indicated centralizer
modulo its intersection with $H$, a rank-$p$ torus (a finite
quotient of a torus is a torus). The same calculation over an
algebraic closure of the generic point proves geometric
connectedness; the differential of the moment map has kernel
$\mathfrak p^s$ of dimension $p$ on this open set, so the generic
fibre is scheme-theoretically smooth. This independently checks
the generic-fibre hypothesis rather than deducing it from
normality of the Pfaffian variety.

\begin{proposition}[Actual BDI moment image, including nilpotent strata]
\label{prop:r117-bdi-raw}
For $A\in Y$, write $\lambda$ for the Jordan partition of $A$ on
its generalized zero-eigenspace and let $o(\lambda)$ be the number
of odd parts, counted with multiplicity. Then
\[
 A\in\mu(T^*X)\quad\Longleftrightarrow\quad o(\lambda)\ge d.
\]
In particular the raw image is surjective onto its closure if
$d\le1$. For $d\ge2$ its complement is nonempty and of codimension
exactly three (meaning the dimension of the closure of the
complement).
\end{proposition}
\begin{proof}
Membership in the actual image is equivalent to existence of an
orthogonal involution $J$ of trace $p-q=-d$ with $JAJ=-A$.
Every such $J$ has nondegenerate eigenspaces of dimensions $p,q$
and is $SO_n$-conjugate to the defining block involution: a
negative determinant conjugating isometry can be corrected by a
reflection commuting with the block involution. On the nonzero
primary spaces, $J$ interchanges the paired generalized
$\alpha$- and $-\alpha$-spaces, so contributes trace zero.
Such an interchange always exists. In dual bases the restriction
of $A$ is $\operatorname{diag}(T,-T^t)$ and the form pairs the
blocks. Choose an invertible symmetric $S$ satisfying
$TS=ST^t$ using the reversing matrices of the Jordan blocks of
$T$ and conjugating them by the Jordan basis. The matrix
$\left(\begin{smallmatrix}0&S\\S^{-1}&0\end{smallmatrix}\right)$
is then an orthogonal involution anticommuting with $A$.

On the zero primary space, $J$ gives a two-colouring in which the
nilpotent operator reverses colour. A homogeneous Jordan basis
exists by selecting homogeneous bases of the primitive quotients
$\ker A^j/(\ker A^{j-1}+A\ker A^{j+1})$ and lifting chain
vectors. Even chains contribute trace zero, odd chains contribute
$+1$ or $-1$. Consequently $|\operatorname{tr}J|\le o(\lambda)$.
For sufficiency use a Jacobson--Morozov triple in the orthogonal
zero-primary algebra. As a module with invariant form, its
standard representation is the orthogonal sum of $L_j\otimes M_j$,
with $L_j$ the $j$-dimensional simple $\mathfrak{sl}_2$-module.
The multiplicity form is symmetric for odd $j$ and symplectic
for even $j$. On $L_j$ the diagonal alternating-sign operator
anticommutes with the raising operator. It preserves the invariant
form for odd $j$, and reverses it for even $j$ (opposite weight
vectors pair). For even $j$ multiply it by an anti-symplectic
involution on $M_j$, constructed from a pair of Lagrangian
summands. The tensor product then preserves the form and has
trace zero. For odd $j$ use orthogonal signs on an orthonormal
basis of $M_j$; each odd block can contribute either sign. Since
$o(\lambda)\equiv n\equiv d\pmod2$, the inequality allows trace
$-d$. This constructs the desired involution on the whole space.

To compute the dimension of the missed locus, let $b=\lambda'_1$
be the number of zero-primary Jordan blocks. The full matrix has
nullity $b$, so the rank bound says $b\ge d$. The orthogonal
partition condition says that even parts occur with even
multiplicity. The dimension of the nilpotent centralizer in the
zero primary algebra is
\[
 c_0=\frac12\left(\sum_i(\lambda'_i)^2-o(\lambda)\right).
\]
For completeness this formula follows by decomposing the adjoint
module $\bigwedge^2\mathbb C^{|\lambda|}$ into the exterior squares
of individual Jordan $\mathfrak{sl}_2$-modules and their pairwise
tensor products. Each tensor product of lengths $j,k$ contributes
$\min(j,k)$ highest-weight lines; each exterior square of length
$j$ contributes $\lfloor j/2\rfloor$. Summing gives the displayed
formula. If $o(\lambda)<d$, parity implies $o(\lambda)\le d-2$;
at least two even blocks occur and $\lambda'_2\ge2$. Therefore
$c_0\ge d(d-1)/2+3$. In fact, writing $|\lambda|=d+2k$,
$\sum_i(\lambda_i')^2\ge b^2+(d+2k-b)+2$ gives the
sharper excess $c_0-d(d-1)/2\ge k+2$ on each missed stratum.

For each distinct nonzero eigenvalue pair,
the remaining centralizer is the centralizer of one Jordan matrix
in a general linear algebra, of dimension at least one. The
number of independent eigenvalue parameters is at most the number
of such pairs. Thus every missed stratum has dimension at most
$\dim\mathfrak{so}_n-d(d-1)/2-3=\dim Y-3$. For $d\ge2$, take
$p-1$ nonzero simple pairs and the zero-primary partition
$(2,2,1^{d-2})$ on dimension $d+2$. It is orthogonal, has nullity
$d$ and $o=d-2$, and equality holds in the bound on $c_0$.
There are $p-1$ independent nonzero parameters, so the dimension
of this missed stratum is exactly $\dim Y-3$. This includes the
very-even $d=2$ case, where the two special-orthogonal orbits have
the same dimension. Finally for $d=0,1$ the criterion is automatic
by parity. In particular raw-image surjectivity is not necessary
for normality of the closure.
\end{proof}

\paragraph{Actual transverse rings and the Bulois comparison.}
At a semisimple $s\in Y$ with nonzero pairs of multiplicities $m_i$,
write $m_0=d+2k$, $k=p-\sum m_i$, for its zero-primary dimension.
The centralizer Lie algebra is
$\bigoplus_i\mathfrak{gl}_{m_i}\oplus\mathfrak{so}_{m_0}$.
Conjugation from a smooth local complement to the centralizer and
$s+\mathfrak g^s$ is \'etale at $(1,s)$, since its differential
is the isomorphism $[\mathfrak g,s]\oplus\mathfrak g^s\to\mathfrak g$.
On this actual centralizer slice all nonzero primary blocks are
invertible in the local ring. After eliminating them by an
invertible congruence the Pfaffian ideal becomes the rank-$\le2k$
Pfaffian ideal of the residual skew $m_0$ by $m_0$ block. This
argument identifies ideals under localization, not merely ranks
of points. Hence the completed image ring at $s$ is the completed
residual Pfaffian ring at zero with
$\dim G\cdot s+\sum m_i^2$ formal power-series variables. The
formal inverse function theorem justifies this equality of
completed rings. Normality and the $R_1/S_2$ assertions were
already verified on the full actual ring.

At a collision of two nonzero simple pairs, the nontrivial
centralizer factor is $\mathfrak{gl}_2$; after removal of its
scalar coordinate the actual transverse factor is the smooth
three-space $\mathfrak{sl}_2$. In coordinates
$\left(\begin{smallmatrix}a&b\\c&-a\end{smallmatrix}\right)$,
the fixed repeated-eigenvalue spectral fibre is the cone
$a^2+bc=0$, not the whole transverse image. The residual effective
isotropy representation is the trace-free symmetric $2$ by $2$
matrices under $SO_2$: the two weights of its complex torus are
opposite, so the representation is stable and locally free (a
finite generic stabilizer). The cotangent zero-moment equation for
the pair of vectors is the rank-one equation. Taking $SO_2$
invariants gives the Gram ring
$\mathbb C[u,v,w]/(uv-w^2)$: the other oriented determinant
invariant vanishes by the moment equation, and the Gram relation
is the only remaining relation. Equivalently the symplectic
reduction of two opposite weights has this presentation by torus
invariants. The substitution $a=w,b=u,c=-v$ identifies it with
the displayed spectral fibre. This is an identification of these
explicit fibre rings, not an identification of the full original
transverse image with the reduction.

At a single zero mirror for $d>0$, the residual actual ring is
instead that of rank-at-most-two skew $(d+2)$ by $(d+2)$ matrices,
of dimension $2d+1$. Its zero spectral fibre is cut by
$\operatorname{tr}(A^2)=0$, of dimension $2d$. The nilpotent rank-two
possibilities are $(3,1^{d-1})$ (codimension one in the residual
image) and, if $d\ge2$, $(2^2,1^{d-2})$ (codimension three), with
the zero matrix of codimension $2d+1$; these follow from the same
centralizer formula. The missing locus of the original moment
map in this slice is the second rank-two type. The effective
residual theta representation is the vector representation of
$SO_{d+1}$ on $\mathbb C^{d+1}$, whose nonisotropic vectors have
stabilizer $SO_d$. It is stable, but locally free only for $d=1$.
The zero-moment equations on two vectors say they are dependent;
passing to orthogonal invariants gives the Gram cone
$uv=w^2$ (the determinantal rank-one relation and the orthogonal
fundamental theorem; for $SO_2$ the additional oriented
invariant again vanishes). For $d=1$ this cone is the actual
special spectral fibre of $\mathfrak{so}_3$ under a linear choice
of orthogonal coordinates over $\mathbb C$. For $d\ge2$ the
reduction has dimension two and cannot be the $2d$-dimensional
spectral fibre, much less the full transverse ring. Thus Bulois's
stable, locally free theorem \cite{R114Bulois2017} cannot be
transferred blindly to these zero mirrors. When $d=0$ the zero
hyperplane is not a reflection mirror, and the residual factor
at a single zero pair is the smooth line $\mathfrak{so}_2$,
with Pfaffian itself a parameter, not its square. These actual
charts also explain why the reduced reflection discriminant and
the singular locus of the full moment image are distinct.

\subsection*{DIII: the signed image and its actual mirror rings}
The remaining orthogonal family has a sign constraint which is lost
if one uses only the characteristic polynomial. The ordered parabolic construction proves normality of the actual
reduced signed image without the older explicit gradient-ideal
comparison.

\begin{proposition}[DIII signed reduced moment image]
\label{prop:r121-diii}
Let $G=SO_{2n}(\C)$, $H=GL_n(\C)$, $n\ge2$,
$r=\lfloor n/2\rfloor$, $\epsilon=n-2r$, and use the form
$Q=\left(\begin{smallmatrix}0&I_n\\ I_n&0\end{smallmatrix}\right)$.
Write $Y=\overline{G\mathfrak p}$, $\mathcal{D}=\C[Y]$ and
\[
 \sum_{j\ge0}p_j(x)u^j=\exp\left(-\sum_{k\ge1}
 \frac{\operatorname{tr}(x^{2k})}{4k}u^k\right),\quad
 P_x(z)=\sum_{j=0}^r p_j(x)z^{r-j},\quad \pi(x)=\operatorname{Pf}(Qx).
\]
The reduced signed image is normal and Cohen--Macaulay, of
dimension $2n(n-1)-r$, with unit conductor. Put
$S=\C[p_1,\ldots,p_r]$ and $S'=\C[t_1,\ldots,t_r]$ with
$p_j=e_j(-t_1^2,\ldots,-t_r^2)$. Then $\mathcal{D}$ is free over $S$, and
$\mathcal{D}/S_+\mathcal{D}$ is the reduced scheme ring of the selected Richardson
closure of partition $(n,n)$ (with the chosen sign in even rank).
The ordered base change $\mathcal{D}\otimes_S S'$ and its homogeneous linear
specializations through the origin are normal domains. No assertion
about arbitrary nonreduced base changes or a minimal gradient-ideal
presentation is needed.
\end{proposition}
\begin{proof}
In the actual split realization $x=\left(\begin{smallmatrix}0&B\\C&0\end{smallmatrix}\right)$,
$B,C$ skew, choose $B_i=t_iJ_2$, $C_i=-t_iJ_2$, and the fixed
zero line in odd rank. Here $J_2$ is the standard alternating
matrix. The spectrum is $\pm t_i$ twice each, and in even rank
$\pi=p_r$ selects one $SO$-orbit rather than the unsigned union.
The regular centralizer is $L=GL_2^r\times SO_{2\epsilon}$ of
dimension $4r+\epsilon$; the relative Weyl group $W$ is the signed
permutation group on the $t_i$. This yields the image dimension
and $\mathcal{D}^G=S$ by restriction of invariants.

For the ordered-parabolic proof of R7, take $h$ in this actual
Cartan section with $t_i=n+1-2i$. The standard representation has
two strings of weights $n-1,n-3,\ldots,1-n$. On $U_n\otimes\C^2$
use invariant bilinear forms of the same symmetry type on the
two factors to obtain an orthogonal $\mathfrak{sl}_2$ triple.
Its raising operator has two length-$n$ chains and the chosen
$h$ gives the parabolic $P=P(h)$ with nilradical $\mathfrak u$ and
Levi $L$. All adjoint weights are even, so $[\operatorname{Lie}P,e]=\mathfrak u$
by the string calculation. In a string the canonical filtration is
\[
 F_j=\sum_{a,b\ge0,\ a-b\ge j}(\operatorname{im}e^a\cap\ker e^{b+1});
\]
it is exactly the filtration by weights at least $j$. Consequently
$G_e\subset P$, including its disconnected part, and
$G\times^P\mathfrak u\to N=\overline{G e}$ is birational: its open
bundle over $P e$ maps isomorphically onto the dense orbit.
The Levi simple roots are $\alpha_1,\alpha_3,\ldots,\alpha_{2r-1}$,
an orthogonal set, so Johnson--Sommers Corollary~3.2 gives normality
of this selected Richardson closure. For $n=2$ the same argument is
in the two $A_1$ factors of $D_2$ and the image is the normal
nilcone in the selected factor. No gradient-ideal presentation
is used in this invocation.

The actual ordered bundle $T=G\times^P(\af+\mathfrak u)$ maps
properly to $\g$ by projection from a closed vector subbundle of
$G/P\times\g$. In odd rank $\af$ is the prescribed hyperplane of
the Levi centre, not the full centre. On the open $\af_{\rm reg}$
all relevant radical weights are nonzero; triangular elimination
by the unipotent radical identifies the open of $T$ with
$G/L\times\af_{\rm reg}$. Its proper image is exactly $Y$.
For fixed $(x,t)$ in this open the coset in $G/L$ is unique; the
unordered image forgets precisely the $2^r r!$ markings. Thus
$\C(T)^W=\C(Y)$; it suffices that the $W$-action is rational on $T$.
Put $C'=\Gamma(T,\mathcal O_T)$. Properness gives finiteness over $\mathcal{D}$;
normality of the smooth bundle gives integral closedness, and an
ordered-field element integral over $\mathcal{D}$ belongs to every local
ring on $T$. Hence $C'$ is precisely the ordered-field integral
closure, so the rational $W$-action extends to $C'$.

The central bundle $T_0=T^*(G/P)$ has trivial canonical bundle.
Grauert--Riemenschneider vanishing for its birational map to the
normal affine $N$ gives $H^{>0}(T_0,\mathcal O)=0$ and
$\Gamma(T_0,\mathcal O)=\C[N]$. Over each linear subspace
$\af'\subset\af$, the corresponding bundle is an extension of
$\af'$ trivial by $G\times^P\mathfrak u$. Symmetric powers of its
dual have the filtration with quotients
$\operatorname{Sym}^{d-j}(G\times^P\mathfrak u)^*\otimes
\operatorname{Sym}^j(\af'^*)$. Thus they too have vanishing higher
cohomology. Each next linear coordinate cuts out a vector subbundle;
the multiplication exact sequence is exact on global sections by
$H^1=0$. It follows that $t_1,\ldots,t_r$ is a regular sequence and
$C'/(t)=\C[N]$, with the analogous exact statement for each linear
subspace. Since the degree-one restrictions of $x$ generate this
central ring, graded induction gives $C'=\C[x,t]$. Taking finite
Weyl invariants by Reynolds and using $p_j(x)=e_j(-t^2)$ proves
$(C')^W=\C[x]=\mathcal{D}$, hence normality in the original field.
Lift a homogeneous basis of $\C[N]$ by polynomials in $x$.
Degree induction and the regular-sequence Hilbert series show these
are an $S'$-basis of $C'$; they are $W$-fixed. Consequently they
are an $S$-basis of $\mathcal{D}$, $\mathcal{D}/S_+\mathcal{D}=\C[N]$, and multiplication gives
$\mathcal{D}\otimes_S S'\simeq C'$. Linear specializations are the corresponding
smooth bundle global-section rings and so are normal integral.
Finally the same resolution and vanishing give rational singularities
of $N$, hence its Cohen--Macaulayness. The regular parameter sequence
lifts this property at the vertex of $Y$; the failure locus is closed
and conical, so is empty. See also the ordered construction \suppref{S34, S57}.
\end{proof}

\begin{lemma}[Ideals of the two signed even DIII images]
\label{lem:diii-even-signed-ideals}
Use the conventions of Proposition~\ref{prop:r121-diii} with \(n=2r\ge4\).
Let \(Y_\pm\) be the two reduced signed images, with
\(\pm\pi=p_r\) on the corresponding dense double-spectrum locus.
In \(A_0=\C[\mathfrak{so}_{2n}]\) their defining ideals are
\[
 I(Y_\pm)=\bigl(\text{components of }d(\pm\pi-p_r)\bigr).
\]
The derivatives are taken on the orthogonal Lie algebra.
\end{lemma}
\begin{proof}
Write \(I_\pm=I(Y_\pm)\) and \(J_\pm=(d(\pm\pi-p_r))\), where the
latter denotes the ideal of components. In ordinary Cartan coordinates
\(\lambda_1,\ldots,\lambda_n\) the coefficient \(p_r\) is the coefficient
of \(u^r\) in \(\prod_{j=1}^n(1-\lambda_j^2u)^{1/2}\).
On the dense locus with nonzero double spectrum this product becomes
\(\prod_{i=1}^r(1-t_i^2u)\). If \(\lambda_j^2=t_i^2\), its derivative
with respect to \(\lambda_j\), evaluated there, is
\(-\lambda_j u\prod_{h\ne i}(1-t_h^2u)\). The coefficient of \(u^r\)
is \(p_r/\lambda_j\). The derivative of \(\pm\pi\) has the same
value, since \(\pi\) restricts to a constant multiple of
\(\prod_j\lambda_j\) and \(\pm\pi=p_r\) at the point.
The invariant trace pairing identifies both ambient differentials
with Cartan gradients at these points: their gradients are fixed
by the Cartan torus. Thus their difference vanishes there and, by
invariance and density, \(J_\pm\subseteq I_\pm\).

Let \(S=\C[p_1,\ldots,p_r]\). Newton triangularity identifies
\(S_+A_0\) with the ideal of \(\operatorname{tr}X^{2j}\) for
\(1\le j\le r\). It gives
\(p_r=-\operatorname{tr}(X^{2r})/(4r)\) modulo the square of the
ideal of the lower traces. The differential of the correction
vanishes modulo those lower traces. With the corresponding
orthogonal orientation,
\(J_\pm+S_+A_0\) is therefore one of the two very-even
\((n,n)\)-orbit closure ideals of
\cite[\S5.2.3]{R121JohnsonSommers}. The split and identity
orthogonal forms are related by an isometry, with the Pfaffian
sign fixed by orientation. Proposition~\ref{prop:r121-diii} identifies
\(I_\pm+S_+A_0\) with the prime ideal of the selected reduced central
fibre, using reflection for the opposite sign. The inclusion from
the first step selects the matching orientation: the two nested
central ideals are prime and their orbit closures have equal dimension.
Hence they agree.

The right-hand term of
\[
 0\longrightarrow I_\pm/J_\pm\longrightarrow A_0/J_\pm
 \longrightarrow A_0/I_\pm\longrightarrow0
\]
is \(S\)-free by Proposition~\ref{prop:r121-diii}. Reduction modulo
\(S_+\) is exact on this sequence, and the two right-hand terms
become isomorphic by the central ideal equality. Thus
\((I_\pm/J_\pm)/S_+(I_\pm/J_\pm)=0\). Graded Nakayama for this
bounded-below graded module gives \(I_\pm=J_\pm\).
\end{proof}

The CII generator classification uses the reduced signed DIII ring,
its normality and depth. The CII conductor comparison additionally
uses Lemma~\ref{lem:diii-even-signed-ideals}. In the CII case
\(r=1\), where \(n=2\), it uses the two linear Hodge eigenspaces. The odd-rank gradient
presentation is outside the even-rank lemma.

\begin{proposition}[Universal moment-image base change under the reduced zero-fibre hypothesis]
\label{prop:mr144-split-image}
Let $(G,H,\mathfrak p)$ be an actual complex symmetric pair with
connected reductive groups, $\mathcal{D}=\C[\overline{G\mathfrak p}]$ and
$S=\C[\mathfrak p]^H$, identified with both $\mathcal{A}$ and $\mathcal{D}^G$ via the original scalar functions.
Assume $S$ is a positively graded polynomial algebra and that
$\C[\mathfrak p]$ is graded $S$-flat. Suppose the actual scheme
$\Spec(\mathcal{D}/S_+\mathcal{D})$ is reduced and is the closure of the $G$-saturation
of the reached zero-parameter points of $\mathfrak p$. Then the
moment pullback
\[
 \mathcal{D}\longrightarrow R=\C[G]\otimes\C[\mathfrak p]
\]
admits a graded $G\times H$-equivariant $S$-linear retraction, where
$H$ acts trivially on $\mathcal{D}$ and by the bundle action on $R$. In particular
$\mathcal{D}\to R^H$ is split as a graded $G$-equivariant $S$-module map.
For every $S$-algebra $T$, the scheme-theoretic image of the
base-changed cotangent moment map is exactly $\Spec(\mathcal{D}\otimes_S T)$.
The assertion holds even when $T$ is nonreduced.
\end{proposition}
\begin{proof}
The pullback is injective by the definition of $\mathcal{D}$. On the scheme
zero fibre, any class in its kernel vanishes on every point of the
reached $G$-saturation. Density and reducedness prove injectivity
of $\mathcal{D}/S_+\mathcal{D}\to R/S_+R$. In this grading $\C[G]$ has degree zero;
the homogeneous spaces of $R$ can be infinite dimensional, but
both modules are bounded below. The graded splitting argument
of \suppref{S48} therefore applies. For equivariance, take
homogeneous rational $G\times H$-module complements to the image
of $\mathcal{D}/S_+\mathcal{D}$ in $R/S_+R$ and equivariant lifts in $\mathcal{D}$ and $R$.
Such complements and lifts exist by complete reducibility, also
for locally finite rational modules, which are direct sums of
simple modules in characteristic zero. The lifted spaces give
free bases over $S$: surjectivity follows by degree induction;
for $R$ injectivity follows by flatness, tensoring the kernel of
the free presentation with $S/S_+$ and applying the same induction.
The lifts from $\mathcal{D}$ already span $\mathcal{D}$ and are independent as part of
this basis. Projection to their free summand is the asserted
retraction. Its restriction to $H$-invariants remains a retraction.
Tensoring with any $T$ gives a split injection of algebras at the
level of their underlying modules. The kernel defining the
scheme-theoretic image is thus zero. Here $R^H$ is the affine
coordinate algebra of the actual associated bundle, and reductive
invariants commute with scalar base change by the Reynolds operator.
No retraction of algebras, or flatness over $\mathcal{D}$, is asserted.
\end{proof}
For the signed DIII image of Proposition~\ref{prop:r121-diii}, the following companion construction reaches the dense selected
nilpotent orbit at the origin: with $A$ the row companion of $z^r$,
put $J=\left(\begin{smallmatrix}0&I_r\\-I_r&0\end{smallmatrix}\right)$,
$B_0=J$, $C_0=-J\operatorname{diag}(A,A^t)$. In even rank take these
blocks; $BC=\operatorname{diag}(A,A^t)$, and $x$ has two length-$n$
chains. In odd rank adjoin a zero line to $B_0$ and couple the last
basis vector of the second summand to the new line in $C$, with
opposite transpose entry. The two null chains then have length
$2r+1$ rather than the uncoupled shorter lengths. The even
orientation is the one fixed by the R15 Pfaffian convention;
the signed branch is checked by the parity of the intersection
of $\operatorname{im}(x_0^r)$ with the original first maximal
isotropic summand (dimension $r$ for even $r$, $r+1$ for odd $r$).
The companion construction is detailed in \suppref{S72, S57}. The connected-isotropy
Kostant--Rallis theorem gives $S$-flatness of $\C[\mathfrak p]$.
The proposition therefore gives a full-image split inclusion,
and hence a split inclusion on each finite label module. It does not identify the specialization of a differential
kernel with the kernel of the specialized differential operator.

For the direct compact all-degree proof take the standard $G$-module
$W_0=\C^{2n}$, $L_l=\C[W_0^l]$, and set
\[
 \begin{gathered}
 R_l=\C[\mathfrak p]\otimes L_l,\qquad
 A_l=(\mathcal{D}\otimes L_l)^G\subset R_l,\\
 K_l=R_l^H\cap\ker\delta,\qquad
 \delta F(x,y)=\left.\frac d{ds}\right|_0F(x,\exp(sx)y).
 \end{gathered}
\]
Here the inclusion defining $A_l$ is restriction in the first factor;
it is injective because $G\mathfrak p$ is dense in $Y$ and the label
variables transform equivariantly. Exactness of reductive invariants
makes $A_l$ the actual ambient polynomial image; isotypic splitting gives exact base change over
$S$, whose action is trivial on group types. In particular $A_l\subset K_l$.
At the central parameter, an invariant restriction that vanishes on
the physical fibre vanishes on the reached dense orbit times all
labels, hence on the reduced $N$ times all labels. The graded
splitting criterion gives $R_l/A_l$ free over $S$.
Over the ordered generic field the actual $H$-orbit in the
physical scalar fibre is unique: each squared-eigenvalue block
has a nondegenerate alternating form on its two-dimensional upper
part and the lower block is determined by it; in odd rank there is
also the fixed zero pair. The physical fibre is geometrically reduced
in characteristic zero. Its stabilizer is $Sp_2^r\times GL_\epsilon$.
The independent $t_i$ make every nonzero paired-torus weight
nonzero for $\delta$, so a geodesic invariant at this representative
is invariant under that torus as well. Together with the isotropy
stabilizer this generates $L=GL_2^r\times SO_{2\epsilon}$.
By R7 the generic signed image fibre is the closed orbit $G/L$;
evaluation identifies its invariant polynomial label families with
$(L_l)^L$. Thus the two covariant modules $A_l,K_l$ agree after
extension to the ordered field and by faithful field descent over
$\operatorname{Frac}S$. Since $K_l/A_l$ is torsion in the free
$R_l/A_l$, it vanishes. The argument uses only the generic comparison and the splitting criterion, not a description of every special scalar fibre.

Each compact Killing space has finite dimension by the injective
Killing symbol. Its actual $SO(2n)$ representation extends to $G$
and embeds in polynomial labels for finitely many copies of the
faithful standard representation: matrix coefficients of its tensor
powers span all actual irreducibles, by Peter--Weyl and faithfulness.
Equivariant basepoint evaluation and the geodesic $\exp(sx)$ give
a homogeneous physical covariant in $K_l$. The equality just
proved supplies its ambient $G$-invariant polynomial lift, and
projection to the actual representation label and fibre degree
recovers the original tensor by transitivity. Density of the
compact real form gives the exact reduced moment pullback kernel.
See the compact comparison \suppref{S73, S48, S57}. No non-descending
spin label or alternate global form is used. The all-degree
classification for $n\ge3$ is therefore independent of the older
gradient-ideal route and of Knop's normalization theorem.

\subsection{CII: the two signed branches of the actual moment image}
\label{subsec:r120-cii}
For the quaternionic Grassmannian, the orientation of a symplectic
frame contains information that the symmetric Gram matrix forgets.
This loss occurs at genuine moment values, not just in a scalar
quotient. We make the local ring and its conductor explicit on the
first full-rank zero cluster. The integral signed minors and the local-ring calculation are considered in the actual frame model.

Let $r=\min(p,q)\geq1$, $d=|p-q|$, $m=4r+2d$, and $k=4r$.
Write $V=\mathbb C^m$ with symplectic form $\Omega$, $\pi=\Omega^{-1}$,
and $W=\mathbb C^k$ with its standard symmetric bilinear form.
In the original first moment coordinates $x\in\mathfrak{sp}(V)$,
$S_x=\Omega x$ is symmetric. The generic CII moment value has
nonzero eigenvalues $\pm t_i$ of multiplicity two for each $1\leq i\leq r$
(with $t_i\ne0$ and distinct squares), and a semisimple zero block
of dimension $2d$. This is seen directly from the off-diagonal
symplectic pair decomposition: matching $r$ symplectic two-planes
on each side gives $r$ four-dimensional blocks with spectra
$\{t_i,t_i,-t_i,-t_i\}$. Polar density gives the closure of this
one generic spectral family as the reduced image $Y$.
The centralizer of a generic such value is
$(GL_2)^r\times Sp_{2d}$; its intersection with the block-preserving
isotropy is $(Sp_2)^r\times Sp_{2d}$. The small Weyl group acts by
signed permutations, realized by the compact polar frame. In
particular the generic original moment fibre is the torus
$(GL_2/Sp_2)^r\simeq(\mathbb C^\times)^r$ by the actual
centralizer-orbit description of the semisimple fibre.

\begin{proposition}[Actual codimension-three CII defect and local conductor]
\label{prop:r120-cii-defect}
Assume $d\geq2$. There is a stratum of the actual reduced moment
image $Y$ on which $\operatorname{rank}x=k$, with $r-1$ distinct
nonzero doubled eigenvalue pairs and residual zero-primary Jordan
type $(2^4,1^{2d-4})$. At each such point obtained by the construction
below, the completed local image ring is
\begin{equation}\label{eq:r120-cii-local}
 \widehat{\mathcal O}_{Y,x}\simeq
 \mathbb C[[z_1,\ldots,z_s,a_1,a_2,a_3,b_1,b_2,b_3]]/
 (a_i b_j:1\leq i,j\leq3),\qquad s=8pq-r-3.
\end{equation}
The normalization of this completed ring is the product of the two
regular power-series rings in $(z,a)$ and $(z,b)$. Its conductor
is precisely the ideal $(a_1,a_2,a_3,b_1,b_2,b_3)$. In particular
$Y$ is not normal, and $S_2$ fails at the codimension-three generic
point of this local defect locus. These statements concern the
original reduced first-moment image, not an auxiliary invariant
nullcone or the complete normalization on the lower-rank locus.
\end{proposition}
\begin{proof}
Let $Q$ be the smooth rank-$k$ locus in the variety of symmetric
$m\times m$ matrices of rank at most $k$, and let $\mathcal U$ be
the open space of injective matrices $U:W\to V$.
The morphism $\rho:\mathcal U\to Q$, $U\mapsto UU^t$, is a
principal $O(W)$-bundle in the \'{e}tale topology. Indeed every
rank-$k$ symmetric matrix factors this way over $\mathbb C$;
its injective factorizations differ by a unique orthogonal matrix.
On a chart with an invertible principal $k\times k$ block this
also follows by factoring that block and using the Schur complement.
The usual Gram-factor torsor is smooth, and $Q$ has dimension
$mk-\dim O(W)$. This construction retains the actual first slot
$x=\pi UU^t$. Consider the other Gram morphism
\[
 \kappa:\mathcal U\longrightarrow\mathfrak{so}(W),\qquad
 U\longmapsto K=U^t\pi U.
\]
It is smooth: for any injective $U$, choose $F$ with
$U^t\pi F=1_k$. For any skew $H$ the variation $\delta U=FH/2$
gives $\delta K=H$. This proves surjectivity of the differential
between smooth affine varieties at every point of the open domain.

Let $Y_{\mathrm{dbl}}$ denote the reduced union of the two signed doubled-
spectrum closures in $\mathfrak{so}(W)$. Invertible generic $K$ has
$r$ distinct nonzero eigenvalue pairs, each of multiplicity two.
Both $O(W)$-conjugate signs occur; they must both be retained for the
unsigned symmetric Gram image. On this locus $x=\pi UU^t$ and $K$
have the same nonzero semisimple spectral data: $x\pi U=\pi UK$,
and $V=\operatorname{im}(\pi U)\oplus\ker U^t$ when $K$ is
invertible. Thus $x$ is a generic CII moment value. Conversely the
same argument for a factorization of a generic $x$ gives a generic
$K$. The smooth maps $\rho$ and $\kappa$ pull back dense open sets
to dense open sets of the corresponding inverse images (on every
component); their inverse images of reduced schemes are reduced.
Taking closures of the common generic locus therefore proves the
actual scheme identity
\begin{equation}\label{eq:r120-cii-torsor}
 \rho^{-1}(\Omega Y\cap Q)=\kappa^{-1}(Y_{\mathrm{dbl}}).
\end{equation}
No global equations for the signed DIII scheme are used in this
argument: $Y_{\mathrm{dbl}}$ here has the reduced orbit-closure structure.

Choose $U_0$ whose first $k-4$ columns occupy $2r-2$ Darboux pairs,
two pairs for each of the $r-1$ distinct nonzero spectral scales,
and whose last four columns are independent isotropic vectors in
the symplectic complement. This is possible precisely in the stated
range $d\geq2$. The resulting $K_0=\kappa(U_0)$ is semisimple, with
one four-dimensional zero block and the specified nonzero clusters.
The first moment $x_0=\pi U_0U_0^t$ has rank $k$, since $U_0$ is
injective and $U_0^t$ is surjective. On the residual symplectic
space its rank is four and its square is zero, hence its partition
is $(2^4,1^{2d-4})$. These are actual points of $Y$: keeping the
nonzero columns fixed, let $E$ be the four residual columns and
choose isotropic dual columns $F_0$ with $E^t\pi F_0=1_4$.
For a skew $4\times4$ matrix $H$, the residual deformation
$E+tF_0H/2$ has skew Gram $tH$. Either of the two generic signed
$\mathfrak{so}_4$ branches therefore deforms $x_0$ to genuine
semisimple CII values. In particular this is not just an abstract
boundary point of a putative equation scheme.

To calculate the actual local ring, take the conjugation slice at
$K_0$. Its centralizer Lie algebra is
\[
 \mathfrak l=\mathfrak{gl}_2^{\,r-1}\oplus\mathfrak{so}_4.
\]
A smooth local subvariety of $O(W)$ transverse to its centralizer,
multiplied with this slice by conjugation, maps \'{e}tale to
$\mathfrak{so}(W)$ at $K_0$: the differential is the direct sum
$[\mathfrak{so}(W),K_0]\oplus\mathfrak l$.
In a neighbourhood separating the eigenvalue clusters (invert the
cross-cluster resultants), each nonzero primary $2\times2$ block
of a generic doubled-spectrum element is a scalar matrix. Being
scalar is closed; taking the reduced closure keeps exactly these
scalar blocks, with $r-1$ independent parameters. The remaining
four-dimensional block lies in the union of the two copies of
$\mathfrak{sl}_2$ in $\mathfrak{so}_4\simeq\mathfrak{sl}_2\oplus
\mathfrak{sl}_2$. In fact in the defining four-dimensional
representation their skew bases $A_i,B_j$ can be chosen as
\[
 \begin{array}{lll}
 A_1=E_{12}^-+E_{34}^-,&A_2=E_{13}^--E_{24}^-,&
 A_3=E_{14}^-+E_{23}^-,\\
 B_1=E_{12}^--E_{34}^-,&B_2=E_{13}^-+E_{24}^-,&
 B_3=E_{14}^--E_{23}^-,
 \end{array}
\]
where $E_{ij}^-=E_{ij}-E_{ji}$. The two triples commute with one
another; each generator squares to $-1_4$ and anticommutes with
the other generators in its triple. The nine products $A_iB_j$
are linearly independent traceless symmetric matrices (equivalently
the tensor product of the two trace-zero endomorphism spaces).
Thus for $H=\sum a_iA_i+\sum b_j B_j$ the entries of
$H^2-\tfrac14\operatorname{tr}(H^2)1_4$ generate exactly the nine
products $a_i b_j$. A semisimple doubled-spectrum element of this
block has scalar square; conversely a generic point of either
linear component has the required spectrum. Their union is reduced,
since $(a_i b_j)=(a_1,a_2,a_3)\cap(b_1,b_2,b_3)$ in the ambient
polynomial ring. Both components are limits of the generic spectral
locus. By the \'{e}tale conjugation map and reduced closure, this is
exactly the germ of $Y_{\mathrm{dbl}}$ on the slice, with the additional
$r-1$ free scalar parameters.

We now descend this calculation to the original moment ring, rather
than merely compare rings after adding an unspecified smooth factor.
Choose an \'{e}tale-local section $\sigma$ of $\rho$ at $U_0$.
Compose $\kappa\sigma$ with the inverse of the above \'{e}tale
conjugation chart after a further \'{e}tale base change, and project
onto $\mathfrak l$. The resulting map from the smooth rank chart
of $Q$ to $\mathfrak l$ is smooth at the chosen point. Indeed the
vertical tangent directions of $\rho$ map by $d\kappa$ precisely
onto the orbit tangent directions $[K_0,\mathfrak{so}(W)]$; these
are killed by projection to the centralizer slice. Since $d\kappa$
is surjective, the projected differential of the section is
surjective as well. The actual image scheme is the inverse image
of the just computed reduced slice, by \eqref{eq:r120-cii-torsor}
and conjugation invariance. Taking completed local rings of this
smooth map introduces exactly
$\dim Q-\dim\mathfrak l$ independent formal parameters, and the
scalar nonzero clusters add $r-1$ further parameters. Their sum is
\[
 s=mk-\frac{k(k-1)}2-(4(r-1)+6)+(r-1)
   =8r(r+d)-r-3.
\]
This proves \eqref{eq:r120-cii-local} over the actual moment value.
It also gives $\dim Y=8pq-r$ at the point, in agreement with the
generic orbit dimension plus $r$ spectral parameters.

Put $D_0=\mathbb C[[z_1,\ldots,z_s]]$,
$D_a=D_0[[a_1,a_2,a_3]]$, $D_b=D_0[[b_1,b_2,b_3]]$.
The ring in \eqref{eq:r120-cii-local} is
$D_a\times_{D_0}D_b$: its pairs have equal constant terms in
$D_0$. The product $D_a\times D_b$ is finite (adjoin $(1,0)$,
an integral idempotent), birational in the total quotient ring,
and normal, hence is its normalization. An element of the fibre
product multiplies every pair of the product into the fibre
product exactly when its common restriction to $D_0$ vanishes.
This computes the conductor as the six-coordinate ideal claimed.
For the excellent original finite-type ring, normalization and the
finite conductor comparison commute with the indicated \'{e}tale
localization and completion. The calculation gives the local
conductor along this stratum, not a presentation of the conductor
at all other points of $Y$. At the generic point of the common
stratum the exact sequence of the two regular three-dimensional
branches onto their common residue field gives depth one by the
local-cohomology sequence. The height is three. Faithfully flat
\'{e}tale localization (or the regular formal-fibre map for the
excellent ring) reflects this $S_2$ failure. Thus $Y$ is genuinely
nonnormal even though this defect occurs in higher codimension.
\end{proof}

The CII signed minors give explicit rational
integral witnesses in the same function field, rather than merely
idempotents on a formal cover. Let $P(u)=\prod_i(u-t_i^2)$ as a
polynomial in the first-moment invariants (with coefficients given by
the Newton identities for $\operatorname{tr}(x^{2j})/4$), and put
$e_0=P(0)$. With the ordered $k$-subsets $\alpha,\beta$ of the ambient
basis, the actual rational functions are
\[
 \Phi_{\alpha}=\frac{\sum_{\beta}\operatorname{Pf}(\pi_{\beta\beta})
                   \det((S_x)_{\alpha\beta})}{e_0}.
\]
On a generic injective frame these equal
$\operatorname{Pf}(K)\det U_{\alpha}/e_0$ by Pfaffian Cauchy--Binet.
Since $\operatorname{Pf}(K)^2=e_0^2$, the identity
$\Phi_{\alpha}\Phi_{\beta}=\det((S_x)_{\alpha\beta})$ holds rationally on $Y$.
The two signs of $\operatorname{Pf}(K)/e_0$ on the two residual
branches are opposite. Choose an invertible row minor of $U_0$.
The two branch restrictions of its $\Phi_{\alpha}$ are opposite nonzero
units at the common point, so $\Phi_{\alpha}$ does not lie in the local
fibre product. It is integral over the first-moment ring. This
recovers the older exact nonmembership witness and identifies its
local mechanism: an integral function separates the two branches.
The product of the two local normalizations is not a global splitting
of the integral moment ring.

For comparison with the polar route, the semisimple zero mirror has
residual theta pair $Sp_{2(d+2)}/(Sp_2\times Sp_{2(d+1)})$ of rank
one. Its generic isotropy stabilizer contains the diagonal $Sp_2$
and $Sp_{2d}$, so this stable representation is not locally free.
Consequently the stable-locally-free Bulois theorem cannot supply
normality of the actual first-moment ring here. The chart above is
at a full-rank nilpotent residual value, not at the semisimple zero
value; it proves the needed distinction through an explicit local
ring, without identifying that ring with the theta symplectic
reduction. For $d=0,1$ the full-rank four-column isotropic
construction is impossible. The signed-frame normalization
in those cases uses the normal Cohen--Macaulay signed DIII base
in Proposition~\ref{prop:r121-diii} (with its low-rank
linear base when $r=1$), and a separate graph transfer; the unit
conductor conclusion under those parents is not a consequence of
this local negative theorem. Nor does Proposition~\ref{prop:r120-cii-defect}
settle the conductor on the lower-rank locus for $d\geq2$.

\medskip
\noindent\emph{A complementary ordered-base-change criterion.}
The ordered parabolic argument admits a useful strengthening that
keeps track of the actual scheme, even for a nonlinear base change.
We state it separately from the signed-ideal proof above; in particular
no new family-level normality claim is inferred merely from the
existence of an ordered cover.
\begin{lemma}[Exact affine base change for an ordered bundle]
\label{lem:r138-affine-base-change}
Let $Q=G/P$ be a flag variety and let $E$ be an algebraic vector bundle
in an exact sequence on $Q$
\[
 0\longrightarrow E_0\longrightarrow E\longrightarrow
 \mathcal O_Q\otimes\af\longrightarrow0,
\]
where $\af$ is a complex vector space. Suppose
$H^i(Q,\Sym^j E_0^*)=0$ for $i>0$ and $j\ge0$.
Put $T=\operatorname{Tot}(E)$, $S'=\C[\af]$ and
$C'=\Gamma(T,\mathcal O_T)$, with the parameter map induced by the
bundle quotient. For any affine $\C$-scheme $Z$ of finite type over
$\af$, the natural map
\[
 C'\otimes_{S'}\C[Z]\longrightarrow
 \Gamma(T\times_{\af}Z,\mathcal O)
\]
is an isomorphism, and all higher cohomology on the right-hand
scheme vanishes. If $Z$ is integral, the ring on either side is a
domain; it is integrally closed if and only if $Z$ is normal.
\end{lemma}
\begin{proof}
The map $T\to Q\times\af$ is a torsor under the pullback of $E_0$;
a local splitting of the bundle sequence trivializes it as an affine
space bundle. Over any affine open of $Q$ trivializing the bundles,
and over every finite intersection of such opens, its coordinate
algebra is flat over $S'$. Choose a finite such cover. Its intersections
are affine since $Q$ is separated; their inverse images in $T$ are
also affine. The resulting bounded Cech complex of $S'$-flat modules
computes the global cohomology on $T$. The filtration on
$\Sym^d E^*$ has quotients $\Sym^j E_0^*\otimes
\Sym^{d-j}\af^*$, so all its higher cohomology vanishes by
hypothesis. Taking the direct sum over $d$ gives vanishing on $T$.

In the Cech complex every positive-degree cohomology group is
therefore zero. Starting at its last term and using the exact
sequences of kernels and images, descending induction shows that
all the kernels are $S'$-flat: the kernel of a surjection of flat
modules onto a flat module is flat. The augmented complex, including
$C'$ in degree zero, thus stays exact after tensoring with any
$S'$-algebra. The tensored Cech complex is precisely the one for
$T\times_{\af}Z$, since all the charts and their intersections are
affine. This proves the asserted natural map and the vanishing,
without any flatness requirement on $Z$ over $\af$.

If $Z$ is integral the base-changed torsor is an integral affine
space bundle over the integral scheme $Q\times Z$. If $Z$ is normal,
it is normal as well (smooth base change from $Z$ followed by a
locally trivial affine space bundle). The global functions of an
integral normal scheme form an integrally closed domain: a fraction
integral over those functions belongs to every local ring, hence
is a global function. Conversely choose a point of $Q$ and a
linear splitting in its fibre. This gives a section over $Z$ of
$T\times_{\af}Z\to Z$. The induced ring homomorphisms exhibit
$\C[Z]$ as a retract of the domain of global functions. A domain
retract of a normal domain is normal: if $a/b\in\Frac(\C[Z])$ is
integral, its image belongs to the bigger ring; applying the
retraction to $b(a/b)=a$ shows that the fraction already belongs
to $\C[Z]$.
\end{proof}

In the DIII ordered-parabolic construction of \suppref{S34},
$E_0=T^*Q$ and $E=G\times^P(\af+\mathfrak u)$, where the actual
signed $\af$ is used, not the entire Levi centre (in odd rank the
latter contains an extra $SO_2$ direction). The marked Richardson
resolution and normality of its actual nilpotent image give the
vanishing hypothesis by Grauert--Riemenschneider, because the
canonical bundle of $T^*Q$ is trivial. Generation and Weyl descent give
$C'=\mathcal{D}\otimes_S S'$ in this signed model. Under these hypotheses, Lemma~\ref{lem:r138-affine-base-change}
then proves exact scheme base change for arbitrary affine parameter
schemes over the ordered Cartan section, not just linear sections.
For an integral parameter scheme, normality of its ordered base
change is equivalent to its own normality. This conclusion concerns
the ordered ring, not the ordinary cotangent fibre; arbitrary
nonreduced parameter schemes do not give normal rings. For the DIII
classification we use only the ordered linear-base-change statement of
\suppref{S34}. The extension to arbitrary parameters and the assertion
that every geometric scalar fibre has rational singularities are treated
separately in \suppref{S33}; neither is needed for the DIII classification.
The retract argument above gives the converse normality implication
under the stated hypotheses, without requiring a generic or regular parameter.

\subsection*{CII: the complete signed-frame normalization}
The normal Cohen--Macaulay signed base yields the frame normalization once the dimension and local regularity assertions are verified on the entire frame scheme, including frames of nonmaximal rank.

\begin{proposition}[Global CII normalization and the small imbalances]
\label{prop:r121-cii-normalization}
Set $r=\min(p,q)\geq1$, $d=|p-q|$, $k=4r$, and let $V$ have
symplectic dimension $k+2d$ with matrix $\Omega$ and $\pi=\Omega^{-1}$.
For the actual CII moment image $Y$ put $A=\mathbb C[Y]$,
$S_x=\Omega x$, and
\[
 P_x(u)=\prod_{i=1}^r(u-t_i^2),\qquad e_x=P_x(0)
\]
on the generic doubled spectrum, extended polynomially by Newton
identities. For ordered $k$-subsets $\alpha,\beta$ set
\[
 \Phi_{\alpha}=\frac{\sum_{\beta}\operatorname{Pf}(\pi_{\beta\beta})
                    \det((S_x)_{\alpha\beta})}{e_x}.
\]
Then the complete normalization is
\[
 \overline A=A[\Phi_{\alpha}]=A+\sum_{\alpha} A\Phi_{\alpha},
 \qquad \Phi_{\alpha}\Phi_{\beta}=\det((S_x)_{\alpha\beta}).
\]
The image is normal if and only if $d\leq1$; for these imbalances
both Serre conditions hold and the conductor is $A$. For $d\geq2$
the defect has the actual local form in
Proposition~\ref{prop:r120-cii-defect}, and the global conductor
contains the entries of $\Omega x^2 Q_x(x^2)$, where
$Q_x(u)=(P_x(u)-e_x)/u$ is a polynomial. In these nonnormal
cases the nonnormal locus has exactly codimension three and $A$
is $R_1$ (but not $S_2$). No equality with this conductor
subideal is asserted.
\end{proposition}
\begin{proof}
Let $W=\mathbb C^k$ carry an oriented orthogonal form, taken to be
$I_k$. Denote by $D^+\subset\mathfrak{so}(W)$ the signed DIII
image for $SO(4r)/U(2r)$, choosing the orientation so that
$\operatorname{Pf}(K)=e_x$ on the corresponding regular spectrum.
Conjugation by an orthogonal reflection gives the other sign;
both sign choices have the normality and Cohen--Macaulay property
of Proposition~\ref{prop:r121-diii}. For $r=1$, the two possible
signed bases are the two linear $\mathfrak{sl}_2$ factors of
$\mathfrak{so}_4$, as in the mirror computation, so these properties
hold there as well. Consider the actual scheme
\[
 Z=\{(U,K)\in\operatorname{Hom}(W,V)\times D^+:
                            U^t\pi U=K\}.
\]
It is the base change of the skew Gram morphism
$\gamma:U\mapsto U^t\pi U$ by the closed signed image.

Write $m=k+2d$. Over a Gram value with radical dimension $2s$,
split off a nondegenerate subspace of dimension $k-2s$ in $W$.
Its symplectic embeddings into $V$ form a smooth homogeneous
space; after such an embedding, the remaining columns are a
$2(d+s)$-by-$2s$ matrix $M$ satisfying $M^t\pi' M=0$ in the
symplectic complement. The full scheme of embeddings is the
associated bundle of this scheme of matrices: the symplectic
isometry group is transitive on the nondegenerate embeddings,
and trivializing its homogeneous bundle recovers exactly the
remaining Gram equations. Thus the fibres are geometrically
integral and normal by the natural symplectic nullcone theorem
of Pandey--Tarasova--Walther \cite{R121PTW}, Theorem 3.6 and
Corollary 3.7. This is the scheme cut out by the entries of the
alternating Gram, not an imposed radical replacement.

For clarity the dimension can be counted directly. If the remaining
matrix has rank $t$, its image is an isotropic $t$-plane and the
space of surjections onto it has dimension $2st$. The isotropic
Grassmannian contributes
$t(2(d+s)-t)-t(t-1)/2$. The sum is maximal at
$t=\min(2s,d+s)$ (check successive differences, which are positive
up to this endpoint). Adding the nondegenerate embedding dimension
gives the ordinary fibre dimension $mk-k(k-1)/2$ plus
\[
 j(s,d)=\begin{cases}0,&s\leq d+1,\\
                      (s-d)(s-d-1)/2,&s>d+1.
        \end{cases}
\]
In particular every jumping fibre occurs at $s\geq2$.

We verify that its inverse image cannot be a divisor or an extra
component. In the signed base a zero primary cluster has dimension
$4a$. Let $h_i$ be the Jordan column lengths in that cluster,
padded by zeros through $2a$, and $o$ the number of odd Jordan
parts. The actual annihilator $P_K(K^2)=0$ in the even DIII
base bounds its block length by $2a$, and $h_1=2s$.
The orthogonal centralizer formula on the zero block is
$\frac12(\sum_i h_i^2-o)$. Each nonzero primary pair of multiplicity
$2b$ has block length at most $b$ and hence general linear
centralizer dimension at least $4b$ by Cauchy--Schwarz on its
column lengths. At least $a$ independent scalar parameters have
been lost. The corresponding signed-base stratum therefore has
codimension at least
\[
 c=a+\tfrac12\left(\sum_{i=1}^{2a}(h_i-2)^2-o\right).
\]
Here $\sum h_i=4a$, $o\leq2s$ and $a\geq\lceil s/2\rceil$.
If $s\geq3$ this gives
\[
 c-j(s,d)\geq \lceil s/2\rceil+2(s-1)^2-s-\tbinom{s}{2}\geq4.
\]
If $s=2$ and $a=1$, the zero partition is $(1^4)$, giving
$c\geq3$. If $s=2$ and $a\geq2$, $h_1-2=2$ while all other
integer deviations sum to $-2$, so the sum of their squares is
at least two. Thus the centralizer excess is at least one;
being an even orbit-dimension difference, it is at least two.
Again $c\geq3$. Since $j(2,d)\leq1$, the inverse image of the
jumping locus has codimension at least two in the expected
total dimension. These estimates apply even at multiple nonzero
collisions, which can only add to the centralizer excess.

Put $b_0=k(k-1)/2$. The expected dimension of $Z$ is
$\dim D^++mk-b_0$. The generic skew Gram fibre has this relative
dimension and is smooth and geometrically integral; every vertical
stratum over a proper closed subset of the base has smaller total
dimension by the preceding bounds (the nonjumping fibres add
no excess). In the Cohen--Macaulay product $D^+\times\operatorname{Hom}(W,V)$
the $b_0$ Gram equations therefore have height $b_0$. They form
a regular sequence at the common homogeneous vertex; the Koszul
homology is supported on a closed conical locus, so exactness
there implies exactness everywhere. The scheme $Z$ is consequently
Cohen--Macaulay and pure of the expected dimension. Its dense
invertible-Gram open is integral by smoothness and geometrically
integral fibres over an integral base. Purity excludes all vertical
components; generic reducedness and $S_1$ now give an integral
scheme. At every height-one point the Gram value is in the
nonjumping locus. The ambient Gram map is flat over this locus by
miracle flatness (smooth source and target and the expected fibre
dimension), and flatness persists under this base change. Both
base and fibre local rings have dimension at most one at such a
point, by the flat dimension formula. Their normality gives
regularity, which lifts along the flat local map. Thus $Z$ is
$R_1$ as well as $S_2$, hence normal.

The first-moment map is $x=\pi UU^t$. On the dense invertible-Gram
open, the nonzero spectra of $x$ and $K$ agree with their complete
Jordan structure, and the remaining zero space is complementary.
This is precisely the dense semisimple CII spectrum, and every
such spectrum is attained by embedding a nondegenerate frame
with its chosen Gram. Thus the image closure is the actual $Y$.
The orthogonal first fundamental theorem for $SO(W)$ says that
entries of $UU^t$ and the oriented $k$-minors of $U$ generate its
invariants on all frames. Restriction to the closed $SO(W)$-stable
scheme $Z$ is surjective on invariants by reductivity; eliminating
$K$ identifies its coordinate ring with a quotient of the frame
ring. Therefore $\mathbb C[Z]^{SO(W)}$ is generated by the actual
moments and $w_{\alpha}=\det U_{\alpha}$. Pfaffian Cauchy--Binet on the invertible
open gives $N_{\alpha}=\operatorname{Pf}(K)w_{\alpha}=e_x w_{\alpha}$ for the displayed
numerator $N_{\alpha}$, and ordinary Cauchy--Binet gives
$w_{\alpha}w_{\beta}=\det((S_x)_{\alpha\beta})$. These identities show that this invariant
ring embeds in the function field of $Y$, is finite over $A$, and
is exactly the indicated algebra of rational functions. Since
invariants of a normal domain are integrally closed in their
function field, it is $\overline A$.

For $d=0$, there is a single volume minor and the Pfaffian identity
$\operatorname{Pf}(K)=\operatorname{Pf}(\pi)\det U$ makes it polynomial.
For the remaining case use the exterior contraction $\iota_\pi$
by the alternating form on columns. On the invertible-Gram open,
contracting the oriented frame volume $2r-1$ times gives a fixed
nonzero constant times
$\operatorname{Pf}(K)UK^{-1}U^t$ as an alternating two-tensor
(the identity follows in a Darboux basis of the Gram form).
Using $P_x(K^2)=0$ gives $e_xK^{-1}=-KQ_x(K^2)$, and
$\Omega x^a=UK^{a-1}U^t$ for $a\geq1$. Hence the contraction
is, up to that fixed constant, $-\Omega x^2Q_x(x^2)$, polynomial
in $x$. In dimension $4r+2$ ($d=1$), the symplectic Lefschetz
isomorphism identifies this contraction $\Lambda^{4r}V\to\Lambda^2V$
as invertible. All volume minors are then polynomial and
$A=\overline A$. In any dimension each entry of the contraction
is a linear combination of the $\Phi_{\alpha}$ and belongs to $A$;
its products with every $\Phi_{\beta}$ lie in $A$ by the quadratic
identities. These entries are thus in the conductor. The
opposite limits in Proposition~\ref{prop:r120-cii-defect} rule
out equality $A=\overline A$ for every $d\geq2$.

There is also a direct estimate on the nonnormal locus in the
original image, not just in the normalized frame scheme. Let
$T=\Omega x^2Q_x(x^2)$ be the polynomial contraction just used.
For $s=0$ it is nonzero since $K$ is invertible and $U$ injective;
for $s=1$ and injective $U$ it is again nonzero: the polynomial
Pfaffian cofactor matrix of a skew form of corank two is nonzero,
and applying $U$ on both tensor factors preserves that property.
The polynomial contraction identity holds also on this locus by
density. Thus every frame above the common zero set of the entries
of $T$ has either $s\geq2$, or $s=1$ and a rank deficiency.

To pass the dimension bound to the actual image, let the residual
matrix have rank $t$ and put $\ell=2s-t=k-\operatorname{rank}U$.
With $f(t)$ the isotropic rank-stratum dimension counted above,
the codimension of this frame stratum in $Z$ is at least
$c+f(2s)-f(t)$, where the expression $f(2s)$ is the ordinary
expected dimension, even when that rank is not attainable.
The Lie stabilizer of $U$ in $SO(W)$ consists of skew operators
with image contained in $\ker U$; under the orthogonal tensor
identification it is $\Lambda^2\ker U$, of dimension
$\binom\ell2$. Hence every fibre of the invariant first-moment
map on this stratum contains an orbit of dimension
$b_0-\binom\ell2$. As $\dim Y=\dim Z-b_0$, the image stratum
has codimension at least
\[
 c+f(2s)-f(2s-\ell)-\tbinom\ell2
       =c+\ell(\ell+2d-2s+1).
\]
This bound does not presume that all smaller-rank frame orbits
are closed. Necessarily $\ell\geq\max(0,s-d)$. The quadratic
expression in $\ell$ is bounded below by $-2j(s,d)$ on this
integer interval. For $d\geq2$, if $s=2$ then $j=0$ and $c\geq3$;
if $s\geq3$ then
\[
 c-2j(s,d)\geq\lceil s/2\rceil+2(s-1)^2-s-(s-2)(s-3)
                   =\lceil s/2\rceil+s^2-4\geq3.
\]
For $s=1$ a deficient frame has $\ell\geq1$ and $c\geq1$,
so its image codimension is at least $1+2d\geq5$.
There are finitely many Jordan and rank patterns, and the
invariant quotient maps surjectively onto its spectrum and
then finitely onto $Y$. Thus the common zero set of the entries
of $T$ in $Y$ has codimension at least three. Because these
entries are conductor elements, $A$ coincides with its
normalization outside that set. In particular all height-one
local rings of $A$ are regular. The full-rank local two-branch
example already proved gives a codimension-three nonnormal locus;
therefore the nonnormal locus has precisely codimension three.
This recovers $R_1$ for the nonnormal family by an actual global
conductor-support estimate.
\end{proof}

The normalization theorem therefore gives the CII algebra in degrees $1$ and $2r$ in the stated signed-frame scope. In the nonnormal cases the height-three local defect rules out $S_2$, although $R_1$ holds.

\begin{proposition}[Direct compact realization of the oriented generators]
\label{prop:r127a-cii-direct}
In the actual CII tangent model let $a=2r$, $b=2(r+d)$ and
$V=E\oplus F$ with those dimensions. Use Darboux form
$\Omega=\operatorname{diag}(J_E,J_F)$ and $\pi=\Omega^{-1}$.
If $S_x=\Omega x=\left(\begin{smallmatrix}0&C^t\\ C&0\end{smallmatrix}\right)$,
put $L=\operatorname{diag}(I_a,C)$ (a rectangular matrix) and
$H_0=\left(\begin{smallmatrix}0&I_a\\ I_a&0\end{smallmatrix}\right)$.
The normalized oriented $4r$-minors of the actual moment ring pull
back to the coefficients of the exterior product of the columns of
$g^{-t}L$ on $G\times^H\mathfrak p$. These are polynomial Killing
integrals of degree $2r$, also at rank-deficient tangent vectors,
and have the compact real form given by $\Lambda^{4r}(\Omega\circ
\text{complex conjugation})$ on the dual exterior space.
\end{proposition}
\begin{proof}
This independent direct proof is from \suppref{S27}.
One has $S_x=LH_0L^t$, $\det H_0=1$ and
$K=L^t\pi L=\operatorname{diag}(\pi_E,C^t\pi_F C)$.
Cauchy--Binet twice gives the actual polynomial identity
\[
 \sum_{\beta}\operatorname{Pf}(\pi_{\beta\beta})\det((S_x)_{\alpha\beta})
   =\det L_{\alpha}\operatorname{Pf}(K),
\]
where $\alpha$ is fixed and $\beta$ runs over ordered increasing $4r$-subsets. In the
Darboux convention the monic reduced spectral polynomial is
$P(u)=\operatorname{Pf}(C^t\pi_F C-u\Omega_E)/\operatorname{Pf}(-\Omega_E)$:
its square is $\det(uI-x^2|_E)$, and the trace power sums of $x^{2j}$
are twice those on $E$. Thus $P(0)=\operatorname{Pf}(K)$, with the
sign fixed since $\operatorname{Pf}(\pi_E)=(-1)^r$. On the dense
open $P(0)\ne0$ the actual rational normalized minor equals
$\det L_{\alpha}$; the polynomial formula extends to every tangent vector.
For $h=\operatorname{diag}(h_E,h_F)$ in the symplectic isotropy,
$C'=h_F^{-t}Ch_E^{-1}$ and
$L(C')=h^{-t}L(C)\operatorname{diag}(h_E^t,h_E^{-1})$.
The right factor has determinant one, so the wedge descends.
Along the geodesic $[g\exp(tx),x]$ (up to the fixed metric scale),
$x^t L=-LH_0K$ and $\operatorname{tr}(H_0K)=0$.
The derivative of a column wedge with $\dot L=LM$ is
$\operatorname{tr}(M)$ times the wedge, by multilinearity, without
any injectivity assumption. Hence its geodesic derivative vanishes.
Finally on the compact form $CJ_E=J_F\bar C$ and
$\Omega\bar L=L\operatorname{diag}(J_E,J_E)$, whose right factor
again has determinant one. The induced conjugate-linear map on
the even exterior power squares to one, fixing the wedge; compact
symplectic dual action preserves it. Polarization identifies the
fixed real components with genuine real Killing tensors.
\end{proof}
In particular this construction of the additional integrals does
not depend on normality of the signed frame base or the common
normalization theorem. Those remain relevant to the exhaustive
algebra presentation. A complex full-column-rank isotropic $C$
can satisfy $P(0)=0$ while the wedge is nonzero; vanishing of the
denominator must not be substituted for vanishing of the integrals.

\subsection*{Where hidden tensors really appear}
Complex projective spaces are not representative of every projective
family.  Matveev and Nikolayevsky constructed hidden \emph{quadratic}
Killing tensors on $\mathbb{HP}^n$ for $n\ge3$, a rank-one subfamily
of CII \cite{MatveevNikolayevsky2024}.  Proposition~\ref{prop:r120-cii-defect} independently establishes the corresponding nonnormality of the actual Noether image for $|p-q|\geq2$, without invoking the Killing bridge for that direction. The common normalization theorem then connects this defect to the same intrinsic Killing algebra under its stated hypotheses.
This is a genuine contrast: the algebraic enlargement is not just a
possible repair of an abstract singularity; in these examples it
records a real additional geodesic integral.

\subsection{The classical all-degree classification}\label{sec:mr147-classical-core}
We state the classification for the seven standard compact families.
Write $\mathcal{D}$ for the reduced moment-coordinate algebra.
\begin{theorem}[Classical generator classification]\label{thm:mr147-classical-core}
For the standard compact symmetric metrics, up to common positive
scaling, the complexified graded Killing algebras are as follows.
For AI, $SU(n)/SO(n)$, $n\ge2$, the algebra is $\C[\mathfrak{sl}_n]$;
for AII, $SU(2n)/\operatorname{Sp}(n)$, $n\ge2$, it is the normal
reduced doubled-spectrum closure in $\mathfrak{sl}_{2n}$;
for AIII it is the prime quotient \eqref{eq:r114-aiii-ring};
for oriented BDI, $SO(p+q)/(SO(p)\times SO(q))$, it is the normal
Pfaffian ring of alternating matrices of rank at most $2r$,
$r=\min(p,q)$; for CI, $\operatorname{Sp}(n)/U(n)$, it is
$\C[\mathfrak{sp}_{2n}]$; and for DIII, $SO(2n)/U(n)$, $n\ge3$,
it is the normal reduced \emph{signed} moment closure.
In each of these six cases the algebra equals $\mathcal{D}$.
For CII, $\operatorname{Sp}(p+q)/(\operatorname{Sp}(p)\times
\operatorname{Sp}(q))$, one has
\[
 \K^\bullet_{\C}=\mathcal{N}
 =\mathcal{D}[\Phi_{\alpha}]=\mathcal{D}+\sum_{\alpha} \mathcal{D}\Phi_{\alpha},\qquad \deg\Phi_{\alpha}=2r.
\]
Here $d=|p-q|$; for $d\le1$ the ring equals $\mathcal{D}$, whereas for
$d\ge2$ there are additional generators in degree $2r$ and none
in smaller positive degrees. The real statements follow via the
actual real moment and wedge pullbacks. The point cases have only
constants; CI starts at $n=1$, DIII at $n=2$ by its sphere model,
and BDI includes the circle and the standard product metric when
$p=q=2$. For AIII, BDI and CII both parameters are positive.
\end{theorem}
\begin{proof}
We specify the direct core inputs, which in particular distinguish
normality of the actual reduced image from normality of an auxiliary
quotient. For AI the smooth affine variety of symmetric forms $B$ with
$\det B=1$ is the algebraic homogeneous space $SL_n/SO_n$: the map
$g\mapsto g^{-t}g^{-1}$ is transitive on geometric points (an
orientation can be adjusted by an orthogonal reflection), with
smooth scheme stabilizer $SO_n$ and surjective differential
$a\mapsto-(a^t+a)$. The associated bundle is therefore the actual
incidence $(A,B)$ with $A^tB=BA$, via fpqc local frames. Its moment
is $A$ and the geodesic derivation is $\dot B=-2BA$, $\dot A=0$.
Jordan reversal on each block gives a symmetric invertible $B$ for
every trace-zero $A$ after scalar normalization; no global section
is asserted. The entire geometric generic fibre is the Laurent
torus $\prod_i b_i=1$, and a character $b^a$ has weight
$-2\sum_i a_i\lambda_i$. Only multiples of the trace relation give
zero, so the regular kernel on the geometric generic fibre is the
field of constants. Exactness under field extension descends it
to the original fraction field. If the descended function is
$P/Q$ in lowest terms in the polynomial ring, each irreducible
factor of $Q$ has a zero where $P$ is nonzero; actual complex
surjectivity gives a point of the incidence above it, contradicting
$QF=P$. Hence $Q$ is constant. With the actual compact representation
algebraization and real descent this proves AI directly
\suppref{S51, S67}.
For AII the reduced doubled-spectrum proof and the actual
alternating-form fpqc descent are those of
Proposition~\ref{prop:r116-aii}. They use neither the unradicalized
entry ideal nor connectedness of all special fibres.
For AIII the determinantal and odd-coefficient ideal in
Proposition~\ref{prop:r114-aiii} is the R7 ideal. In the full-rank
factorization chart the compressed matrix controls the spectral
conditions. The maximal cyclic strata meet every prime divisor;
the complete intersection in the determinantal Cohen--Macaulay ring
is normal. The generic fibre of the actual involution incidence
$J^2=1$, $AJ+JA=0$, $\operatorname{tr}J=p-q$ (interchanging the signs
if the factors are exchanged) is a Laurent torus, with one free unit
for each nonzero eigenpair and the forced zero-space involution.
Generic nontrivial weights and divisor coverage give regular descent
\suppref{S53}. For BDI the Pfaffian rank ring is the normal
symplectic Gram invariant ring by the symplectic first and second
fundamental theorems; that auxiliary Gram map is not the physical
cotangent map. For $p=r\le q$, the actual source uses oriented
$p$-planes with nondegenerate form, or orthogonal involutions
anticommuting with the moment and normalized volume in the plus
space. Over the ordered generic field, choose hyperbolic
$\pm\lambda_i$ eigenpairs $e_i,f_i$ with $(e_i,f_i)=1$.
The plus lines are spanned by $e_i+z_i f_i$, $z_i\ne0$; on the
nullspace the involution is $-1$. Their squared volume is
$2^r\prod_i z_i$. If $c$ is the coefficient of the normalized
volume, $c^2 2^r\prod_i z_i=1$; after a constant scaling of $c^{-1}$
the orientation equation is $w^2=\prod_i z_i$. Eliminating one
$z_i$ identifies the whole geometric generic fibre with a Laurent
torus, not two copies of an unoriented fibre. Its finite-index
character lattice has nonzero geodesic weights on every nontrivial
character because the generic $\lambda_i$ are independent. Thus
regular invariants descend to the fraction field of the Pfaffian ring.

For actual divisor coverage, on rank $2r$ the radical of the support
has dimension equal to the number of nontrivial null Jordan chains.
If this radical has dimension at most one, there is at most one
nontrivial null chain, necessarily of odd length $2a+1$ by parity of
the skew rank. Its nondegenerate cyclic subspace has an orthogonal
anticommuting involution given on the chain by
$S(A^jv)=(-1)^{j+1}A^jv$, with plus dimension $a$; take the
remaining null part negative. On the nonzero primary pairs use
Jordan reversal. This gives a reached point, with a choice of
orientation on the nondegenerate plus space. In the rank-$2r$
support Grassmannian the radical-$s$ locus has codimension
$s(s+1)/2$; the rank-drop locus in the Pfaffian variety has
codimension $2(q-r)+1$. Thus for $q>r$ the nonreached locus has
codimension at least three. For $q=r$, a generic point of the
Pfaffian divisor has rank $2r-2$ and a nondegenerate two-dimensional
nullspace; give it one plus and one minus line. For $r=1$ the
zero point is reached directly. Every prime divisor is therefore
met in a dense open of reached points. In the normal ring, if a
descended function has a pole $t^{-m}u$ at such a divisor, shrink to
an open where $t$ is a local equation and $u$ a unit. At an actual
preimage point the regular identity $t^mF=u$ is impossible.
The intersection of the height-one local rings gives regularity,
and compact algebraization gives the stated algebra. This argument uses
the extended BDI reached-locus proof (R4(B), distinct from R4(A))
\suppref{S54, S74}.
For CI, use the space of ordered transverse Lagrangian pairs,
equivalently antisymplectic involutions $S$ with $Sx=-xS$.
On each nonzero primary pair $x=\operatorname{diag}(A,-A^t)$,
a symmetric invertible Jordan reversal form $R$ with $RA=A^tR$
gives $S=\left(\begin{smallmatrix}0&R^{-1}\\R&0\end{smallmatrix}\right)$.
On the zero primary part use the symplectic $\mathfrak{sl}_2$-module
decomposition $\bigoplus_d L_d\otimes M_d$. The invariant form on
$L_d$ has symmetry $(-1)^{d-1}$, with the opposite symmetry on $M_d$.
Chain parity $P_de_i=(-1)^ie_i$ anticommutes with the nilpotent;
for even $d$ use $P_d\otimes1$ and for odd $d$ use $P_d\otimes T$,
where $T$ is an antisymplectic involution of the symplectic $M_d$.
Each block is an antisymplectic involution, so every $x$ is reached
by the actual incidence. On the generic $\pm\lambda_i$ eigenpair
planes the only free entries of $S$ are $z_i,z_i^{-1}$, giving the
whole geometric torus; the geodesic weights $2\sum a_i\lambda_i$
are nonzero for nonzero integral exponent vectors. The regular
kernel is constant on this torus, hence descends to the fraction
field. The surjective incidence and the UFD pole test prove
polynomiality \suppref{S55, S70, S71}. For DIII the
normality, freeness and central fibre of the actual signed R7
presentation (Proposition~\ref{prop:r121-diii}) combine with the
reached R15 origin, the generic R30 comparison and the R33
splitting criterion (Proposition~\ref{prop:mr144-split-image}). The
compact descent argument of R31 completes generation. The splitting
criterion of R33 applies here to the signed R7 model with the above
normality and zero-fibre properties \suppref{S57}. No stronger gradient
ideal or all-scalar-fibre hypothesis is needed. Finally the signed-frame
normalization and its actual compact wedge realization in
Propositions~\ref{prop:r121-cii-normalization} and
\ref{prop:r127a-cii-direct} give the CII module formula, with the
independent R11/direct compact proof and the signed-frame parents
bound in \suppref{S56}. The real descent and the small-rank cases
are those in the separate scope proof \suppref{S58}.
The global-form argument also covers all globally
symmetric quotient forms of AI and AII. In both cases the
normalizer quotient $N_U(H)/H$ is $\mu_n$: the symmetric-form
similarity multiplier obeys $\lambda^n=1$ in AI by the determinant,
and in AII by the Pfaffian. Every such multiplier is realized.
The isotropy normalizer acts by free equivariant right translations;
the point symmetry inverts the multiplier and hence preserves each
subgroup. Conversely the deck transformations of a globally symmetric
quotient commute with the connected transvections, so are in that
normalizer quotient. Thus the deck groups are exactly $\mu_a$ with
$a\mid n$. All degree-one moment functions descend, so the already
proved generator algebras are unchanged \suppref{S58}.
These are all-degree statements on the standard models and these
specified global forms, not on arbitrary deformations or unspecified
quotients. The seven family proofs are documented in
\suppref{S50}.
\end{proof}

\section{The exceptional symmetric spaces}
\label{sec:models}
The same dimension formula that governed the maximal-rank classical spaces settles five exceptional pairs at once. For the others, the image boundary calls for a more detailed study of integral covariants.

For each row we take the full fixed group $K=U^\theta$ inside the
simply connected compact group $U$ of the displayed simple type, and
the normal metric from $-B_{\uf}$. The isotropy Lie algebra column
merely identifies the Cartan involution class; it is not permission
to substitute an unverified isogenous subgroup, a smaller action, or
a deformed metric.  Let $n=\dim M$, $r=\dim\af$, and $Y$ be the
closure of the \emph{original} complex moment image.
The uniform theorem applies \emph{before} any computation of a
particular Weyl group, moment-fibre component count, or external
signed coordinate representation.

\begin{center}
\small
\begin{tabular}{@{}llrrrr@{}}
\toprule
Type & isotropy Lie algebra $\hf$ & $n$ & $r$ & $\dim\g$ & $\dim Y$\\
\midrule
EI & $C_4$ & 42 & 6 & 78 & 78\\
EII & $A_5+A_1$ & 40 & 4 & 78 & 76\\
EIII & $D_5+\C$ & 32 & 2 & 78 & 62\\
EIV & $F_4$ & 26 & 2 & 78 & 50\\
EV & $A_7$ & 70 & 7 & 133 & 133\\
EVI & $D_6+A_1$ & 64 & 4 & 133 & 124\\
EVII & $E_6+\C$ & 54 & 3 & 133 & 105\\
EVIII & $D_8$ & 128 & 8 & 248 & 248\\
EIX & $E_7+A_1$ & 112 & 4 & 248 & 220\\
FI & $C_3+A_1$ & 28 & 4 & 52 & 52\\
FII & $B_4$ & 16 & 1 & 52 & 31\\
GI & $A_1+A_1$ & 8 & 2 & 14 & 14\\
\bottomrule
\end{tabular}
\end{center}

The restricted-root data of the exceptional rows are as follows.
For $BC_r$ the multiplicities follow the convention of the classical
table; for $F_4$ the entries are (short, long), for $C_3$ they are
(short $e_i\pm e_j$, long $2e_i$). Uniform systems have one entry.
\begin{center}
\small
\begin{tabular}{@{}llll|llll@{}}
\toprule
Type & $\Sigma$ & $m_\alpha$ & $r$ & Type & $\Sigma$ & $m_\alpha$ & $r$\\\midrule
EI & $E_6$ & $1$ & 6 & EVII & $C_3$ & $(8,1)$ & 3\\
EII & $F_4$ & $(2,1)$ & 4 & EVIII & $E_8$ & $1$ & 8\\
EIII & $BC_2$ & $(6,8,1)$ & 2 & EIX & $F_4$ & $(8,1)$ & 4\\
EIV & $A_2$ & $8$ & 2 & FI & $F_4$ & $(1,1)$ & 4\\
EV & $E_7$ & $1$ & 7 & FII & $BC_1$ & $(\text{--},8,7)$ & 1\\
EVI & $F_4$ & $(4,1)$ & 4 & GI & $G_2$ & $1$ & 2\\
\bottomrule
\end{tabular}
\end{center}
These data use the compact-dual restricted roots in
\cite{Helgason2001}; the identity $n=r+\sum m_\alpha$ checks every
row against the tangent dimensions above. It is a check of the
conventions, not an independent derivation of the root classification.
In particular, EII, EVI and EIX have the same restricted reflection
system $F_4$ but different wall jumps, respectively $(2,1)$,
$(4,1)$ and $(8,1)$. They cannot be assigned the same local-ring
proof solely on that basis.

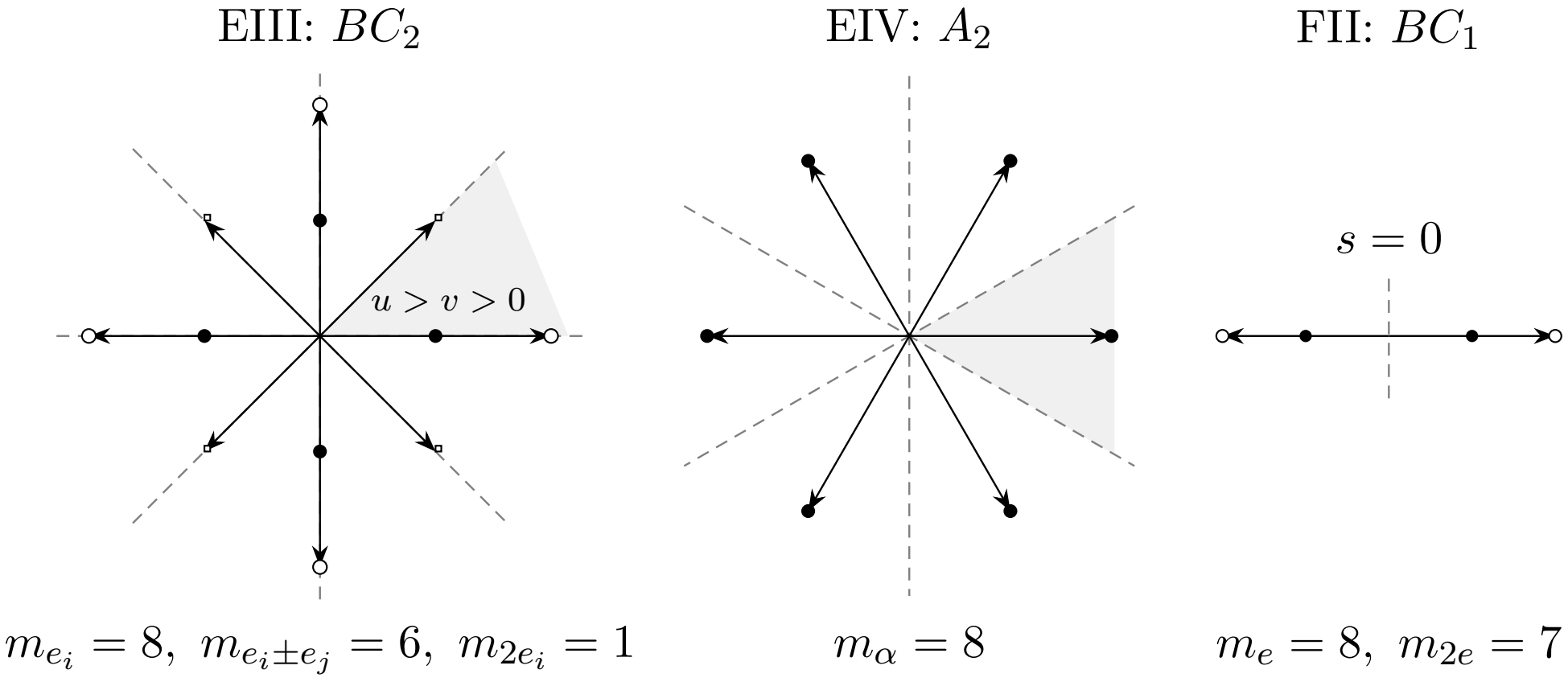
\begin{figure}[htbp]
\centering
\begin{tikzpicture}[scale=.95,>=Stealth,root/.style={->,line width=.45pt},mirror/.style={densely dashed,gray,line width=.45pt}]
% EIII: one coordinate unit, two coordinate units, and diagonal roots.
\begin{scope}[xshift=-4cm]
 \fill[gray!12] (0,0)--(2.15,0)--(1.52,1.52)--cycle;
 \draw[mirror] (-2.28,0)--(2.28,0);
 \draw[mirror] (0,-2.28)--(0,2.28);
 \draw[mirror] (-1.62,-1.62)--(1.62,1.62);
 \draw[mirror] (-1.62,1.62)--(1.62,-1.62);
 \foreach \ang in {0,90,180,270}{
   \draw[root,black] (0,0)--(\ang:2);
   \fill[white,draw=black] (\ang:2) circle (1.7pt);
   \fill[black] (\ang:1) circle (1.7pt);
 }
 \foreach \ang in {45,135,225,315}{
   \draw[root] (0,0)--(\ang:1.41421356);
   \draw[fill=white] (\ang:1.41421356) rectangle ++(.05,.05);
 }
 \node[above] at (0,2.35) {EIII: $BC_2$};
 \node[below] at (0,-2.38) {$m_{e_i}=8,\ m_{e_i\pm e_j}=6,\ m_{2e_i}=1$};
 \node[font=\scriptsize,anchor=south west] at (.30,.06) {$u>v>0$};
\end{scope}
% EIV: roots and perpendicular mirrors, equally long.
\begin{scope}[xshift=1.1cm]
 \fill[gray!12] (0,0)--(-30:2.05)--(30:2.05)--cycle;
 \foreach \ang in {30,90,150}{\draw[mirror] (\ang:2.25)--({\ang+180}:2.25);}
 \foreach \ang in {0,60,120,180,240,300}{\draw[root] (0,0)--(\ang:1.75);\fill (\ang:1.75) circle (1.7pt);}
 \node[above] at (0,2.35) {EIV: $A_2$};
 \node[below] at (0,-2.38) {$m_\alpha=8$};
\end{scope}
% FII: real line, scaled vertically for labels.
\begin{scope}[xshift=5.25cm,scale=.72]
 \draw[mirror] (0,-.75)--(0,.75);
 \draw[root] (0,0)--(2,0);\draw[root] (0,0)--(-2,0);
 \foreach \t in {-2,2}{\draw[fill=white] (\t,0) circle (2.1pt);}
 \foreach \t in {-1,1}{\fill (\t,0) circle (2.1pt);}
 \node[above] at (0,3.25) {FII: $BC_1$};
 \node[above] at (0,.8) {$s=0$};
 \node[below] at (0,-3.31) {$m_e=8,\ m_{2e}=7$};
\end{scope}
\end{tikzpicture}
\caption{Three low-rank restricted root systems, with dashed reflecting
hyperplanes and one shaded chamber in rank two. In $BC_r$ filled
axis points denote $e_i$, open circles $2e_i$, and diagonal endpoints
$e_i\pm e_j$. The distinct EIII mirror jumps are $9$ and $6$;
EIV has jump $8$ at each generic mirror, and FII has jump $15$ at
its origin. The corresponding semisimple image-stratum codimensions
are $19,13$, $17$ and $31$, respectively. The pictures describe the differential of the original
moment map by \eqref{eq:r138-root-jump}, not a scheme normalization.}
\label{fig:r138-roots}
\end{figure}

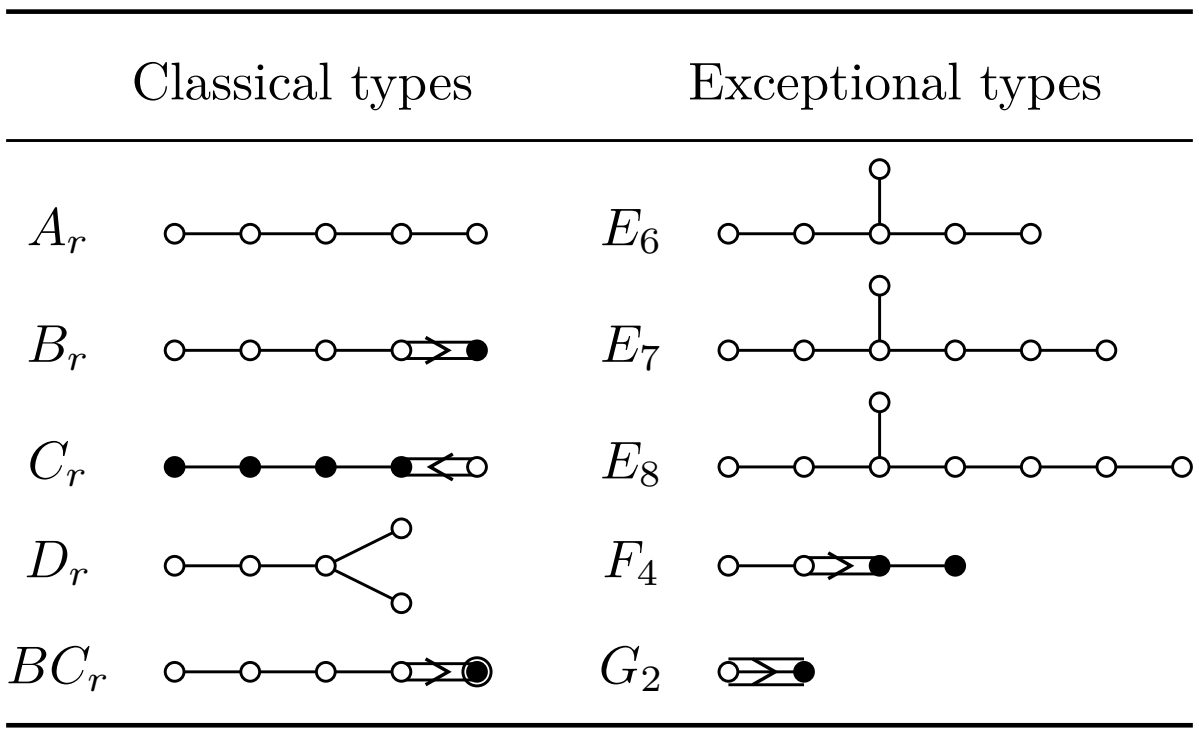
\begin{figure}[htbp]
\centering\small
\setlength{\tabcolsep}{5pt}
\renewcommand{\arraystretch}{1.55}
\begin{tabular}{@{}cl@{\qquad}cl@{}}
\toprule
\multicolumn{2}{c}{Classical types}&\multicolumn{2}{c}{Exceptional types}\\\midrule
$A_r$ & \begin{tikzpicture}[x=5.0mm,y=4.5mm,baseline=-.5ex,rd]\coordinate (n0) at (0,0);\coordinate (n1) at (1,0);\coordinate (n2) at (2,0);\coordinate (n3) at (3,0);\coordinate (n4) at (4,0);\draw (n0)--(n1);\draw (n1)--(n2);\draw (n2)--(n3);\draw (n3)--(n4);\node[rootdot] at (n0) {};\node[rootdot] at (n1) {};\node[rootdot] at (n2) {};\node[rootdot] at (n3) {};\node[rootdot] at (n4) {};\end{tikzpicture} & $E_6$ & \begin{tikzpicture}[x=5.0mm,y=4.5mm,baseline=-.5ex,rd]\coordinate (n0) at (0,0);\coordinate (n1) at (1,0);\coordinate (n2) at (2,0);\coordinate (n3) at (3,0);\coordinate (n4) at (4,0);\coordinate (n5) at (2,0.95);\draw (n0)--(n1);\draw (n1)--(n2);\draw (n2)--(n3);\draw (n3)--(n4);\draw (n2)--(n5);\node[rootdot] at (n0) {};\node[rootdot] at (n1) {};\node[rootdot] at (n2) {};\node[rootdot] at (n3) {};\node[rootdot] at (n4) {};\node[rootdot] at (n5) {};\end{tikzpicture} \\
$B_r$ & \begin{tikzpicture}[x=5.0mm,y=4.5mm,baseline=-.5ex,rd]\coordinate (n0) at (0,0);\coordinate (n1) at (1,0);\coordinate (n2) at (2,0);\coordinate (n3) at (3,0);\coordinate (n4) at (4,0);\draw (n0)--(n1);\draw (n1)--(n2);\draw (n2)--(n3);\draw ([yshift=-0.54mm]n3)--([yshift=-0.54mm]n4);\draw ([yshift=0.54mm]n3)--([yshift=0.54mm]n4);\draw[line width=.65pt] (3.32,.19)--(3.62,0)--(3.32,-.19);\node[rootdot] at (n0) {};\node[rootdot] at (n1) {};\node[rootdot] at (n2) {};\node[rootdot] at (n3) {};\node[rootdot,fill=black] at (n4) {};\end{tikzpicture} & $E_7$ & \begin{tikzpicture}[x=5.0mm,y=4.5mm,baseline=-.5ex,rd]\coordinate (n0) at (0,0);\coordinate (n1) at (1,0);\coordinate (n2) at (2,0);\coordinate (n3) at (3,0);\coordinate (n4) at (4,0);\coordinate (n5) at (5,0);\coordinate (n6) at (2,0.95);\draw (n0)--(n1);\draw (n1)--(n2);\draw (n2)--(n3);\draw (n3)--(n4);\draw (n4)--(n5);\draw (n2)--(n6);\node[rootdot] at (n0) {};\node[rootdot] at (n1) {};\node[rootdot] at (n2) {};\node[rootdot] at (n3) {};\node[rootdot] at (n4) {};\node[rootdot] at (n5) {};\node[rootdot] at (n6) {};\end{tikzpicture} \\
$C_r$ & \begin{tikzpicture}[x=5.0mm,y=4.5mm,baseline=-.5ex,rd]\coordinate (n0) at (0,0);\coordinate (n1) at (1,0);\coordinate (n2) at (2,0);\coordinate (n3) at (3,0);\coordinate (n4) at (4,0);\draw (n0)--(n1);\draw (n1)--(n2);\draw (n2)--(n3);\draw ([yshift=-0.54mm]n3)--([yshift=-0.54mm]n4);\draw ([yshift=0.54mm]n3)--([yshift=0.54mm]n4);\draw[line width=.65pt] (3.68,.19)--(3.38,0)--(3.68,-.19);\node[rootdot,fill=black] at (n0) {};\node[rootdot,fill=black] at (n1) {};\node[rootdot,fill=black] at (n2) {};\node[rootdot,fill=black] at (n3) {};\node[rootdot] at (n4) {};\end{tikzpicture} & $E_8$ & \begin{tikzpicture}[x=5.0mm,y=4.5mm,baseline=-.5ex,rd]\coordinate (n0) at (0,0);\coordinate (n1) at (1,0);\coordinate (n2) at (2,0);\coordinate (n3) at (3,0);\coordinate (n4) at (4,0);\coordinate (n5) at (5,0);\coordinate (n6) at (6,0);\coordinate (n7) at (2,0.95);\draw (n0)--(n1);\draw (n1)--(n2);\draw (n2)--(n3);\draw (n3)--(n4);\draw (n4)--(n5);\draw (n5)--(n6);\draw (n2)--(n7);\node[rootdot] at (n0) {};\node[rootdot] at (n1) {};\node[rootdot] at (n2) {};\node[rootdot] at (n3) {};\node[rootdot] at (n4) {};\node[rootdot] at (n5) {};\node[rootdot] at (n6) {};\node[rootdot] at (n7) {};\end{tikzpicture} \\
$D_r$ & \begin{tikzpicture}[x=5.0mm,y=4.5mm,baseline=-.5ex,rd]\coordinate (n0) at (0,0);\coordinate (n1) at (1,0);\coordinate (n2) at (2,0);\coordinate (n3) at (3,0.55);\coordinate (n4) at (3,-0.55);\draw (n0)--(n1);\draw (n1)--(n2);\draw (n2)--(n3);\draw (n2)--(n4);\node[rootdot] at (n0) {};\node[rootdot] at (n1) {};\node[rootdot] at (n2) {};\node[rootdot] at (n3) {};\node[rootdot] at (n4) {};\end{tikzpicture} & $F_4$ & \begin{tikzpicture}[x=5.0mm,y=4.5mm,baseline=-.5ex,rd]\coordinate (n0) at (0,0);\coordinate (n1) at (1,0);\coordinate (n2) at (2,0);\coordinate (n3) at (3,0);\draw (n0)--(n1);\draw ([yshift=-0.54mm]n1)--([yshift=-0.54mm]n2);\draw ([yshift=0.54mm]n1)--([yshift=0.54mm]n2);\draw[line width=.65pt] (1.32,.19)--(1.62,0)--(1.32,-.19);\draw (n2)--(n3);\node[rootdot] at (n0) {};\node[rootdot] at (n1) {};\node[rootdot,fill=black] at (n2) {};\node[rootdot,fill=black] at (n3) {};\end{tikzpicture} \\
$BC_r$ & \begin{tikzpicture}[x=5.0mm,y=4.5mm,baseline=-.5ex,rd]\coordinate (n0) at (0,0);\coordinate (n1) at (1,0);\coordinate (n2) at (2,0);\coordinate (n3) at (3,0);\coordinate (n4) at (4,0);\draw (n0)--(n1);\draw (n1)--(n2);\draw (n2)--(n3);\draw ([yshift=-0.54mm]n3)--([yshift=-0.54mm]n4);\draw ([yshift=0.54mm]n3)--([yshift=0.54mm]n4);\draw[line width=.65pt] (3.32,.19)--(3.62,0)--(3.32,-.19);\node[rootdot] at (n0) {};\node[rootdot] at (n1) {};\node[rootdot] at (n2) {};\node[rootdot] at (n3) {};\node[rootdot,fill=black] at (n4) {};\draw[rd] (n4) circle[radius=2.65pt];\end{tikzpicture} & $G_2$ & \begin{tikzpicture}[x=5.0mm,y=4.5mm,baseline=-.5ex,rd]\coordinate (n0) at (0,0);\coordinate (n1) at (1,0);\draw ([yshift=-0.855mm]n0)--([yshift=-0.855mm]n1);\draw ([yshift=0.0mm]n0)--([yshift=0.0mm]n1);\draw ([yshift=0.855mm]n0)--([yshift=0.855mm]n1);\draw[line width=.65pt] (0.32,.19)--(0.62,0)--(0.32,-.19);\node[rootdot] at (n0) {};\node[rootdot,fill=black] at (n1) {};\end{tikzpicture} \\
\bottomrule
\end{tabular}
\caption{Restricted Dynkin types used throughout the classification. The classical chains are drawn at representative rank five; the indicated rank $r$ determines their length. Filled nodes denote shorter simple roots in the nonsimply-laced reduced diagram; arrows point toward the shorter root. For $BC_r$ we draw the indivisible $B_r$ system, with a doubled circle marking the additional root $2e_r$. Rank-one diagrams reduce to a single node (with the doubled circle for $BC_1$); the usual low-rank identifications apply. For a generic simple mirror the relevant weight is the sum of
the multiplicities of all positive proportional roots (in $BC_r$
include both $e_r$ and $2e_r$). That sum $M$ gives the moment-fibre
jump $M$ and semisimple-stratum codimension $1+2M$ by
Corollary~\ref{cor:r138-semisimple-fibre} and
Proposition~\ref{prop:r138-wall-codim}. The tables in Sections~\ref{sec:classical-bridge} and~\ref{sec:models} give the multiplicities.}
\label{fig:r138-coxeter-atlas}
\end{figure}
\begin{proposition}[Dimension census]\label{prop:dim}
For every row above, the generic fibre of $\mu$ has dimension $r$,
and
\begin{equation}\label{eq:dim}
 \dim Y=2n-r.
\end{equation}
\end{proposition}
\begin{proof}
Equation~\eqref{eq:generic-torus} shows that the geometric generic
fibre has dimension $r$. As $\dim Z=2n$, the dimension formula for
a dominant morphism gives $\dim Y=2n-r$. The restricted decomposition
expresses this as
\[
 \dim Y=r+2\sum_{\alpha\in\Sigma^+}m_\alpha,
 \qquad \operatorname{codim}_{\g}Y=\dim\mathfrak z_\hf(\af).
\]
The five full exceptional images are precisely the rows with zero
generic isotropy centralizer. This also checks the twelve numerical
rows.
\end{proof}

\begin{corollary}[The five maximal-rank cases]\label{cor:split}
For each of $\mathrm{EI}$, $\mathrm{EV}$, $\mathrm{EVIII}$,
$\mathrm{FI}$ and $\mathrm{GI}$, in the intrinsic normal symmetric model,
\[
 \K^\bullet(M)\otimes_{\R}\C
 =\C[\g^*]\simeq\Sym(\g),\qquad
 \dim_{\C}\K^d(M)_{\C}=\binom{d+\dim\g-1}{\dim\g-1}.
\]
\end{corollary}
\begin{proof}
In these five cases $2n-r=\dim\g$. By Proposition~\ref{prop:dim}, the closed irreducible image is all of $\g^*$, and Theorem~\ref{thm:main} applies to its polynomial ring.
\end{proof}

\section{Generator algebras of exceptional symmetric spaces}
\label{sec:frontier}
The restricted Weyl system gives a first indication of the additional
Killing integrals. By polar restriction, $\mathcal{A}=\C[\m]^H\simeq
\C[\af]^{W_{\rm res}}$. Reductivity identifies $\mathcal{D}^G$ with the image
of the ordinary adjoint invariants under restriction to $\af$.
The resulting finite birational scalar comparison is precisely the
one in Bulois's Corollary~6.7 \cite{Bulois2011}.
It is important that this comparison concerns only scalar invariants.

Let $f\in\C[\m]^H$ be homogeneous of degree $d>0$. Its gradient with
respect to the fixed symmetric form satisfies $[v,\nabla f(v)]=0$,
by invariance under $H$. Hence the equivariant field
\[
 P_f([g,v])=\Ad(g)\nabla f(v)
\]
is constant along $[g\exp(tv),v]$, and its components are Killing
integrals of degree $d-1$. Euler's identity gives
$\langle\mu,P_f\rangle=d\,f(v)$. In particular, if $f\notin \mathcal{D}^G$,
not all components of $P_f$ belong to $\mathcal{D}$.

For the four exceptional scalar defects, compare the basic degrees
of the restricted and ordinary Weyl groups:
\begin{center}\small
\begin{tabular}{@{}llll@{}}\toprule
Pair & Restricted basic degrees & First missing scalar degree & Gradient degree\\\midrule
EIII & $2,4$ & $4$ & $3$\\
EIV & $2,3$ & $3$ & $2$\\
EVII & $2,4,6$ & $4$ & $3$\\
EIX & $2,6,8,12$ & $6$ & $5$\\\bottomrule
\end{tabular}
\end{center}
In each row the missing degree is the first nonquadratic basic degree
of the restricted group; the ordinary group has no basic invariant
in that degree or in any intervening degree. Thus the restriction of
ordinary invariants there contains only the appropriate power of the
quadratic form (or zero in degree three). The missing scalar and its
gradient are forced by the root geometry, although the completeness of
the resulting generator algebra is not. The FII example is a useful
contrast: its scalar ring is already generated by the quadratic form,
yet a nonscalar quadratic extension is required. The geometry of the
nilpotent fibre provides a common setting for the generation arguments.

\paragraph{The common generation test.}
The gradient construction gives existence, not sufficiency. Write
$A_W=\mathcal{D}[W]\subseteq\mathcal{N}$ for the algebra generated by
$\mathcal{D}$ and the components of a genuine homogeneous covariant
$W$. By graded Nakayama, $A_W=\mathcal{N}$ if and only if $A_W$
maps onto $\mathcal{N}/\mathcal{D}_+\mathcal{N}$. The same test applies
to $\mathcal{N}/S_+\mathcal{N}$ for a nonnegatively graded scalar
parameter algebra $S\subseteq A_W$ with $S_0=\C$. Identifying such a
quotient with a normalized nilpotent image requires a separate
geometric argument. EIII uses the moment head directly, EVII combines
the normalized fibre with shifted head bounds, and EIX uses a
least-defect comparison. EIV and FII use their Jordan and spinor
realizations, respectively. The case-specific arguments, not the
scalar degree calculation alone, establish the stated generation and
minimality claims; they do not determine the defining relations.

\subsection*{EIV: quadratic generators in the Albert model}
In EIV the Albert algebra supplies a quadratic covariant directly from Jordan multiplication. The main question is whether the same covariant generates the normalized central fibre.

\begin{theorem}[The intrinsic EIV algebra]\label{thm:eiv-jordan}
For the normal symmetric metric on the compact space
$E_{6,c}/F_{4,c}$, let $Z$ be the $78$-dimensional adjoint module of
linear Noether momenta and let $J$ be the $78$-dimensional module of
quadratic Jordan Killing tensors.  Then
\[
 \boxed{\mathcal K^\bullet_{\rm smooth}(E_{6,c}/F_{4,c})
 \otimes_{\mathbb R}\mathbb C
       =\mathcal{N}=A_J=\mathbb C[Z,J].}
\]
There are no further primitive generator modules in any degree.
The assertion concerns the intrinsic normal symmetric metric.
\end{theorem}

\begin{proof}
We work in the faithful Albert representation $V=\operatorname{Herm}_3(\mathbb O_{\C})$ of the simply connected $E_6$. Write $L_x$ for Jordan multiplication, $V_0$ for the traceless subspace, and $W=G\times^{F_4}V_0$. In the actual cotangent source define
\[
 Z([g,x])=\Ad_g L_x,\quad
 J([g,x])=\Ad_g L_{x^2-u1/3},\qquad
 u=\operatorname{tr}(x^2),\quad v=\operatorname{tr}(x^3).
\]
Put $\mathcal{B}=\C[W]$, $\mathcal{D}=\C[Z]$, $\mathcal{N}=\Nor(\mathcal{D},\Frac \mathcal{D})$ and $A_J=\C[Z,J]$. The Jordan identity $[L_x,L_{x^2}]=0$ makes $J$ constant along the normal geodesic flow. Theorem~\ref{thm:main} gives $A_J\subset \mathcal{N}\subset \mathcal{B}$ without presupposing the generator equality.
On the diagonal traceless Albert plane, the three scalar and three eight-dimensional Peirce blocks give
\[
 \operatorname{Tr}_{27}(L_xL_y)=\sum_i x_i y_i+
 2\sum_{i<j}(x_i+x_j)(y_i+y_j)=3\sum_i x_i y_i.
\]
By polar density this yields $u=\operatorname{Tr}_{27}(Z^2)/3\in \mathcal{D}$ and $v=\operatorname{Tr}_{27}(ZJ)/3\in A_J$. In particular $v\notin \mathcal{D}$: a cubic invariant lift would exist by exactness of reductive invariants, whereas the basic $E_6$ degrees are $2,5,6,8,9,12$. On $x=\operatorname{diag}(1,2,-3)$ the value of $v$ is $-18$.

\medskip\noindent\emph{The actual nilpotent image.}
Consider the scalar symmetric matrix
\[
 X=\begin{pmatrix}0&1&0\\1&0&i\\0&i&0\end{pmatrix},\qquad X^3=0,\quad X^2\ne0.
\]
The scalar congruence representation of $SL_3$ on $V$ is contained in the reduced structure group: infinitesimally a traceless symmetric scalar matrix $a$ acts by $2L_a$, and a skew scalar matrix acts by a Jordan derivation, by differentiating orthogonal congruence. On separating the scalar and the seven imaginary octonion coordinates, this representation is $\Sym^2\C^3\oplus 7\Lambda^2\C^3$. Thus the principal $\mathfrak{sl}_2$ containing $X/2$ maps to an $\mathfrak{sl}_2$ containing $e=L_X$. Its characteristic on $V$ has multiplicities $1,8,9,8,1$ at weights $-4,-2,0,2,4$.

The characteristic can be determined directly from the weights of the Albert representation. The adjoint representation embeds into $\operatorname{End}(V)$, so its characteristic weights are even. The dominant weighted Dynkin labels are therefore in $\{0,2\}$. In Bourbaki numbering the first and last rows of $3C_{E_6}^{-1}$ are $(4,3,5,6,4,2)$ and $(2,3,4,6,5,4)$. The extremal weights $\omega_1,-\omega_6$ of $V$ take values $4,-4$; both rows paired with the labels give $12$. The only candidates are shown below, with the full multiplicities obtained by closing $\omega_1$ under $s_j(w)=w-w_j\alpha_j$ (its minuscule orbit consists of 27 weights).
\[
\begin{array}{c|rrrrr}
 &-4&-2&0&2&4\\\hline
(0,0,0,2,0,0)&3&6&9&6&3\\
(2,0,0,0,0,2)&1&8&9&8&1
\end{array}
\]
The second row is the characteristic of $e$. Its zero root subsystem is $D_4$; hence the zero-weight dimension of $\mathfrak e_6$ is $6+24=30$. Every irreducible summand of the adjoint $\mathfrak{sl}_2$-module has even highest weight, and contributes one vector both to the zero-weight space and to the kernel of $\operatorname{ad}e$. Thus $\dim G\cdot e=48$; this is the $2A_2$ orbit (see the $E_6$ weighted-diagram table in \cite{R132Atlas}). The two off-diagonal blocks of $\operatorname{ad}e$ in $\mathfrak f_4\oplus V_0$ are dual up to sign under the invariant form, so each has rank 24. In particular $\dim F_4\cdot X=24$ and the original moment differential has rank $26+24=50$ at $[1,X]$.

The nullcone of the 26-dimensional $F_4$ module is reduced and irreducible \cite[Proposition A.1 and the following discussion]{R132KS}. Polar restriction to the diagonal plane gives the invariant generators $u,v$; cofreeness gives nullcone dimension $26-2=24$. Since $X$ lies in this nullcone and its orbit has dimension 24, the orbit is dense. Hence the scheme $W_0=V_W(u,v)$ is integral with dense $G$-orbit $G/(F_4)_X$. Its moment image has reduced closure $\overline{\mathcal O}_{2A_2}$: on the dense orbit the image is precisely $G\cdot e$, and all other image points lie in its closure. In particular, if $\mathfrak a_0=(u,v)$, then
\[
 R:=\mathcal{D}/(\mathcal{D}\cap \mathfrak a_0 \mathcal{B})=\C[\overline{\mathcal O}_{2A_2}],
 \qquad N_0:=\Nor(R,\Frac R).
\]
This determines the actual image ring, rather than a nilpotent cut of an auxiliary algebra.

\medskip\noindent\emph{The ordered deformation and its central fibre.}
The diagonal traceless Albert plane, embedded by $x\mapsto L_x$, is denoted $\mathfrak a$. The moment-image closure is $\overline{G\cdot\mathfrak a}$. The generic centralizer of $\mathfrak a$ is a Levi $L$ of type $D_4$ with centre $\mathfrak a$: the frame stabilizer is of type $D_4$, and the generic orbit dimension is 48, since the two bracket blocks each have rank 24 on a regular diagonal point. Indeed the centralizer in $V_0$ consists of the diagonal vectors (apply $[L_x,L_y]$ to the three frame idempotents for distinct diagonal entries), and invariant-form duality gives the other rank. The normalizer acts on the plane by $\Gamma=S_3$. To see there are no additional actions, the generic Peirce eigenvalues in $V$ are $t_i$ with multiplicity one and $-t_i/2$ with multiplicity eight, $\sum t_i=0$; conjugacy recovers the unordered triple $t_i$. Frame permutations realize all six possibilities.

Choose the parabolic $P=L U$ with nilradical $\mathfrak n$ of the even characteristic above; its Levi centre is this same plane after conjugation. The Springer map $G\times^P\mathfrak n=T^*(G/P)\to\overline{\mathcal O}_{2A_2}$ is proper birational by the even-orbit Springer construction \cite[Proposition~1.5]{R132Fu}. Let
\[
 C'=\Gamma\bigl(G\times^P(\mathfrak a+\mathfrak n),\mathcal O\bigr).
\]
The incidence map to the Lie algebra is proper, since the associated vector bundle is a closed subbundle of $G/P\times\mathfrak g$. Its image is the actual moment-image closure: over regular $a\in\mathfrak a$ the affine space $a+\mathfrak n$ is a single $U$-orbit by triangular root elimination. The dense ordered cover is $G/L\times\mathfrak a_{\rm reg}$, with quotient by $\Gamma$. Consequently $C'$ is the integral closure of $\mathcal{D}$ in the ordered function field, by properness (finiteness of the direct image), normality of the bundle and the generic field identification. The field action of $\Gamma$ extends to $C'$ and $\mathcal{N}=(C')^\Gamma$. On the parameter coordinates the action is precisely permutation of the $t_i$, by equality on the generic cover.

The nilpotent incidence map factors through $\Spec N_0$ and is a resolution. It has trivial canonical bundle because its source is cotangent. Grauert--Riemenschneider vanishing and affineness of $\Spec N_0$ imply $H^{>0}(G/P,\Sym^j\mathfrak n^*)=0$ for every $j$, by the affine bundle projection and the fibre grading. Filter $\Sym^d(\mathfrak a+\mathfrak n)^*$ by the number of factors from the parameter subspace $\mathfrak a^*$. The successive bundle quotients are $\Sym^i\mathfrak a^*\otimes\Sym^{d-i}\mathfrak n^*$. The vanishing just proved makes global sections exact along this filtration. Consequently the restriction $C'\to N_0$ is surjective, its kernel is $(\mathfrak a^*)C'$, and multiplication by parameter polynomials gives a graded module isomorphism
\[
 \C[\mathfrak a]\otimes N_0\xrightarrow{\ \sim\ } C'
\]
for any homogeneous linear section of the restriction. Indeed the multiplication map induces the identity on each associated graded piece of the finite filtration in total degree $d$, hence is an isomorphism there. The kernel ideal is $\Gamma$-stable by the parameter action. On its quotient $N_0$, $\Gamma$ fixes the adjoint coordinates $R$ and thus acts trivially on the same-field normalization. Averaging the linear section makes it $\Gamma$-invariant. Taking invariants yields $\mathcal{N}\simeq\C[\mathfrak a]^\Gamma\otimes N_0$ as a graded $\C[u,v]$-module (not as an algebra), and, by restriction,
\begin{equation}\label{eq:r132-eiv-central-fibre}
 \mathcal{N}/\mathfrak a_0 \mathcal{N}\simeq N_0,\qquad \mathfrak a_0=(u,v),\quad
 \C[\mathfrak a]^\Gamma=\C[u,v].
\end{equation}
The scalar functions here really are the original $u,v$: they agree on the dense diagonal moment source by the trace identities above. The map $\mathcal{D}\to N_0$ is restriction of the original adjoint coordinates to the nilpotent orbit closure.

The identification with the actual cotangent central fibre requires an additional injectivity argument, not a general commutation of normalization with quotients. The inclusion $\mathcal{N}\subset \mathcal{B}$ induces $\mathcal{N}/\mathfrak a_0 \mathcal{N}\to \mathcal{B}/\mathfrak a_0 \mathcal{B}$. By \eqref{eq:r132-eiv-central-fibre} its source is an integral domain finite over $R$, and the map restricts to the injective map $R\to \mathcal{B}/\mathfrak a_0 \mathcal{B}$ established using $W_0$. Any nonzero ideal in a finite integral domain extension of $R$ meets $R$ nontrivially (localize at the nonzero elements of $R$, obtaining a field). The kernel is therefore zero. In particular
\[
 \mathcal{N}\cap \mathfrak a_0 \mathcal{B}=\mathfrak a_0 \mathcal{N}.
\]
This gives the actual same-source comparison without making an assertion about the components of a nilpotent moment fibre. Both normalization models have the same map from the original adjoint coordinates $R$.

\medskip\noindent\emph{The generators on the normalized central fibre.}
Use the minuscule representation $V(\omega_1)$ and the coweight $\lambda=3\omega_1^\vee$. The non-self-dual small coweight has $\overline{\mathcal O}_{2A_2}$ as its image in the Lie algebra. Achar--Henderson \cite[Table 3 and Proposition~6.3(1), p.~28]{R127AH} identify the intersection $\mathcal M$ of the \emph{closed} Schubert variety with the opposite open cell with the normalization of this orbit closure. On $V$ the weights of $\lambda$ are $-2,1,4$ of multiplicities $10,16,1$. Thus in the negative cell, with $s=t^{-1}$, every based loop on the closed slice has the form
\[
 g(s)=1+sZ+s^2Y.
\]
The pole bound holds on the open cell by its relative position, and on the closure by vanishing of higher coefficients. A faithful closed embedding $G\hookrightarrow SL(V)$ identifies the based loops of degree at most two with the closed coefficient scheme defined by the group equations (the inverse is polynomial by the adjugate). The Schubert slice is closed in this finite degree piece. Its coordinate ring is therefore generated by the coefficients $Z,Y$, and the map to $R$ uses the linear coefficient $Z$. The logarithmic second coefficient $Y-Z^2/2$ is Lie-algebra-valued, as seen by multiplication by $\exp(-sZ)$ modulo $s^3$.

For the same actual $X$ above let $a(s)=1+sX/2$. Its determinant is one, and the Jordan quadratic representation $U_a=2L_a^2-L_{a^2}$ is scalar congruence $y\mapsto aya^t$. It is a based loop in $G$ and its expansion is exactly
\[
 U_a=1+sL_X+s^2(L_X^2/2-L_{X^2}/4).
\]
The Smith valuations of $a$ at $t=0$ are $-1,-1,2$: the minimum valuations of minors of orders one, two, three are $-1,-2,0$, respectively, since $\operatorname{rank}X=2$ and $\det a=1$. Taking $\Sym^2$ and seven $\Lambda^2$ gives the displayed weights on $V$. They determine the actual dominant relative coweight: if $d$ are its nonnegative simple-root labels, the first and last rows of $3C_{E_6}^{-1}$ pair with $d$ to give $12,6$. Twice the second row minus the first is $(0,3,3,6,6,6)$, so $d=(3,0,0,0,0,0)$. This is the stated $\lambda$, not its dual. Thus the concrete loop belongs to $\mathcal M$ above $e$.

Over the dense orbit the normalization map is an isomorphism. The Jordan covariant from $A_J$ in $N_0=\mathcal{N}/\mathfrak a_0 \mathcal{N}$ has value $L_{X^2}$ at $e$, by the actual cotangent restriction just proved. Both it and the logarithmic second coefficient of the loop are equivariant. The expansion therefore proves, on the dense orbit and hence on the whole normal slice,
\[
 Y-Z^2/2=-J/4,\qquad N_0=\C[Z,J]\big|_{W_0}.
\]
The sign is essential; it is fixed by the exact quadratic Jordan expansion, not by a multiplicity argument. Hence $\mathcal{N}=A_J+\mathfrak a_0 \mathcal{N}$. Since $u,v\in A_J$ are homogeneous of positive degree, the least-degree argument in the nonnegatively graded module $\mathcal{N}/A_J$ proves $\mathcal{N}=A_J$. Theorem~\ref{thm:main} gives the compact Killing algebra equality. Finally $J\ne0$ on $W_0$, and $\Sym^2(78)=1\oplus650\oplus2430$ has no adjoint summand, so the quadratic adjoint is genuinely new; no other primitive generator is possible.
\end{proof}

\subsection*{FII: the quadratic extension of the Cayley plane}
Rank one leaves no intermediate semisimple mirror. Figure~\ref{fig:r138-roots}
shows why the proof turns from the open semisimple moment values to
the zero scalar fibre. The former have one-dimensional fibres, and
the fibre over the actual moment value zero has dimension sixteen;
the nilpotent scalar fibre is a different locus whose scheme
structure must be proved separately.

For the Cayley plane the extra quadratic covariant is most naturally constructed in the minimal representation. Its sufficiency, however, is a statement about the normalization of the null moment image. This is where the geometry of the Springer resolution and the representation theory of $F_4$ meet.

\begin{theorem}[The FII generator algebra in the stated model]\label{thm:fii-source}
For the compact Cayley plane $F_{4,c}/\Spin(9)_c$ with its symmetric metric, let $\mathcal{D}=\C[\mu_{52}]$ and let $\kappa_{26}$ be the quadratic covariant constructed below in the intrinsic minimal representation. In the specified common Lie and spinor normalization,
\[
 \boxed{\mathcal K^\bullet_{\rm smooth}(F_{4,c}/\Spin(9)_c)\otimes\C
 =\mathcal{D}[\kappa_{26}]=\mathcal{N}.}
\]
\end{theorem}

\begin{proof}
Write $G=F_4$, $H=\Spin(9)$ for the complex groups, $Z=G\times^H\Delta_{16}$ for the cotangent bundle, and $\mathcal{B}=\C[Z]$. We normalize $q(s)=s^ts=2H_{\rm geo}$ and use $\partial=\{q/2,-\}$. Let $W=\C\oplus\C^9\oplus\Delta_{16}$ be the minimal representation, with symmetric Clifford matrices $\Gamma_j$ ($0\leq j\leq8$). The infinitesimal action of the tangent vector $s$ on $W$ is
\[
 U_s(r,v,t)=(3s^tt,(s^t\Gamma_jt)_j,-rs-\textstyle\sum_j v_j\Gamma_js).
\]
Set $h_j(s)=s^t\Gamma_js$ and $\kappa(s)=(-q(s),h(s),0)$. The Clifford identity
\[
 \sum_j h_j(s)\Gamma_js=q(s)s
\]
follows by $\Spin(9)$-equivariance and transitivity on the real unit sphere, where it suffices to take a unit $+1$ eigenvector of $\Gamma_0$ (the other $h_j$ vanish). Consequently $U_s\kappa(s)=0$. The covariant $[g,s]\mapsto g\kappa(s)$ is thus constant along the geodesic $[g\exp(ts),s]$. In particular $A=\mathcal{D}[\kappa_{26}]\subseteq\ker\partial$, and $q\in \mathcal{D}$.

\medskip\noindent\emph{The null moment image.}
Use the Albert realization $G=\operatorname{Aut}(J)$, $J=\operatorname{Herm}_3(\mathbb O_{\C})$, with $H$ the stabilizer of the first diagonal idempotent. Scalar orthogonal congruence and octonion automorphisms give commuting $SO_3$ and $G_2$. If $V_j=\Sym^j\C^2$ denotes an $\mathfrak{sl}_2$-module, the Peirce decomposition of $J$ and its derivations gives
\[
 J=\mathbf1\oplus V_4\oplus(\mathbf7\otimes V_2),\qquad
 \mathfrak g=\mathfrak g_2\oplus V_2\oplus(\mathbf7\otimes V_4).
\]
Here the second decomposition is the scalar-matrix form of the Tits construction $\operatorname{Der}(\mathbb O)\oplus\mathfrak{so}_3\oplus(\operatorname{Im}\mathbb O\otimes\Sym^2_0\C^3)$. Take the null vector $e=J_{12}+iJ_{13}$, $J_{ij}=E_{ij}-E_{ji}$, in the scalar $\mathfrak{so}_3$. The triple with $f=-J_{12}+iJ_{13}$ and $[e,f]$ has $\mathfrak g$-weight multiplicities $7,8,22,8,7$ at weights $-4,-2,0,2,4$.

The full centralizer of $SO_3$ in $G$ is $G_2$: an element commuting with $SO_3$ acts by a scalar on $V_4$ and by one operator on $\operatorname{Im}\mathbb O$ on the three imaginary off-diagonal slots. Preservation of squares of traceless scalar symmetric matrices forces the scalar to be one. Preservation of $2E_{12}(x)\circ E_{23}(y)=E_{13}(xy)$ then makes the common operator an octonion automorphism. The triple centralizer is therefore connected. Its positive centralizer of $e$ consists of the one highest line in $V_2$ and seven highest lines in $V_4$; it is abelian by weights. The involution induced by $\operatorname{diag}(1,-1,-1)$ splits these modules into dimensions $1+2$ and $3+2$, respectively, with $e$ in the odd part. The even part of the positive centralizer has dimension seven. Since $G_2\subset H$ and a closed subgroup of a vector group in characteristic zero is a vector group,
\[
 G_e=G_2\ltimes\mathbb G_a^8,\qquad
 H_e=G_2\ltimes\mathbb G_a^7,\qquad G_e=H_e\exp(\C e),
\]
where $\exp(\C e)$ is central in $G_e$ and meets $H_e$ trivially. In particular $\dim H\cdot e=15$ and $\dim G\cdot e=30$.

The quadratic nullcone $Q=V(q)\subset\Delta_{16}$ is normal. Its open $H$-orbit is $H\cdot e$ and the complement is the pure-spinor cone of dimension $11$ (the orbit description for $\Spin(9)\times\C^\times$ in \cite[\S3.2, (A9)]{Shunin2026} applies, since the unique open $H$-orbit is scaling invariant). On $Q$, $U_s^5=0$ by the dense orbit and the displayed decomposition of $W$. Thus the geodesic exponential is polynomial there. The open null cotangent bundle is $G/H_e$ and its geodesic quotient is the $\mathbb G_a$-torsor $G/H_e\to G/G_e$. Extension across the codimension-four complement gives
\[
 C_0:=\ker(\bar\partial:\mathcal{B}/q\mathcal{B}\longrightarrow \mathcal{B}/q\mathcal{B})=\C[G/G_e].
\]
The right-hand side is the normalization of the reduced null moment image: the boundary of a nilpotent orbit in its closure has codimension at least two, so its normalization has the same ring of functions as the orbit.

Let $P$ be the parabolic of the triple characteristic and $\mathfrak u$ its nilradical. The grading above gives $\dim P=37$, $\dim\mathfrak u=15$, and Levi type $B_3$ (the characteristic is $0002$). Since $G_e$ is connected with Lie algebra in $\mathfrak p$, $G_e\subset P$, and $P\cdot e$ is open in $\mathfrak u$. The complement has dimension at most $14$, so the associated bundle over $G/P$ has dimension at most $29$ and its image cannot meet the $30$-dimensional orbit. The proper Springer map $T^*(G/P)\to\overline{G\cdot e}$ is therefore an isomorphism over $G\cdot e$ and birational. Hence
\[
 B_0:=\Nor(\C[\overline{G\cdot e}],\C(G\cdot e))
 =\Gamma(T^*(G/P),\mathcal O)=C_0.
\]

\medskip\noindent\emph{Generation on the null fibre.}
The following seven highest functions suffice. We give their weights in Bourbaki order, with the degrees referring to the cotangent grading:
\[
\begin{array}{c|rrrrrrr}
 &\ell&v&u&\mathsf F&\mathsf G&f&k\\\hline
 \lambda&(1000)&(0100)&(0010)&(0011)&(0020)&(0002)&(0001)\\
 \deg&1&3&3&4&4&2&2
\end{array}
\]
For clarity the coefficient convention for these functions is given explicitly. Use the 36 matrices with vector block $2(E_{ij}-E_{ji})$ and spin block $\Gamma_i\Gamma_j$ ($0\le i<j\le8$, in lexicographic order), followed by the sixteen $U_{e_a}$. The Clifford masks $(a_j,b_j)$ encode $\Gamma_j e_l=(-1)^{\operatorname{popcount}(l\mathbin{\&}b_j)}e_{l\mathbin{\oplus}a_j}$, with bitwise intersection and exclusive or. The electronic coefficient table \texttt{fii\_coefficients.json} specifies the nine Clifford masks, the 52 root and Cartan vectors $X_j$ in this basis, and the six homogeneous moment polynomials $\ell,v,u,\mathsf F,\mathsf G,f$ (233 terms altogether). Its coordinate convention is
\[
 m_j=2\cdot16^{w_{j,1}}b(X_j,\mu),\qquad b(X,Y)=-\operatorname{Tr}_W(XY)/24,
\]
where $w_j$ is the doubled root weight, or zero for a Cartan vector, and $\mu([g,s])=\operatorname{Ad}_g U_s$. The seventh function is $k([g,s])=4z^tg\kappa(s)$ with $z^t=e_{v_0}^*-i e_{v_1}^*$. These are global functions in $A$: the first six are moment polynomials, the last a component of the Killing covariant just constructed. The coefficient table satisfies the indicated weight equations and the four simple-root raising equations for each polynomial. These identities can be checked directly by taking brackets of the displayed $26$-dimensional matrices, applying the induced derivations to the six polynomials, and applying the contragredient action to $z^t$. The companion exact-arithmetic checker includes these identities, rather than assuming that independently chosen highest vectors have compatible phases.

To see independence it is enough to use one two-parameter section of the genuine null source. Put
\[
 g_0=\exp(\pi U_{e_0}/2),\qquad
 s=r(e_0+e_8+i e_1+i C e_{11}+i D e_{13}),\quad C^2+D^2=1,
\]
and write $z_0=C+iD$, $x=z_0+i$; $r,x$ are algebraically independent. The fixed group element is the polynomial $1+4U_{e_0}/3+7U_{e_0}^2/6+U_{e_0}^3/3+U_{e_0}^4/6$. On $[g_0,s]$ the coefficient table gives
\[
\begin{aligned}
 \ell&=32ir,& v&=32768r^3(i+C),&u&=-4096r^3,\\
 f&=-2048r^2,& k&=8r^2,&\mathsf F&=131072r^4(z_0+i),\\
 \mathsf G&=524288r^4(i+C)z_0.&&&
\end{aligned}
\]
The same substitution verifies $q(s)=0$ and $k=2q+2h_0$ on this chart. Thus the three ratios are particularly simple:
\[
 R_1=\frac{\mathsf G k^2}{u^2f}=-\frac{x^2+2}{2048},\quad
 R_2=\frac f{k^2}=-\frac{32}{r^2},\quad
 R_3=\frac{\mathsf F}{uk}=-\frac{4x}{r}.
\]
For a fixed weight $(a,b,c,d)$ select the monomials
\[
 \ell^a v^b\mathsf F^\epsilon
 u^{c-\epsilon-2i}\mathsf G^i k^{d-\epsilon-2j}f^j,
 \quad \epsilon\in\{0,1\},\quad i,j\geq0,
\]
with nonnegative exponents. After division by the common factor $\ell^a v^b u^c k^d$, their restrictions are $R_1^iR_2^{i+j}R_3^\epsilon$. At a fixed radial exponent $-2(i+j)-\epsilon$, the parity determines $\epsilon$ and the polynomials $(x^2+2)^ix^\epsilon$ have distinct degrees. These monomials are consequently linearly independent in the actual null source. Their irreducible $G$-spans give a subspace of $\im(A\to \mathcal{B}/q\mathcal{B})$, with multiplicities counted by
\[
 \frac{1+t^4 X_3X_4}
 {(1-tX_1)(1-t^3X_2)(1-t^3X_3)(1-t^4X_3^2)
  (1-t^2X_4^2)(1-t^2X_4)}.
\tag{*}
\]
Here $X_i$ are formal fundamental-weight variables, not the Lie vectors above. It is unnecessary to determine all relations among the seven highest functions: the selected independent monomials already supply the lower bound we need.

The normalized nilpotent orbit closure is rational Gorenstein \cite[\S1.2]{R125FJLS}. In particular the proper birational Springer resolution has no higher direct images of its structure sheaf. The equivariant fixed-point formula on $G/P$ therefore gives its actual graded character
\[
 \sum_{w\in W_G/W_L}\prod_{\alpha\in R_{\mathfrak u}}
 \frac{1}{(1-e^{w\alpha})(1-te^{-w\alpha})},
\]
where $R_{\mathfrak u}$ consists of the fifteen positive roots outside the $B_3$ Levi and there are 24 cosets. Thirty generic linear forms of the reduced moment ring are a homogeneous parameter sequence of $B_0$. The latter is free over their polynomial ring $L$, since it is Cohen--Macaulay. The symplectic form has dilation weight one, so its canonical shift is $-15$. Accordingly
\[
 \operatorname{Hilb}(B_0;t)=\frac{P(t)}{(1-t)^{30}},\qquad
 P(t)=t^{15}P(t^{-1}),
\]
with $\deg P=15$. Taking the unrefined limit of the fixed-point formula gives the first eight coefficients of $P$:
\[
 (1,22,278,2275,11591,37834,82042,120432).
\]
Equivalently, substitute $e^\alpha=e^{s\langle\alpha,h\rangle}$ for a regular integral $h$ and extract the constant coefficient in $s$; multiplying by $(1-t)^{30}$ and taking degrees $0$ through $7$ gives these entries. Palindromicity supplies the other eight. The coefficient sum of $(*)$, with each $X^\lambda$ replaced by the Weyl dimension $\dim V_\lambda$, agrees with $P(t)/(1-t)^{30}$ through degree 15. Both calculations are finite exact rational formulas; the large full Hilbert dimensions need not be tabulated. Since $P$ records the degrees of an $L$-basis and $L\subseteq\im(A\to \mathcal{B}/q\mathcal{B})$, equality in these degrees implies $\im(A\to \mathcal{B}/q\mathcal{B})=B_0$.

Finally, for a homogeneous Killing polynomial $F$ choose $a\in A$ with the same image modulo $q$. Then $F-a=qG'$ and $\partial G'=0$, since $q$ is a nonzero divisor and $\partial q=0$. Induction on degree gives $F\in A$. Theorem~\ref{thm:main} now identifies this algebra with the same-field normalization of $\mathcal{D}$ and with the complexified smooth compact Killing algebra. No separate computation of its full defining ideal is needed.
\end{proof}

\subsection*{EIII: the intrinsic cubic extension}
\label{sec:r115-eiii}
In EIII the missing scalar invariant already signals the need for a cubic adjoint covariant. Its Euler contraction recovers that invariant; the incidence geometry and chiral multiplicity comparison then control the full normalized algebra \suppref{S12, S14}.

\begin{theorem}[The cubic extension for EIII]
\label{thm:r115-eiii}
Let $\mathcal{D}=\mathbb C[Y]$ be the original $62$-dimensional moment-image
ring for the complexification of the standard compact EIII space,
and $\mathcal{N}=\overline{\mathcal{D}}^{\,\operatorname{Frac} \mathcal{D}}$. Let $H_3$ be the
signed adjoint-valued cubic R152 Killing covariant in the R150/R26
model. Under the source identifications and finite-head inputs
specified in the proof and in \suppref{S12},
\[
  \mathcal K^\bullet(EIII)_{\mathbb C}=\mathcal{N}=\mathcal{D}[H_3]
        =\mathcal{D}\cdot1+\sum_{a=1}^{78}\mathcal{D}\cdot (H_3)_a.
\]
The actual head $\mathcal{N}/\mathcal{D}_+\mathcal{N}$ is $\mathbb C\oplus V_{78}[-3]$.
The real algebra is generated by the real moment components and
real cubic components. 
\end{theorem}
\begin{proof}
In the signed R150/R16 geometry the dense polar section is
$h=uH+vK$, where $H=(1,1,1,2,1,0)$ and $K=(1,0,1,0,0,0)$ in the simple-coroot basis (the diagram is $1$--$3$--$4$--$5$--$6$, with $2$ attached to $4$). Write
$s=u^2+v^2$ and $p=u^2v^2$ (here $p$ is a scalar invariant, not a
tensor degree). The restricted Weyl group acts by signed
permutations. Theorem~\ref{thm:main}, with the R150/R16 genuine
moment and compact-model identifications, identifies the full
Killing algebra with the finite normalization $\mathcal{N}$. On the section
the cubic has value $H_3(h)=2uv^2H+2u^2vK$. Let $b_0$ be the invariant
form with Cartan matrix on the simple coroots. Since
$b_0(H,H)=b_0(K,K)=2$ and $b_0(H,K)=0$, its Euler pairing is
$b_0(h,H_3(h))=8p$. The half-scaled pairing gives $4p$; the cubic
itself is unchanged. Hence the algebra
$A=\mathcal{D}[H_3]\subset \mathcal{N}$ contains the whole scalar invariant ring
$\mathbb C[s,p]$ of the normalization. The original invariant ring
is $\mathcal{D}^G=\mathbb C[s,sp,p^2,p^3]$, not $\mathbb C[s,p]$.

The following identities and finite comparisons use this signed model.
The R152 product identity, with $X=\operatorname{ad}\mu$
and $Y'=\operatorname{ad}H_3$, is
\[
 5(Y')^2=2sXY'-36pX^2+16s^2X^2+10X^3Y'-20sX^4+4X^6.
\]
The signed Casimir calculation gives nonzero cross-Casimir
eigenvalues $-24,-6,2$ on $1,650,2430\subset\operatorname{Sym}^2(78)$.
Thus the equivariant map from this symmetric square to endomorphisms,
$a\odot b\mapsto(\operatorname{ad}a\operatorname{ad}b+
\operatorname{ad}b\operatorname{ad}a)/2$, is injective. Applying a
constant equivariant left inverse to the displayed identity and using
the Euler pairing for $p$ expresses every product of two cubic
components in the $\mathcal{D}$-linear span of $1$ and the cubic components.
Induction gives the asserted module description of $A$. The signed
lower cubic certificate shows that its adjoint class is nonzero in
degree three modulo $\mathcal{D}_+$; there are no relations in this degree
that remove the whole adjoint (irreducibility). In particular its
positive head is square-zero.

For completeness, we explain the finite head bound. The ordinary roots
annihilating the two signed coroot vectors form an $A_3$ with simple
roots $\alpha_2,\alpha_3+\alpha_4,\alpha_5$. Use zero-based indices
for the following auxiliary standard Levi paths:
$023,123,234,345,134$. The following Weyl words, applied from left to
right to the ordered pair $(H,K)$, put this $A_3$ into those standard
positions, respectively:
\[
\begin{array}{c|l}
023&2543120324354\\
123&25431203243154320\\
234&254312345\\
345&25431\\
134&2
\end{array}
\]
For each listed path $J$, the Cartan matrix verifies that the transported plane
$\mathfrak a_J$ lies in the centre of the indicated Levi and that
exactly its twelve roots annihilate that plane. Only three of these
transports are compact Weyl transports; the other two are used solely
in the complex group. In particular, no simultaneous compact
identification of five different marked spaces is needed.

Write $P_J=L_JU_J$, $V_J=\mathfrak a_J+\mathfrak u_J$ and
$E_J=G\times^{P_J}V_J$. The quotient $V_J/\mathfrak u_J$ is trivial
as a $P_J$-module, without requiring a $P_J$-linear splitting.
For regular $h\in\mathfrak a_J$, the orbit map
$U_J\to h+\mathfrak u_J$ is invertible by recursion in root height:
its coordinate at $\alpha$ is $-\alpha(h)c_\alpha$ plus a polynomial
in lower-height coordinates. Thus each incidence has the same image
$Y=\overline{G\mathfrak a}$. It is proper because it is a closed
subbundle of $G/P_J\times\mathfrak g$; its dimension is
$30+32=62=\dim Y$. Its finite normal Stein algebra $R_J$ therefore
has fraction field finite over $\operatorname{Frac}\mathcal{D}$; the map to
$\operatorname{Spec}R_J$ is proper birational. The determinant of
$V_J$ is the determinant of $\mathfrak u_J$, hence the canonical
character of $G/P_J$. The canonical bundle of $E_J$ is trivial and
Grauert--Riemenschneider gives $H^q(E_J,\mathcal O)=0$ for $q>0$ via
this birational Stein map. Normalized field trace retracts $R_J$ onto
$\mathcal{N}$ as a graded $G$-equivariant $\mathcal{D}$-module: the trace of an integral
element is integral, and its normalized value on $\operatorname{Frac}\mathcal{D}$
is the identity. This yields a split inclusion modulo $\mathcal{D}_+$.

Put $S=\operatorname{Sym}(\mathfrak g^*)$ and
$\xi_J=V_J^\perp$, viewed as a bundle of rank 46 over $G/P_J$.
The regular linear incidence has Koszul terms
$\Lambda^j\xi_J\otimes S(-j)$. By acyclicity, derived global sections resolve $R_J$. On a finite
affine cover of the flag variety with affine intersections, the
bounded \v{C}ech--Koszul total complex is $S$-flat. Tensoring it
with $S/S_+$ kills the linear Koszul differentials, leaving the
\v{C}ech differentials; internal degree $k$ in total degree zero
therefore gives the diagonal cohomology of $\Lambda^k\xi_J$.
In particular
\[
 (\mathcal{N}/\mathcal{D}_+\mathcal{N})_k\hookrightarrow (R_J/S_+R_J)_k
 \simeq H^k(G/P_J,\Lambda^k\xi_J)
\]
where the first arrow is split. The diagonal cohomology is zero
for $k>30$. At $k=30$, Serre duality and $\det\xi_J=K_{G/P_J}$
identify the dual with $H^0(G/P_J,\Lambda^{16}\xi_J)$. Its sections
are constant ambient multivectors lying in every translate of
$\Lambda^{16}\xi_J$. A parabolic grading element has nonnegative
weights on $\xi_J$, positive on $\mathfrak u_J$; since its trace on
any $G$-module is zero, the global sections have weight zero and
lie in $\Lambda^{16}(\mathfrak l_J\cap\mathfrak a_J^\perp)$.
The nonzero grading element acts trivially on their $G$-module,
so simplicity of $\mathfrak g$ makes the module trivial. But the
contraction span of any nonzero invariant multivector would be a
nonzero adjoint submodule contained in the proper Levi subalgebra,
a contradiction. The head thus vanishes also in degree 30.

Here is the finite character test for the remaining degrees.
The torus character of $\Lambda^k\xi_J$ is the coefficient of $z^k$
in
\[
 (1+z)^4\prod_{\alpha\in\Phi^+}(1+ze^\alpha)
             \prod_{\alpha\in\Phi_J^+}(1+ze^{-\alpha}).
\]
Multiply it by the Levi Weyl denominator
$\prod_{\alpha\in\Phi_J^+}(1-e^\alpha)$ and take the
Levi-antidominant weights $\lambda$ with their multiplicities.
The Levi Weyl dimension sum is $\binom{46}{k}$. Filtration by the
parabolic grading makes the unipotent action trivial on each
associated Levi constituent; its Borel--Weil--Bott cohomology
bounds the actual cohomology, without an assumption on the connecting
maps. For each $\lambda$ reflect $\rho-\lambda$ to the dominant
chamber; discard singular weights and retain precisely Weyl length
$k$. In the dual convention used here the type is the dual of
the resulting dominant weight minus $\rho$; duality permutes
nodes $1,6$ and $3,5$ in one-based numbering.
The exact finite tables in the supplement \suppref{S31}
use the original path $234$ in degrees at most nine and intersect
the type sets of all five paths in degrees 10--29. For transparency
the resulting type supports, with a compact grouping of consecutive
degrees, are recorded here; these are upper bounds, not actual head
multiplicities:
\[
\begin{array}{c|l}
 k&\text{possible types}\\\hline
0,1,2&1\\
3,4,5&1,78\\
6,7&1,78,650\\
8&1,78,650,2430\\
9&1,78,650,2430,2925\\
10&1,78,650,2925\\
11\text{--}15&1,78,650,2925,5824^+,5824^-\\
16&1,78,650,2925\\
17,18&1,78,650\\
19\text{--}22&1,78\\
23\text{--}29&1
\end{array}
\]
The two chiral upper multiplicities in degrees 11--15 are each
$2,3,4,4,2$. The union is therefore exactly the seven-type upper
bound needed below. In particular the finite character test does
not replace the subsequent comparison with genuine generated
covariants.

We now compare the square-type
covariants. Let $T$ be either $\Lambda^2\mathfrak e_6$ or
$\operatorname{Sym}^2\mathfrak e_6$, using the invariant form to
regard these as skew or symmetric endomorphisms. Any genuine
$\mathcal{N}$-covariant valued in $T$ restricts to a polynomial on the signed
section: the normalization pulls back regularly to the normal
cotangent source. Restriction is injective by density and
birationality. Values belong to the fixed space $E$ of the generic
centralizer Lie algebra; the signed calculation in \suppref{S13} gives
$\dim E=11$ and $15$, respectively. All these restrictions are
Weyl-equivariant in the same representation.

In the $BC_2$ picture of Figure~\ref{fig:r138-roots}, the two
axis mirrors come from roots $e_i,2e_i$, and the two diagonal
mirrors come from $e_1\pm e_2$. The same wall arrangement appears
in the differential formula, where the axis and diagonal jumps are
$9$ and $6$. Here the relevant numbers will instead be the orders
of a representation-dependent divisibility filtration. They need
not coincide with those differential multiplicities.

Take a restricted root $\ell$ vanishing on a reflection hyperplane,
and a sum $e$ of ordinary root vectors of exactly that restricted
weight. It is nilpotent, and $[e,h]=-\ell(h)e$. The polynomial
arc $h-e$ is a generic conjugate of $h$, since
$\operatorname{Ad}(\exp(e/\ell(h)))h=h-e$. At the DVR of the
mirror the coordinate functions of a genuine normalized covariant
are integral along this arc: the finite normalization extends its
generic lift by the valuative criterion (or evaluate the monic
relations in the normal DVR). The polar torus separates the
weights $j\ell$ in the finite exponential expansion, since the
original $F(h)$ has weight zero. Thus for each $j\ge0$,
\[
            \ell(h)^j\ \mid\ \rho_T(e)^j F(h).
\]
The weight separation is essential; poles from distinct terms
cannot cancel. Choose normal and tangent coordinates $(x,y)$ as
$(u,v)$ on an axis and $(u-v,u+v)$ on a diagonal. Reflection
parity and the preceding necessary conditions give, for the
coefficient of $x^m$,
\[
 F_m(y)\in\ker(w-(-1)^m)\cap
             \bigcap_e\ker(\rho_T(e)^{m+1})\subset E.
\]
It suffices to use all single roots of positive restricted weights $(1,0),(2,0)$ at the axis and $(1,-1)$ at the diagonal, together with three sums in each group, with coefficients $1,i+1,i^2+1$ in lexicographic root order (starting at $i=0$). Only necessary conditions are needed.
These two increasing parity filtrations have the following exact
birth orders (a superscript denotes repetition):
\[
\begin{array}{c|cc|cc}
 T&\text{axis births}&\text{diagonal births}&a&b\\ \hline
 \Lambda^2&0^2,1^3,2^4,3^2&0^4,1^6,2^1&17&8\\
 \operatorname{Sym}^2&0^4,1^3,2^6,3^1,4^1&0^7,1^5,2^3&22&11
\end{array}
\]
The exact kernels in this constant representation are computed by the simple-root commutator action; the finite kernel data are given in the supplement \suppref{S13}. A constant filtration-adapted
basis makes the row of birth order $m$ divisible by $x^m$ in
\emph{every} genuine column. Hence every square determinant of
$\dim E$ such columns is divisible by
$(uv)^a(u^2-v^2)^b$, using all four distinct mirrors. The total
degrees of these products are $50$ and $66$.

The alternating lower comparison can be made explicit in the minuscule representation $\rho$ of dimension 27. Put $X=\rho(\mu)$, $Z=\rho(H_3)$, and $W=\nabla_{b_0}\operatorname{tr}(X^5)$, where $b_0$ is the invariant form just fixed. Use the alternating trace form
\[
 T(A,B)(Y,Y')=\operatorname{tr}(\rho(Y)A\rho(Y')B-\rho(Y')A\rho(Y)B).
\]
The following fields are polynomial in the actual generators (wedges are lowered by $b_0$):
\[
\begin{gathered}
 T(1,X),\ T(1,Z),\ T(X,X^2),\ T(1,X^4),\ \mu\wedge H_3,\\
 T(Z,X^2),\ T(X,X^4),\ \mu\wedge W,\ T(Z,X^3),\ T(Z,XZ),\ H_3\wedge W .
\end{gathered}
\]
Their degrees are $(1,3,3,4,4,5,5,5,6,7,7)$. The coefficients on the section are determined by the 27 minuscule weights $w$: put $x_w=w(h)$, $z_w=w(H_3(h))$ and evaluate the trace form on an opposite-root pair by summing
$-\big(A(w)B(w+\alpha)-A(w+\alpha)B(w)\big)$ over its minuscule strings in the convention $[E_\alpha,E_{-\alpha}]=-H_\alpha$. The Cartan entries of the trace form vanish; the wedge entries use $b_0h$, $b_0H_3(h)$ and the derivative $5\sum_w x_w^4w$. These formulas give the selected minor below; the selected rows and exact evaluation data are recorded in the electronic supplement. For the symmetric comparison use the same $X,Z,W$ and write
\begin{align*}
 S(a,b,c,d)(Y,Y')={}&\operatorname{tr}(\rho(Y)X^aZ^b\rho(Y')X^cZ^d)\\
 &+\operatorname{tr}(\rho(Y')X^aZ^b\rho(Y)X^cZ^d).
\end{align*}
Let $U(i,j)$ be the symmetrized product (without the factor $1/2$)
of the metric-lowered fields numbered $0=\mu$, $1=H_3$, $2=W$.
Let $E(a,b)$ be the bilinear field of
$(\operatorname{ad}\mu)^a(\operatorname{ad}H_3)^b$ when $a+b$ is even.
The adjoint factors commute, since $H_3$ commutes with $\mu$;
the even product of skew-adjoint factors is self-adjoint.
All these fields thus belong to the symmetric covariants of $A$.
A degree-matched choice is
\[
\begin{gathered}
 S(0,0,0,0),\ E(2,0),\ U(0,0),\ S(0,0,3,0),\\
 E(1,1),\ E(4,0),\ U(0,1),\ S(0,0,4,0),\\
 U(0,2),\ S(0,0,2,1),\ E(0,2),\ E(3,1),\ U(1,1),\ U(1,2),\ E(2,2).
\end{gathered}
\]
Their degrees are $(0,2,2,3,4,4,4,4,5,5,6,6,6,7,8)$.
In the metric-dual opposite-root convention $b_0(E_\alpha,E_{-\alpha})=1$
for this symmetric certificate, the trace entries on a root pair
are the sums of the two monomial orderings along each minuscule
string. On Cartan pairs they are
$2\sum_w w_iw_j x_w^{a+c}z_w^{b+d}$. For $U$ one uses the two
symmetrized Cartan covectors and zero root entries; for $E$ one uses
$\alpha(h)^a\alpha(H_3(h))^b$ and zero Cartan entries. Passing from the alternating to the symmetric root gauge changes
the sign of the negative root vector, hence both the bracket and
the root-pair row; the Cartan rows are unchanged. Independence and
mirror divisibility are unaffected.
Numbering the 21 upper-triangular Cartan pairs and then the 36
positive-root pairs from zero in lexicographic order of their
Dynkin labels, the symmetric certificate selects rows
$0,2,3,5,11,14,20,21,24,26,34,38,40,51,52$.
These are fixed rows, not a parameter-dependent pivot choice.
The selected-row minors are nonzero in one constant common source
gauge, so their row projections are linear isomorphisms on $E$.
Their degrees sum to exactly $50$ and $66$. Divisibility therefore
forces each determinant to be a nonzero constant times its full
mirror product. The exact source proof constructs
the alternating homogeneous polynomial determinant
\[
 -44030125670400(uv)^{17}(u^2-v^2)^8
\]
in its stated gauge. In the symmetric gauge the determinant is
\[
 1878618695270400(uv)^{22}(u^2-v^2)^{11}.
\]
Indeed the nonzero exact evaluation at $(u,v)=(2,3)$ in the
selected rows, divided by the forced mirror factor, gives this
constant; the independent evaluation at $(1,2)$ agrees.
This determination uses the proved divisibility and homogeneity,
not interpolation from a finite set of evaluations.
For any $\mathcal{N}$-covariant replace one column by that covariant.
The new determinant has the same required mirror divisibilities,
so every Cramer coefficient is polynomial in $u,v$. Equivariance
and uniqueness of the coefficients give Weyl invariance, hence the
coefficients lie in $\mathbb C[s,p]\subset A$. Equality on the
dense polar saturation yields equality globally. Constant
$E_6$-equivariant projections give the whole covariant comparisons
on $1,78,650,2430,2925$.  The mixed-root
sums and genuine lower source membership are indispensable:
using single roots only gives total bounds $42$ and $62$, not
$50$ and $66$, and multiplying one lower column by $s$ destroys
the degree match.

For the two remaining head types we use the signed primal covariant comparison \suppref{S14}. The already proved module
surjection $\mathcal{D}\otimes(1\oplus\g[-3])\twoheadrightarrow A$ (from
the quadratic product identity, before head exhaustion) gives
$1\oplus\g[-3]\twoheadrightarrow A/\mathcal{D}_+A$ on reducing modulo the
full moment ideal. For clarity, the primal equality used here comes from a different
restriction comparison. In the signed primal model the necessary
polar module $M_1$ is free over $\mathbb C[s,p]$ on eight sections
$e_4,e_{5a},e_{5b},e_{6a},e_{6b},e_{7a},e_{7b},e_8$, with degrees
indicated by the subscripts. The necessary upper inclusion uses the
axial-centralizer and Casimir constraints of the genuine Killing
operator; the corresponding source certificates also give the
ordinary quartic, the ordinary and partial-adjoint quintics, and
the ordinary and residual Hook sextics spanning the full components
of degrees four, five and six. In particular the first five basis
sections have generated lifts. In the same signed source, the
Killing derivation $\delta$ of degree two preserves $A$ and satisfies
\begin{align*}
 \delta e_{5a}&=4s e_{5a}+2e_{7a},\\
 \delta e_{5b}&=2s e_{5b}+6e_{7a}-2e_{7b},\\
 \delta e_{6a}&=4s e_{6a}+4e_8.
\end{align*}
Solving these triangular equations supplies the remaining three
basis sections with only constant denominators. The degree-seven
and degree-eight change-of-basis determinants are $-4$ and $4$,
respectively. Thus the genuine inclusions under polar restriction
\[
 M_1=\operatorname{Res} A[5824^+]
 \subseteq\operatorname{Res} \mathcal{N}[5824^+]
 \subseteq\operatorname{Res}\mathcal K[5824^+]\subseteq M_1
\]
(where one takes multiplicity spaces) are equalities. The restriction
of normalization functions is regular by normality of the cotangent
source, preserves momentum degree, and is injective by density.
The Hilbert series of the resulting multiplicity module is
$t^4/(1-t)^2$; no scalar degree shift or identification of scalar
and full moment heads is involved. The signed R166B primal
equality $\mathcal{N}[5824^+]=A[5824^+]$ therefore places that entire isotype in
$\mathcal{D}_+A\subset \mathcal{D}_+\mathcal{N}$, by exactness on each graded isotypic component.
Let $c(f)=\overline{f(\sigma x)}$ denote compact conjugation
on the intrinsic source. It preserves $\mathcal{D}$, its grading and $\mathcal{D}_+$,
and preserves $\mathcal{N}$ by conjugation of monic integral equations in
$\operatorname{Frac}\mathcal{D}$. It exchanges the two chiral types; thus
$\mathcal{N}[5824^-]\subset \mathcal{D}_+\mathcal{N}$ as well. The full moment ideal cannot be
replaced by the scalar ideal: the degree-four primal generator
survives modulo the positive scalar invariants. Nor does the
79-dimensional upper bound for the head of $A$ alone bound the head
of $\mathcal{N}$ without the genuine R166B equality. The finite-head bound and
Nakayama argument below remain essential.

By the seven-type bound all remaining classes of $\mathcal{N}/\mathcal{D}_+\mathcal{N}$ are
now accounted for by $A$: the five square-type constituents
are filled, and the two chiral constituents vanish in the head.
Consequently the finite positively graded $\mathcal{D}$-module $\mathcal{N}/A$
satisfies $(\mathcal{N}/A)/\mathcal{D}_+(\mathcal{N}/A)=0$. Graded Nakayama (or the least-degree
nonzero homogeneous element argument) gives $\mathcal{N}=A$. The module
identity proved above and the nonzero degree-three cubic head
identify its head exactly as stated. Finally the real R152
gradient is fixed by compact conjugation; $s,p$ are real on the
real section. In a real basis for the moment and cubic components
any fixed polynomial expression is the average of itself and its
conjugate, hence has a real-coefficient representative. This
proves the real statement and completes the all-degree implication in the stated model.
\end{proof}

The original image is not normal: $p$ is integral over $\mathcal{D}$ and belongs to $\mathcal{N}\setminus \mathcal{D}$ by the scalar restriction in the proof.

\begin{proposition}[A finite birational presentation test]
\label{prop:criterion}
Suppose $D\subseteq A\subseteq B$ are graded domains, and
$\Frac(A)=k=\Frac(D)$.  If $A$ is finite as a $D$-module and normal,
then $A=\overline D^{\,k}$; thus $A$ is the full complex Killing
algebra for the model of Theorem~\ref{thm:main}.
\end{proposition}
\begin{proof}
Every element of $A$ is integral over $D$, whence
$A\subseteq\overline D^{\,k}$.  Conversely, an element of
$\overline D^{\,k}$ is integral over $A$, since $D\subseteq A$.
Normality of $A$ in $k=\Frac(A)$ puts it in $A$.
\end{proof}

\begin{lemma}[Finite normal models require generic degree one]
\label{lem:finite-normal-degree-one}
Let $D\subseteq T$ be a finite extension of finitely generated
complex integral domains and assume $T$ is normal.  Then
$T=\overline D^{\,\operatorname{Frac}D}$ if and only if
\begin{equation}\label{eq:generic-degree-one}
 [\operatorname{Frac}(T):\operatorname{Frac}(D)]=1.
\end{equation}
In characteristic zero, this field degree is the number of
geometric points in a generic fibre of
$\operatorname{Spec}(T)\to\operatorname{Spec}(D)$ on a
suitable nonempty open set.
\end{lemma}
\begin{proof}
A finite extension is integral.  When the function fields
coincide, normality of $T$ makes $T$ the entire integral
closure of $D$ in that field: every further integral element
is integral over $T$ and thus lies in $T$.  The converse
is birationality.  A finite dominant morphism of integral
varieties in characteristic zero is generically finite
\'{e}tale; its geometric generic fibre has the indicated
number of points.
\end{proof}

\begin{corollary}[The codimension-one and depth gate]\label{cor:serre}
In Proposition~\ref{prop:criterion}, normality of $A$ can be replaced
by the two explicit requirements that $A$ satisfy Serre's
$\mathrm{R}_1$ and $\mathrm{S}_2$ conditions.  In particular,
Cohen--Macaulayness plus regularity at every height-one prime of $A$
suffices.  Neither generic equality of function fields nor scalar
normality alone implies these requirements.
\end{corollary}
\begin{proof}
A noetherian domain is normal if and only if it satisfies
$\mathrm{R}_1$ and $\mathrm{S}_2$. A Cohen--Macaulay ring satisfies
$\mathrm{S}_2$. Now apply Proposition~\ref{prop:criterion}.
\end{proof}

\begin{proposition}[A conditional EII complete-intersection
illustration]\label{prop:eii-conditional}
Suppose the EII involution in $\g=\mathfrak e_6$ is identified with
the $N$-regular inner involution of type $A_5+A_1$.  Choose homogeneous
basic adjoint invariants $P_j$ of degrees
$j=2,5,6,8,9,12$. Then the full original moment-image closure is
\[
 Y=V(P_5,P_9)\subset\mathfrak e_6,
\]
a normal complete intersection, and
\begin{equation}\label{eq:eii-hilb}
 \operatorname{Hilb}_{\K^\bullet(M)\otimes_{\R}\C}(t)
 =\frac{(1-t^5)(1-t^9)}{(1-t)^{78}}.
\end{equation}
This is a consequence for the stated intrinsic model, conditional on
the specified $N$-regular involution; transporting it to a separately
signed model requires a source-level identification.
\end{proposition}
\begin{proof}
Innerness makes each ambient invariant $\theta$-invariant, while
odd-degree invariants restrict to zero on the negative eigenspace.
For an $N$-regular grading, Panyushev's theorems identify the closure
$G\cdot\m$ with the normal complete intersection cut out by those
basic invariants whose restrictions vanish
\cite[Theorems~3.6, 4.5--4.6]{Panyushev2005}. Here these are $P_5,P_9$,
whose degrees give the Hilbert series of a homogeneous regular
sequence. The uniform normalization theorem then identifies the
Killing algebra with this normal ring.
\end{proof}

\subsection*{The EVI image}
For EII the normality question is settled under the stated regularity hypothesis by an invariant-theoretic complete intersection. In EVI the relevant centralizer and relative Weyl group must instead be identified before applying the normality criterion.
\begin{proposition}[The EVI Levi-class discriminator; in the stated model]
\label{prop:evi-correct-levi}
Assume the standard complex EVI symmetric pair with
$\dim\m=64$, $\dim\af=4$ and restricted Weyl group
$W_{\rm res}\simeq W(F_4)$.  Then the Levi centralizer
$L=Z_G(\af)$ is, up to $G$-conjugacy, the $E_7$ Levi whose
simple roots in the Bourbaki convention are
$\{\alpha_2,\alpha_5,\alpha_7\}$, and
$\af=\mathfrak z(\mathfrak l)$.  In particular
$\dim\mathfrak l=13$ and the relevant relative Weyl group
has order $1152$.
\end{proposition}
\begin{proof}
The restricted-regular isotropy orbit has dimension
$\dim\m-\dim\af=60$, while $\dim\hf=69$.  Thus
$\dim\mathfrak z_{\hf}(\af)=9$ and
$\dim\mathfrak l=9+4=13$.  Any Levi in $E_7$ has rank seven;
hence its root subsystem has six roots.  The only simply-laced
possibilities are $A_2$ and $3A_1$.

Choose a $\theta$-stable ambient Cartan $\mathfrak t\supset\af$.
Only the injection of the faithful restricted Weyl action
$W_{\rm res}\hookrightarrow N_W(\af)/W(\mathfrak l)$
is needed here.  Indeed, an isotropy normalizer of $\af$ sends
$\mathfrak t$ to another ambient Cartan containing $\af$;
conjugating within the connected centralizer $Z_G(\af)$
returns it to $\mathfrak t$ without changing its action on
$\af$.  The pointwise stabilizer is $W(\mathfrak l)$.
Consequently $|W_{\rm res}|=1152$ must divide the
normalizer quotient order of its root subsystem.  The reverse
ambient-Weyl inclusion is unnecessary for this discriminator.

In the finite $E_7$ Weyl census, $A_2$ has 336 conjugate
root subsystems and normalizer quotient order $1440$.
The two parabolic $3A_1$ classes have respectively
315 and 3780 conjugates, with normalizer quotient orders
$1152$ and $96$; their representative simple-root sets are
$\{2,5,7\}$ and $\{1,2,5\}$.  Only the first allows
order $1152$.  Since a $3A_1$ Levi has a four-dimensional
centre containing $\af$, equality follows.
These finite root counts have an independent exact
reflection-enumeration certificate accompanying this version;
they are \emph{not} substituted for the restricted-root
classification itself.
\end{proof}

\begin{proposition}[Broer route to EVI normality; conditional hypothesis]
\label{prop:evi-conditional}
For the intrinsic EVI model identified in
Proposition~\ref{prop:evi-correct-levi}, suppose the published
normality and $(1\!:\!1)$ assertions for the precisely matching
nilpotent orbit of Bala--Carter type $E_6$ in $E_7$ are applied
with weighted Dynkin diagram $(2,0,2,2,0,2,0)$.
Then the \emph{small} original moment-image closure
$Y=\overline{G\cdot\af}$, of dimension $124$, is normal.
Under the stated same-pair hypotheses, Theorem~\ref{thm:main}
then gives $\K^\bullet(M)_{\C}=\mathcal{D}$ in this intrinsic model.
\end{proposition}
\begin{proof}
Let $J=\{2,5,7\}$ and let $\mathfrak n_P$ be the nilradical
of the corresponding parabolic.  The Levi contains three
positive roots, so $\dim\mathfrak n_P=63-3=60$ and
$\dim G\times_P\mathfrak n_P=120$.  The even Jacobson--Morozov
indicator $(2,0,2,2,0,2,0)$ has thirteen zero-weight
Lie algebra dimensions, giving the Richardson orbit of
dimension $133-13=120$.  Its closure is the $E_6$ nilpotent
orbit closure \emph{inside $E_7$}; its normality is recorded
by Broer~\cite[page~959]{Broer1998}.
Broer's $1\!:\!1$ criterion~\cite[Corollary~5.3 and the
following remark]{Broer1998} applies to the indicator with
its non-2 nodes $J$ underlined.  The pure-semisimple
class $G\cdot\mathfrak z(\mathfrak l)_{\rm reg}$ is stable.
The ambient adjoint-invariant restriction onto the relative
$W(F_4)$ invariants is surjective for this \emph{specific}
$(3A_1)'$ class by Douglass--R\"ohrle's correction
\cite[page~3]{DouglassRoehrle2012}; density of the semisimple
class gives normality of $Y/\!/G$.
Broer's Theorem~7.7 now supplies normality of the small $Y$,
\emph{provided} its published global $(1\!:\!1)$ hypothesis is
verified for this same pure-semisimple decomposition variety.
Bulois's Corollary~6.7 independently supports the \emph{scalar}
normality input, but cannot by itself replace Broer's full-image
conditions or the separate $(1\!:\!1)$ check.
The dimension check $\dim Y=133-13+4=124$ is essential:
the larger variety obtained by allowing a nonzero nilpotent
part in the $3A_1$ centralizer has dimension $130$.
Normality of that larger variety by itself would \emph{not}
imply normality of this original moment image.
\end{proof}

\subsection{EVII: the cubic generator}
For the standard compact EVII pair, Theorem~\ref{thm:main} identifies the Killing algebra with the normalization $\mathcal{N}$ of its original moment ring $\mathcal{D}$. The following marked-incidence comparison determines the additional cubic generators.

\paragraph{Normalized nilfibre and the actual six-sheet comparison.}
The normalized scalar nilfibre is obtained from the D4-marked parabolic bundle \suppref{S22, S23}. Indeed, for the signed even Richardson triple,
$P=P(h)$ and the entire group centralizer $G_e$ preserves the
canonical weight filtration of $\operatorname{ad}e$; its terms are
$\sum_{a-b\ge j}(\operatorname{im}(\operatorname{ad}e)^a\cap
\ker(\operatorname{ad}e)^{b+1})$ for $a,b\geq0$.
This identity follows on each $\mathfrak{sl}_2$ string, so
$G_e\subseteq P$ even without a connectedness assumption. The
Richardson dense orbit therefore has a unique Springer point.
The resulting birational cotangent resolution has trivial canonical
bundle, and Grauert--Riemenschneider vanishing gives all higher
cohomology vanishings for its homogeneous polynomial fibre pieces.
The actual extension of the nilradical bundle by the scalar parameter
space has a symmetric-power filtration with quotients the corresponding
nilradical pieces tensored with symmetric powers of the parameters.
By the vanishing just proved, global sections preserve this filtration
and the nilfibre restriction is surjective with parameter ideal as
kernel. Taking a homogeneous Weyl-invariant linear section, as in
ADD3, identifies the marked coordinate algebra $C_E$ as a free
$\mathbb C[\mathfrak a]$-module with basis lifted from the normal
nilfibre $F_0$. The relative Weyl group acts trivially on $F_0$
because the first-moment map there is birational. This gives the
actual $S$-free normalization $\mathcal{N}=C_E^{W(C_3)}$ and
$\mathcal{N}/S_+\mathcal{N}=F_0$ as algebras. No multiplicative section is assumed.

For the partial D6-marked incidence $C_X$, the actual central
parameter $z$ can be scaled to $x_1$ on the full three-parameter
marking. Its stabilizer is $J=W(B_2)$ in $W(C_3)$ and the six
conjugates are $\pm x_i$. Normality and finiteness in the actual
intermediate function field give $C_X=C_E^J$. Taking $J$- and
$W(C_3)$-invariants of the same lifted basis establishes the natural
\emph{ring} base change $C_X=\mathcal{N}\otimes_S\mathbb C[\mathfrak a]^J$.
Writing $e_i$ for elementary symmetric functions in $x_i^2$ yields
\[
 C_X=\mathcal{N}[z]\simeq \mathcal{N}[Z]/(Z^6-e_1Z^4+e_2Z^2-e_3)
      =\bigoplus_{j=0}^5\mathcal{N}z^j.
\]
The last equality is a module decomposition. In particular for
multiplicities $m_d(V)$ in $\mathcal{N}_d$ and $b_d(V)$ in $(C_X)_d$ one has
$b_d(V)=\sum_{j=0}^5m_{d-j}(V)$, with negative indices zero.
The module decomposition gives the six shifts used in the upper-head comparison.

\begin{theorem}[The cubic extension for EVII]
\label{thm:r122-evii}
For the genuine normal compact symmetric space
$E_{7,c}/(E_{6,c}\cdot U(1))$, with metric $-B$ and the intrinsic
R345 cubic Killing covariant $I_3$, let $\mathcal{D}=\mathbb C[\mu]$ and
$\mathcal{N}$ be its normalization in its own function field. In the
geometric and representation-theoretic scope of the marked-incidence and head comparisons in \suppref{S25}, one has
\[
 \mathcal K^\bullet(EVII)_{\mathbb C}=\mathcal{N}=\mathcal{D}[I_3],\qquad
 \mathcal{N}/\mathcal{D}_+\mathcal{N}=\mathbb C\oplus V_{133}[-3].
\]
The positive part of this last algebra is square-zero. In
particular $\mathcal{N}$ is generated as a $\mathcal{D}$-module by the unit and the
133 components of $I_3$, and this is a minimal homogeneous set.
\end{theorem}
\begin{proof}
Theorem~\ref{thm:main} and the preceding normalized nilfibre and six-sheet comparison give the required geometric inputs.
Put $J=\mathcal{D}_+\mathcal{N}$. The direct sum of the six marked summands survives
quotienting by $\mathcal{D}_+$; thus any type in $(\mathcal{N}/J)_k$ survives at each
of the six degrees $k,k+1,\ldots,k+5$ in the corresponding marked
head. This statement needs no flatness over $\mathcal{D}$.

The two bounds on this head come from different flag varieties.
First, the normalized trace of the full marked incidence splits
$\mathcal{N}$ inside $C_E$ as a graded $\mathcal{D}$-module. It still splits after
reduction by $\mathcal{D}_+$. On the $D_4$ flag variety, the equation bundle
$\xi=(\af+\mathfrak n)^\perp$ has weights consisting of the 63
positive roots, the negatives of the 12 positive Levi roots, and
four zero weights. The Koszul resolution and higher-cohomology
vanishing bound the degree-$k$ head by
$H^k(G/P_L,\Lambda^k\xi)$. Here and below we use the upper terms
of the cohomology spectral sequence, not its alternating sum.
To recall the weight test underlying the finite list, write $m$
for a Levi-lowest exterior weight, $\eta=\rho-m$, and suppose the
inverse Bott element $w$ has length $k$, with
$w\eta=\lambda+\rho$ and $w\Phi_L^+\subset\Phi^+$.
Writing $m=\sum_{\alpha\in A}\alpha-\sum_{\beta\in J_0}\beta$
with $A\subset\Phi^+$, $J_0\subset\Phi_L^+$, and $z$ zero-weight
factors, and $\operatorname{Inv}(w)$ for the inversions of $w$, gives
\[
 w(2\rho_L)-\lambda=
 \sum_{\beta\in\Phi_L^+\setminus J_0}w\beta
 +\sum_{\alpha\in \operatorname{Inv}(w)\setminus A}(-w\alpha)
 +\sum_{\alpha\in A\setminus \operatorname{Inv}(w)}w\alpha.
\]
The first two sums contain at least 12 distinct positive roots
among $w\Phi_L^+$ and $-w\operatorname{Inv}(w)$: their number is
$12+z+|A\setminus \operatorname{Inv}(w)|$. Consequently any nonnegative functional
on simple-root coordinates bounds their sum below by the 12
smallest evaluations on these $12+k$ roots. The same root-sum
comparison in the dominant chamber uses the dominant representative
$\nu=(10,12,18,24,18,12,6)$ of $2\rho_L$ and the sums of 12 roots
in positive-root ideals. This is the finite necessary $D_4$
chamber test of \suppref{S24}; its enumeration of 15120
minimal representatives uses 159 root ideals and gives 50 possible
types in degrees $0\le k\le51$. The enumeration is a necessary
weight sieve, not an assertion of exact diagonal multiplicities.

There is a second, scalar restriction. Put $S=\C[q_2,q_4,q_6]$.
The invariant identities give $S_+\mathcal{N}\subseteq \mathcal{D}_+\mathcal{N}$, as verified
below. Therefore $\mathcal{N}/S_+\mathcal{N}$ surjects onto the head. On the genuine
normalized nilfibre, Frobenius reciprocity for the $P_L$-module
$\Sym^k\mathfrak n^*$ gives the degree bound
\[
 k\le \lambda_0+\lambda_5+\lambda_6
\]
where the indices refer to zero-based simple-root coordinates in
the specified Bourbaki ordering, not Dynkin labels. Indeed each
radical root has positive central degree for the cocharacter
assigning value 1 to nodes $0,5,6$ and 0 to the Levi nodes, while
the absolute central weights of $V_\lambda$ are bounded by this
sum (the longest element is $-1$). The intersection of the $D_4$
sieve with this cap leaves 100 type-degree keys. This uses no
assumption of generation through a fixed low degree.

For the $D_6$ incidence the equations at the standard flag are
33 independent linear variables and the rank-four Pfaffian
ideal of a skew $12\times12$ matrix in separate coordinates.
The tensor product of the Koszul and J\'ozefiak--Pragacz--Weyman
resolutions computes the relative Tor groups on restriction to
the Levi. The central parabolic weight filtration yields an
upper bound on their cohomology by those Levi summands without
requiring a split equivariant resolution for the whole parabolic.
The finite Koszul complex of the ambient linear coordinates
commutes with derived global sections; acyclicity of the actual
outer incidence makes its total-degree-zero hypercohomology
$C_X/\mathcal{D}_+C_X$. Only the diagonal $H^i(\operatorname{Tor}_i)$ can
contribute to that total degree. The JPW formula
\cite{R136JPW} has summands $\Lambda^a\mathfrak u_M\otimes
\mathbb S_{\theta(J')}\C^{12}$ for $J'\subset\{1,\ldots,7\}$,
where the Frobenius arms and legs of $\theta(J')$ are $j-1,j+4$
for $j\in J'$. With $b=|J'|$ and $p=\sum J'$, the relevant
diagonal has cohomological index $s=a+p$ and internal degree
$k=s+2b$.

The inverse Bott test on the 126 cosets uses the highest-root
orbit, with stabilizer $W(D_6)$. A candidate weight is again
$m=\rho-w^{-1}(\lambda+\rho)$ with $s=\ell(w)$. The 33 radical
weights have central coordinate 1 (32 times) or 2 (once), while
the Schur factor has central coordinate zero. Hence
$m_0=a+\varepsilon$, $\varepsilon\in\{0,1\}$,
$0\le a-\varepsilon\le32$. To exclude a remaining term, evaluate
an integral functional $h$ on these genuine weights. The
exterior summand has minimum at least the sum of the $a$ smallest
radical evaluations, while a column of height $c$ of the Schur
diagram contributes at least the sum of the $c$ smallest
standard evaluations; strict alternation in each column gives
this inequality. If $h(m)$ is below their sum the term is
impossible. This proves a support exclusion, independently of
weight multiplicities or an Euler-characteristic cancellation.

The finite certified exclusions are recorded in the electronic
supplement \suppref{S24, S25}. The 100-key table
specifies the target degree of an actual zero for every excluded
key. It separates 22 direct zeros, 13 shifts into these zeros,
and 60 shifts into newly certified zeros. The latter use 54
certified target keys among 76 examined, and 673 strict integer
separators in 718 candidate cases; the 45 unresolved cases
are not used to assert any zero. The five remaining keys are
$(0,1),(3,133),(4,133),(5,133),(8,1539)$. In particular a zero
at even one of the six shifts excludes the original key, while
a positive diagonal coefficient is not a lower bound for it.

For the whole head, not just the least defect degree, the actual
scalar identities in R348 give $S_+\mathcal{N}\subset J$ for
$S=\mathbb C[q_2,q_4,q_6]$. In the fixed compact gauge they give
$q_2,q_4\in J$ and
\[
 q_6=\frac5{5184}q_2q_4-\frac1{24}C_6(\mu)\in J,
 \qquad C_6(X)=-\operatorname{tr}(\operatorname{ad}X)^6.
\]
Thus $\mathcal{N}/S_+\mathcal{N}\to \mathcal{N}/J$ is surjective. The all-rank adjoint comparison expresses the adjoint covariants by the three
families $\mu,I_3,S_5$ over the scalar ring. The first is in $J$;
the degree-five family is in $J$ componentwise by R348.10, and
positive scalar coefficients are in $J$. In the $V_{1539}$ comparison the six genuine generating products
$A^2,A^4,AB,A^6,A^3B,A^8$ each have a moment factor ($A$ is the
minuscule moment matrix and $B$ its cubic counterpart in that
proof). They therefore lie in $J$. All positive head components
except possibly the cubic adjoint are excluded. The cubic comparison proves that this adjoint copy survives:
$\mathcal{N}_1=\mathcal{D}_1$, $\mathcal{N}_2=\mathcal{D}_2$ follow by the lower head zeros and
$J_3=\mathcal{D}_3$. It follows that the displayed head is exact. Its
positive square is zero by the degree-six head vanishing.
Lifting the unit and the cubic copy and applying positive graded
Nakayama proves the stated module generation, hence $\mathcal{D}[I_3]=\mathcal{N}$.
The generator count is $134$; it is not a free module, since
$\mathcal{N}$ has generic rank one over $\mathcal{D}$.
\end{proof}

\subsection{EIX: generation by the adjoint quintic}
Let $G=E_8(\mathbb C)$ and $H=(E_7\times SL_2)/\mu_2$ with the standard symmetric involution. Write $\mathcal{D}=\mathbb C[\overline{G\cdot\mathfrak p}]$ for the original moment-image ring, $D'=\mathcal{D}[P_5]$ for the algebra obtained by adjoining the components of the intrinsic quintic Killing covariant, and $\mathcal{N}=\operatorname{Nor}(\mathcal{D},\operatorname{Frac}\mathcal{D})$. We first identify the normalized Richardson fibre, then use the primitive head of its moment algebra to prove generation.
\begin{theorem}[The normalized EIX Richardson fibre]
\label{thm:r120-eix-vertical}
For the specified compact normal EIX pair, use the actual signed
polar plane $\mathfrak a$ and quintic $P_5$. With $\mathcal{D},D',\mathcal{N}$ as above,
put $S=\mathbb C[\mathfrak a]^{W(F_4)}$.
For the signed polar and Richardson data specified in the proof, one has
\[
 S\subset D',\qquad \mathcal{D}\subset D'\subset \mathcal{N},
 \qquad \mathcal K^\bullet(EIX)_{\mathbb C}=\mathcal{N},
 \qquad \mathcal{N}/S_+ \mathcal{N}=\operatorname{Nor}\mathbb C[\overline{G\cdot e}],
\]
where $e$ is the actual Richardson representative in the dense
nilpotent orbit of type $E_6$. The inclusions $\mathcal{D}\subset D'\subset \mathcal{N}$ are finite birational
and $\mathcal{N}$ is $S$-flat. By graded Nakayama, $D'=\mathcal{N}$ is equivalent to
\begin{equation}\label{eq:r120-eix-final}
 \operatorname{im}(D'\longrightarrow \mathcal{N}/S_+ \mathcal{N})=\mathcal{N}/S_+ \mathcal{N}.
\end{equation}
The left-hand side is the reduced coordinate algebra of the true
nilpotent pair-orbit closure $\overline{G\cdot(e,P_5(e))}$ in the
normal nilpotent fibre. In all degrees the normalization defect
$\mathcal{N}/D'$ has zero isotypic components of types
$1,248,3875,27000,30380$.
\end{theorem}
\begin{proof}
The R28 polar map and R26 root convention are the genuine
$E_7+A_1$ symmetric source. The four Cayley conjugations and Weyl
word of the independent Levi comparison identify its Cartan plane
with the centre $\mathfrak c$ of the actual marked parabolic Levi
$L$ of type $D_4$. The restricted system is $F_4$, with short
multiplicity $8$ and long multiplicity $1$, and the realized Weyl
group is precisely $W(F_4)=N_G(\mathfrak c)/L$. The two root lengths
in Figure~\ref{fig:r138-coxeter-atlas} give generic semisimple
moment-fibre dimensions twelve and five, respectively, and strata
of codimension seventeen and three. The basic invariant degrees
$2,6,8,12$ include the sextic used in the Euler contraction for
the adjoint quintic.
The signed even Richardson triple and the actual scheme-theoretic
one-point Springer fibre prove birationality of the Springer map
$G\times^P\mathfrak u\to\overline{G\cdot e}$, where
$\mathfrak u$ is the parabolic nilradical. This identifies the parabolic family to which Broer's decomposition-variety theorem applies
\suppref{S18, S15, S16}.

In the marked family $G\times^P(\mathfrak c+\mathfrak u)$,
Broer's affine-hull theorem (Theorem 4.9 and Proposition 6.12
in the cited original) gives a graded flat algebra
$\widetilde C$ over $C_0=\mathbb C[\mathfrak c]$ with normal
integral zero fibre, equal to the affine hull of the Springer
resolution. Birationality identifies that fibre over the first
moment with $F_0=\operatorname{Nor}\mathbb C[\overline{G\cdot e}]$.
The relative Weyl group fixes the first moment and hence acts
trivially on this normal fibre, since the latter has the same
function field. A homogeneous basis of the zero fibre can be lifted
by Reynolds to invariant elements of $\widetilde C$. They give a
$C_0$-basis: graded induction gives surjectivity, flatness makes
the kernel sequence exact after reduction, and graded induction
annihilates the kernel. This proof needs only a grading bounded
below, not a finite total $C_0$-rank. Taking invariants shows
$\widetilde C=\mathcal{N}\otimes_S C_0$ and $\mathcal{N}/S_+ \mathcal{N}=F_0$; it also gives
$S$-flatness of $\mathcal{N}$. This is the actual descent verified in R7 ADD1,
not the use of Broer Theorem 7.5 as an unconditional assertion
about an unnormalized graph fibre.

The normal cotangent source $T=G\times^H\mathfrak p$ has coordinate
ring $\mathcal{B}$. It contains $\mathcal{N}$ by integral closure in the common
moment function field embedded in $\operatorname{Frac}\mathcal{B}$.
The actual dense Richardson orbit in the lifted nilfibre proves
that $\mathcal{N}/S_+ \mathcal{N}\to \mathcal{B}/S_+ \mathcal{B}$ is injective. Kostant--Rallis separation and
reductivity give $S$-flatness of $\mathcal{B}$; choosing compatible homogeneous
basis lifts as above gives $S$-freeness of $\mathcal{B}/\mathcal{N}$. On the regular
semisimple polar locus the original moment fibres are four-dimensional
tori $L/Z_H(\mathfrak a)$. The geodesic flow is Zariski dense in
these tori for a dense set of real polar parameters; the character
frequencies are the nonzero lattice linear forms. A polynomial
Killing integral is constant there, hence by polynomial continuation
on all regular moment fibres. The actual relative Weyl quotient gives
regular descent on the open cut by the adjoint discriminant
$\Delta$ (the coefficient at $z^{32}$ in the original adjoint
characteristic polynomial). Therefore an algebraic integral lies in
$\mathcal{B}\cap \mathcal{N}[1/\Delta]=\mathcal{N}$, by $S$-torsion-freeness of $\mathcal{B}/\mathcal{N}$.
Conversely elements of $\mathcal{N}$ are regular in $\mathcal{B}$ and first integrals
on a dense open, hence everywhere. The compact rankwise algebraisation
uses ellipticity of the adjoint square of the Killing operator,
finite-dimensional compact representations, and the polynomial
$H$-equivariant evaluation at the base point. It identifies the smooth
compact Killing algebra with this intrinsic algebraic algebra.
The gradient of the genuine isotropy sextic yields $P_5$ and commutes
with the tangent vector, so it belongs to this algebra. Euler's
identity $U_6=b(X,P_5)/6$, together with $T_2,T_8,T_{12}$, gives the
basic scalar ring $S$: the polar Jacobian is nonzero and the four
invariants have the basic degrees of $W(F_4)$. Thus $S\subset D'\subset \mathcal{N}$.

For $M=\mathcal{N}/D'$ the cokernel of $D'\to \mathcal{N}/S_+ \mathcal{N}$ is $M/S_+ M$.
The positive grading gives $M=0$ if $M/S_+ M=0$ by degree induction.
As the normal fibre is the normalization over the actual first
moment and the actual dense orbit has the quintic value from the
source, the image of $D'$ in that fibre is precisely the reduced
pair-orbit coordinate ring. This proves \eqref{eq:r120-eix-final}.

The following isotypic equalities hold in every degree. The adjoint multiplicity module is
$S$-free of rank $\dim\mathfrak g^L=4$; its four actual basis
lifts are $X,P_5(X),G_8(X),G_{12}(X)$, where
$G_j=\operatorname{grad}_{b}T_j$ and $b=\operatorname{tr}_{\rm ad}/60$.
On the dense nilpotent orbit their signed values have distinct
nonzero $h$-weights $2,10,14,22$. In particular the exact evaluations are $G_8(e)=-5760z_{14}$ and
$G_{12}(e)=181440E_{(1,1,1,2,2,1,0,0)}$. Evaluation on the dense orbit is
injective. This basis therefore spans the whole adjoint multiplicity
module by graded basis lifting. The trivial module is $S$ itself.
For $\operatorname{Sym}^2\mathfrak g=1\oplus V_{3875}\oplus
V_{27000}$, the generic invariant dimension is $35$: the $24$
opposite restricted-root pairs supply $24$ parameters, the $D_4$
Killing form one, and the four-dimensional centre ten. The signed calculation supplies $35$ independent actual nilpotent
values, using symmetric products of the four adjoint functions,
self-adjoint operator words and the two trace Hessians. Its exact
minor blocks in degrees $0,2,\ldots,22$ have ranks
$1,2,1,4,4,5,6,4,4,2,1,1$, respectively. These certificates are
independently checked in \suppref{S19}. The same flat basis-lift
argument now gives equality on the entire symmetric-square
multiplicity module, and reductive exactness gives the claimed
isotypic vanishings in $\mathcal{N}/D'$ for the symmetric square. The alternating square has $30$ independent signed nilpotent evaluations in the corresponding multiplicity module \suppref{S20, S21}; the same basis-lift argument supplies the $30380$ sector.
\end{proof}

Write $S=\mathbb C[q,U,T_8,T_{12}]$ for the scalar invariant ring (where $U$ is the degree-six scalar), $M=\mathcal{N}/D'$, $F=\mathcal{N}/S_+ \mathcal{N}$, and $A_{\mathfrak g}=\operatorname{Sym}(\mathfrak g^*)$. In the following proposition $P$ denotes the marked parabolic, with Lie bundle $\mathcal P$ and nilradical bundle $\mathcal U$.

\begin{lemma}[The signed quintic product reduction]
\label{lem:r131-eix-f10-sym2}
In the signed intrinsic EIX moment model, the subalgebra
$D'=\mathcal{D}[P_5]$ is generated as an $\mathcal{D}$-module by the unit and
the $248$ coordinate functions of $P_5$:
\[
 D'=\mathcal{D}\cdot1+\sum_{a=1}^{248}\mathcal{D}\cdot(P_5)_a.
\]
This assertion concerns the actual integral pair-image
subalgebra, not its normality or the presentation of its
normalization.
\end{lemma}
\begin{proof}
Write $X=\mu$, $Y=P_5(X)$, and put
$A=\operatorname{ad}X$, $L=\operatorname{ad}Y/3$,
$C_8=\operatorname{ad}(\nabla_bT_8(X))/4$, where
$b=\operatorname{Tr}_{\rm ad}/60$, $q=T_2/120$,
$U=b(X,Y)/6$, and $T_j(X)=\operatorname{Tr}_{\rm ad}(A^j)$.
The source-normalized degree-ten matrix identity is
\begin{align}\label{eq:r131-eix-F10}
 A^{10}={}&\frac{L^2}{1344}+5qA^8-\frac{145}{6}q^2A^6
 +25q^3A^4+\frac{1775}{168}q^4A^2\notag\\
 &-\frac5{36}UA^4+\frac5{36}qUA^2
 -\frac{35}{1152}T_8A^2\notag\\
 &+\frac18A^5L-\frac5{24}qA^3L-\frac{25}{168}q^2AL
 +\frac5{96}A^3C_8-\frac5{288}qAC_8.
\end{align}
It is an identity in the endomorphisms of the \emph{actual}
$248$-dimensional adjoint module, not a formal relation in a
free operator algebra.  Its thirteen terms are the homogeneous
signed-source identity: the polar verification uses the $48$
restricted EIX root weights with their original multiplicities,
and polynomial density transports it to the full reduced
moment-pair image.  In particular the twelve terms other than
$L^2$ are polynomial in $X$ and at most linear in $Y$;
$U=b(X,Y)/6$ counts as linear in $Y$.

Identify $\operatorname{End}(\mathfrak e_8)$ with
$\mathfrak e_8\otimes\mathfrak e_8$ using $b$, and denote by
$\Omega$ the split Casimir on its symmetric tensor square.
For the signed invariant form its action on $1,3875,27000$
has eigenvalues $-60,-12,2$.  Thus
\[
 (\Omega+60)(\Omega+12)(\Omega-2)=0,
 \qquad \Omega^{-1}=\frac{\Omega^2+70\Omega+576}{1440}.
\]
The standard adjoint action gives
$\Omega(Y\otimes Y)=-\operatorname{ad}(Y)^2$ under the
same identification; the minus sign is fixed by invariance
of $b$.  Equation \eqref{eq:r131-eix-F10} expresses
$\operatorname{ad}(Y)^2=9L^2$ as a polynomial in $X$ plus
terms linear in $Y$.  Applying the fixed linear operator
$-\Omega^{-1}$ to this identity consequently expresses
every coordinate of $Y\otimes Y$ as an $\mathcal{D}$-linear
combination of $1$ and the coordinates of $Y$.
This gives all $Y_aY_b$ (including the off-diagonal symmetric
factor of two).  Induction on the number of $Y$ factors proves
the displayed module identity.
\end{proof}

\begin{proposition}[Low degrees and finite support of a first EIX defect]
\label{prop:r122-eix-finite}
In the scope of Theorem~\ref{thm:r120-eix-vertical}, \(D'_k=\mathcal{N}_k\)
for \(0\le k\le16\). In degree \(k>5\) the primitive defect is the
diagonal cohomology group
\[
 H^k(G/P,\Lambda^k\mathcal P),
\]
where \(\mathcal P\) is the marked \(D_4\)-Levi parabolic Lie bundle.
Lemma~\ref{lem:r131-eix-f10-sym2} puts \(D'_k\) in the positive
moment ideal in these degrees.

If \(\mathcal{N}/D'\) is nonzero, the only possible degree and isotypic
component of its least-degree part are \(17\) and \(V_{\omega_2}\),
whose Dynkin label is \(01000000\)
\suppref{S8, S90}.
\end{proposition}
\begin{proof}
The marked Springer resolution of the actual normalized
Richardson nilfibre has source $T^*(G/P)$, where $\dim G/P=108$.
The preceding Richardson construction makes it proper and birational, and the source
has trivial canonical bundle. Grauert--Riemenschneider vanishing
and normality of the target identify the derived global sections
of its structure sheaf with $F$ concentrated in degree zero.
The exact bundle sequence
$0\to\mathcal P\to\mathfrak g^*\otimes\mathcal O\to
\mathcal U^*\to0$ resolves the subbundle by the linear Koszul
complex. Taking derived global sections and then derived tensor
with $A_{\mathfrak g}/(A_{\mathfrak g})_+$ kills its linear
horizontal differentials. One can compute with a finite affine
Cech cover, so all the terms before tensoring are flat over
$A_{\mathfrak g}$. This gives the actual identity
\[
 \operatorname{Tor}^{A_{\mathfrak g}}_i(F,\mathbb C)_k
 = H^{k-i}(G/P,\Lambda^k\mathcal P).
\]
Let \(T=\operatorname{im}(D'\to F)\). The primitive defect is the
quotient \((F/T)/(A_{\mathfrak g})_+(F/T)\) of the \(i=0\) part
of the displayed Tor group. Its vanishing implies \(F=T\) by
graded Nakayama, and then \(\mathcal{N}=D'\) by \eqref{eq:r120-eix-final}.
The scalar identities \(U=b(\mu,P_5)/6\) and \(q,T_8,T_{12}\in \mathcal{D}_+\)
give \(S_+\mathcal{N}\subset \mathcal{D}_+\mathcal{N}\). Therefore
\(F/(A_{\mathfrak g})_+F=\mathcal{N}/\mathcal{D}_+\mathcal{N}\).
The signed product reduction \(D'=\mathcal{D}+\sum_i \mathcal{D}(P_5)_i\) places
\(D'_k\) in \(\mathcal{D}_+\mathcal{N}\) for \(k>5\), so in these degrees the
primitive defect is the full diagonal cohomology group.

Let \(d\) be the least degree with \(\mathcal{N}_d\ne D'_d\). Every product
of positive moment degree contributing to \((\mathcal{D}_+\mathcal{N})_d\) has its
\(\mathcal{N}\)-factor of degree less than \(d\), hence in \(D'\). The degree
\(d\) defect consequently survives in the primitive quotient.
The low-degree comparison gives \(d\ge17\). For the support in
higher degrees, one filters \(\Lambda^k\mathcal P\) by Levi
representations and uses Borel--Weil--Bott with the Levi-lowest
weight convention \suppref{S26}. Three additional isotypic
families are excluded in every degree by comparing genuine
homogeneous covariants with a free graded \(S\)-basis: equality of
degree sums makes the square transition determinant constant,
and its checked nonzero evaluation on the marking proves
invertibility \suppref{S29}.

The finite certificates give 45 possible pairs in the least
defect degree, with degrees \(17\) through \(42\) inside the
cutoff \(47\) \suppref{S26, S28, S29, S30, S32, S40, S41, S42, S43, S44, S45, S46, S47, S63, S64, S65, S66, S79, S80, S81, S82, S87, S88, S89}.
The supporting calculations are collected in
\suppref{S1}. The subsequent exclusions by family,
including the two marked windows for \(11000000\), reduce this
support to \((01000000,17)\) \suppref{S8}.

\end{proof}

\begin{lemma}[The least defect and the moment head]
\label{lem:least-defect-moment-head}
Let $D\subseteq A\subseteq N$ be nonnegatively graded algebras with
$D_0=A_0=N_0=\C$. Suppose $A_j=N_j$ for $j<d$, and suppose
$A$ is generated as a graded $D$-module by homogeneous elements
of degrees strictly less than $d$. Then
\[
 A_d=(D_+A)_d=(D_+N)_d,\qquad
 (N/A)_d=(N/D_+N)_d.
\]
\end{lemma}
\begin{proof}
Every coefficient of a module generator contributing to $A_d$ has
positive degree, so $A_d=(D_+A)_d$. In a product of total degree
$d$ with a positive-degree factor in $D$, the other factor has
degree less than $d$, where $A$ and $N$ agree. Thus
$(D_+A)_d=(D_+N)_d$. Taking the quotient of $N_d$ gives the last
identity.
\end{proof}

\begin{theorem}[Generation of the EIX normalization]
\label{thm:eix-allgrade-r6}
In the signed EIX model in characteristic zero, let $\mathcal{D}$ be the
coordinate ring of the original first moment image, let
$\mathcal{N}=\operatorname{Nor}(\mathcal{D},\operatorname{Frac}\mathcal{D})$, and let $P_5$ be
the genuine adjoint quintic covariant. Then
\[
                    \mathcal{N}=\mathcal{D}[P_5]
\]
in every ordinary moment degree. \end{theorem}
\begin{proof}
Put $D'=\mathcal{D}[P_5]$ and let $C$ be its image in $F=\mathcal{N}/S_+\mathcal{N}$. The
intrinsic Dynkin--Springer comparison identifies $F$ with
the coordinate ring of the normalized Richardson orbit closure
over the original moment map. The sign and value of $P_5$ agree on
the dense Richardson orbit, fixing its specialization on $F$
\suppref{S7}.

Set $V=V_{\omega_2}$. The R5 comparison identifies the multiplicity
space of $V$ in $F_{17}$ with
\[
 E=((V^*)^{P\cap G_e})_{h=34}.
\]
The Richardson centralizer $G_e$ is connected and lies in the
marked Dynkin parabolic. The coinvariant calculation gives $60$
torus-neutral directions and relations of rank $56$, so $\dim E=4$.
The separate R5 ideal-order identities identify the Lie covariants
of bidegrees $(17,0)$ and $(12,1)$ with elements of the ordinary-moment
and quintic-linear images, respectively. In the common rational
target coordinates, the moment minor is $-3696$ and the determinant
of the four quintic columns is $-131670$. The harmonic upper bound
for the moment image is $3$. The two images and their sum thus
have ranks $(3,4,4)$, with the quintic columns forming a basis
of the rational target. This gives $(F/C)_{17}[V]=0$, where
$[V]$ denotes the $V$-isotypic component. The R3/R5
identification transfers this vanishing to the physical primitive
head $(01000000,17)$
\suppref{S8, S5, S6, S4}.

Suppose $d$ is the smallest degree with $\mathcal{N}_d\ne D'_d$.
The low-degree comparison in Proposition~\ref{prop:r122-eix-finite}
gives $\mathcal{N}_j=D'_j$ for $0\le j\le16$, hence $d\ge17$.
By Lemma~\ref{lem:r131-eix-f10-sym2}, $D'=\mathcal{D}+\mathcal{D}W_5$, with
$W_5$ in degree five. Since $d\ge17$, all these $\mathcal{D}$-module
generators have degrees strictly less than $d$.
Lemma~\ref{lem:least-defect-moment-head} therefore gives
\[
 D'_d=(\mathcal{D}_+D')_d=(\mathcal{D}_+\mathcal{N})_d,\qquad
 (\mathcal{N}/D')_d=(\mathcal{N}/\mathcal{D}_+\mathcal{N})_d.
\]
The linear Koszul comparison for the marked Springer resolution
gives the geometric support bound of
Proposition~\ref{prop:r122-eix-finite}. The subsequent family
exclusions and the marked-window calculation in R3 leave
$(01000000,17)$ as the only possible first-defect key
\suppref{S8}. Its vanishing rules out the least defect. Hence no degree $d$ with
$\mathcal{N}_d\ne D'_d$ exists, proving $\mathcal{N}=D'=\mathcal{D}[P_5]$ in every degree.

The proof uses the normalizing field and the fixed sign of the
quintic in the original moment model \suppref{S3}.
\end{proof}

\begin{samepage}
More explicitly, let \(T=(\tau_1,\ldots,\tau_{248})\) denote formal coordinates
in the basis used for the adjoint-valued covariant \(P_5\), with
\(\deg\tau_a=5\). Together with Theorem~\ref{thm:r120-eix-vertical}, the
generation theorem gives the graded surjection
\[
 \mathcal{D}[T]\twoheadrightarrow \mathcal{K}^\bullet(EIX)_{\mathbb C},
 \qquad T\longmapsto P_5.
\]
This means \(\tau_a\mapsto(P_5)_a\). The notation \(\mathcal{D}[P_5]\)
denotes the image, not a polynomial ring over \(\mathcal{D}\).
Indeed, each \((P_5)_a\) lies in \(\operatorname{Frac}\mathcal{D}\), so writing
it as \(f_a/g_a\), with \(f_a,g_a\in\mathcal{D}\) and \(g_a\ne0\), gives a
relation \(g_a\tau_a-f_a\) in the kernel. The generation statement does not
determine the ideal of relations.
\end{samepage}

The finite certificates and the partial-parabolic, relative-duality
and marked-defect comparisons are documented in the EIX research
supplement \suppref{S1}. The optional dual Springer identity and the earlier stabilizer
multiplicity and relative Lie algebra cohomology comparisons are
documented in \suppref{S2}.

\section{Summary of the classification}\label{sec:generator-summary}
For each pair, \(\mathcal{D}\) denotes its original moment algebra. The entries give
generators of its normalization, with the model and hypotheses in the
last column.
\begin{center}\small
\begin{tabularx}{\linewidth}{@{}l l X@{}}\toprule
Family & Algebra or generators & Scope \\\midrule
Type II & $\mathcal{D}$ & Compact connected semisimple groups, all central forms and positive bi-invariant metrics; Theorem~\ref{thm:r64-typeii}.\\
AI, CI & $\mathcal{D}$ & Full moment image.\\
AIII, AII, BDI, DIII & $\mathcal{D}$ & Reduced normal images, using the signed model for DIII. Theorem~\ref{thm:mr147-classical-core}.\\
CII & $\mathcal{D}[\Phi_{\alpha}]$ & Signed-frame normalization. For $d\le1$ the ring is $\mathcal{D}$. For $d\ge2$ adjoin the degree-$2r$ oriented minors.\\
EI, EV, EVIII, FI, GI & $\mathcal{D}$ & Full moment image.\\
EII, EVI & $\mathcal{D}$ & Standard compact pairs of Theorem~\ref{thm:mr159-eii-evi-direct}.\\
EIII & $\mathcal{D}[H_3]$ & Intrinsic signed model.\\
EIV & $\mathcal{D}[J]$ & Intrinsic Jordan model.\\
EVII & $\mathcal{D}[I_3]$ & Intrinsic cubic model.\\
FII & $\mathcal{D}[\kappa_{26}]$ & Intrinsic Cayley-plane model.\\
EIX & $\mathcal{D}[P_5]$ & Adjoint quintic in the signed EIX model, Theorem~\ref{thm:eix-allgrade-r6}.\\\bottomrule
\end{tabularx}
\end{center}

Section~\ref{sec:topslot} treats top-slot spanning, including the Weyl criterion
for group type and the first defects in the relevant compact models.

\paragraph{Evaluation formulas for the primitive adjoint generators.}
For the three adjoint extensions in the table, identify the cotangent
bundle with the tangent bundle using the indicated symmetric metric,
and write $\mu([g,x])=\Ad_g x$ in its invariant pairing $Q$.
In the Hermitian cases choose the central element $z$ with
$J=\operatorname{ad}z|_{\m_{\R}}$ and $J^2=-1$, and put
\[
 F(x)=[Jx,[x,Jx]],\qquad \Phi([g,x])=\Ad_g F(x),
 \qquad B_z=Q(\mu_{\mathfrak k},[\mu_{\mathfrak m},[\mu_{\mathfrak m},z]])
\]
The following table separates fields representing primitive classes
from the span of translates of point top slots. The constants and
pairings are those of the corresponding family, not a common
normalization of the three Lie algebras.
\begin{center}\small
\begin{tabularx}{\linewidth}{@{}l X X@{}}\toprule
Family & Adjoint-valued field & Primitive degree and top-slot span \\\midrule
EIII & $H_3=\alpha\Phi+\beta Q(\mu,\mu)\mu$, $\alpha\ne0$;
 signed section value $2uv^2H+2u^2vK$ as in Theorem~\ref{thm:r115-eiii} and \suppref{S37}.
 & $3$; $Q(z,\Phi)+B_z$ is a top-slot lift; $W^p=\K^p_{\R}$ in all degrees.\\
EVII & $I_3=4\Phi$ for $Q=-B$; the transported gradient of $Q([x,Jx],[x,Jx])$ \suppref{S38}.
 & $3$; $Q(z,I_3)+4B_z$ is a top-slot lift; $W^p=\K^p_{\R}$ in all degrees.\\
EIX & $\Ad_g\operatorname{grad}_Q f_6(x)$, a representative of the primitive class of $P_5$ for a genuine nonradial isotropy sextic $f_6$.
 & $5$; $W^j=\K^j_{\R}$ for $j<5$, $W^5=\mathcal D^5_{\R}$ and the first quotient is the real adjoint of dimension $248$.\\\bottomrule
\end{tabularx}
\end{center}

% Separate R1 draft. Insert just after the generator formulas' tabularx/center
% (sec:generator-summary), before 'The EIII lift is written ...'.
\begin{remark}[Harmonic representatives]
Use $Q$-orthonormal coordinates on the maximal flat, with
$q=\sum_i x_i^2$ and $P_4=\sum_i x_i^4$. The following polynomials extend
by polar restriction to harmonic isotropy invariants on $\m_{\R}$:
\[
 \begin{array}{ll}
 \mathrm{EIII} & P_4-\dfrac{12}{17}q^2,\\[2pt]
 \mathrm{EVII} & P_4-\dfrac{9}{14}q^2,\\[2pt]
 \mathrm{EIX} & S_6-\dfrac{57}{29}q^3,
 \qquad S_6(x)=\displaystyle\sum_{\alpha\in R_{\rm short}}(\alpha\cdot x)^6
 \end{array}
\]
Here $R_{\rm short}$ is the set of all $24$ unit short roots of $F_4$.
On invariant polynomials the radial part of the tangent-space Laplacian is
\(L=\Delta_{\af}+\sum_{\alpha>0}m_\alpha\,
\partial_{\alpha^\sharp}/\alpha(x)\)
(\href{https://www.ms.u-tokyo.ac.jp/~toshi/texpdf/tk2009k-bko.pdf}{Ben Sa\"id, Kobayashi and \O rsted, Remark~2.2 and (2.10)}).
The restricted root multiplicities
(\href{https://arxiv.org/pdf/2009.13976\#page=17}{Gupta and Hare, \S5})
give $(LP_4,Lq^2)=(96q,136q)$ for EIII and $(144q,224q)$ for EVII,
and $(LS_6,Lq^3)=(1368q^2,696q^2)$ for EIX.

On a Riemannian symmetric space every tensor invariant under the
transvection group is parallel; in particular this applies to the
scalar symmetric tensor obtained by polarizing $f$.
For any of these extensions $f$, invariance gives
$[x,\operatorname{grad}_Q f(x)]=0$. Hence
$\Ad_g\operatorname{grad}_Q f(x)$ is constant along $[g\exp(tx),x]$.
The radial correction to the field is a multiple of $q\mu$ in the
cubic cases and of $q^2\mu$ in the quintic case. On the Hermitian
root frames the gradient of $P_4$ is a nonzero multiple of the cubic
in Proposition~\ref{prop:top-hermitian-cubic}. In EIX, $S_6$ takes the
values $9/4$ and $3/2$ at the unit vectors $e_1$ and
$(e_1+e_2)/\sqrt{2}$, so it has a nonzero component along the primitive
sextic $U_6$. The transported gradients therefore represent the three
primitive generator classes in the table up to nonzero scale, modulo
ordinary moment polynomials.
\end{remark}

\begin{corollary}[Noncompact Cartan duals]\label{cor:noncompact-dual-generators}
Let $M_{\mathrm n}$ be the simply connected Riemannian Cartan dual of
one of the compact models in the classification. Give it the dual
symmetric metric. Its complexified Killing algebra is the normalization
of its Noether algebra in the latter's own fraction field. The generator
degrees and multiplicities are the same as for the compact dual.

For the three exceptional adjoint extensions, write
$\mathfrak g_{\mathrm n}=\mathfrak k\oplus\mathfrak m_{\mathrm n}$,
let $Q_{\mathrm n}$ be the dual metric on $\mathfrak m_{\mathrm n}$,
and identify $T^*M_{\mathrm n}$ with $TM_{\mathrm n}$ by this metric.
In orthonormal coordinates on a real maximal flat of
$\mathfrak m_{\mathrm n}$ put $q=\sum_j x_j^2$ and $P_4=\sum_j x_j^4$.
Use the same short-root normalization in $S_6$ as above. The
polynomials in the following table denote their isotropy-invariant
extensions from the maximal flat:
\[
\begin{array}{cclc}
 &\text{noncompact Lie algebra}& f_{\mathrm n}&\text{degree of the field}\\
\mathrm{EIII}&\mathfrak e_{6(-14)}&P_4-\dfrac{12}{17}q^2&3\\[3pt]
\mathrm{EVII}&\mathfrak e_{7(-25)}&P_4-\dfrac{9}{14}q^2&3\\[3pt]
\mathrm{EIX}&\mathfrak e_{8(-24)}&S_6-\dfrac{57}{29}q^3&5
\end{array}
\]
In each case the components of the real field
\[
 \Psi_{\mathrm n}([g,x])
   =\Ad_g\operatorname{grad}_{Q_{\mathrm n}} f_{\mathrm n}(x)
\]
together with the linear Noether integrals generate the Killing
algebra. Here the components span one real adjoint module modulo the
positive-degree Noether ideal.
\end{corollary}
\begin{proof}
The graded algebra isomorphism of \cite[Theorem~2 and \S4.1]{MN2026Top}
identifies the degree-one generators and hence the Noether subalgebras.
It therefore transfers normalization in the same fraction field and
identifies the quotients by the positive-degree Noether ideals.

In the common complexified Lie algebra write
$I:\mathfrak m_{\mathrm c}\to\mathfrak m_{\mathrm n}$, $I(x)=ix$.
This is an isometry for the dual metrics and intertwines the isotropy
actions. In particular $f_{\mathrm n}=f_{\mathrm c}\circ I^{-1}$ for
the three harmonic representatives above, and
$\operatorname{grad}_{Q_{\mathrm n}} f_{\mathrm n}(Ix)
=I\operatorname{grad}_{Q_{\mathrm c}} f_{\mathrm c}(x)$.
Each transported gradient is a Killing covariant: isotropy invariance
and the invariant pairing give
$[x,\operatorname{grad}_{Q_{\mathrm n}} f_{\mathrm n}(x)]=0$,
so the field is constant along the geodesic flow
$[g,x]\mapsto[g\exp(tx),x]$.

To identify these particular fields under duality, use the cotangent
substitution $(X,P)\mapsto(iX,P/i)$ in normal coordinates, with the
basepoint tangent spaces identified by $I$. It is symplectic and
intertwines the common complexified infinitesimal isometry actions by
the linear Noether Hamiltonians. At the basepoint, homogeneity and the
gradient identity identify the two adjoint-valued evaluation maps up
to a nonzero common scalar in each row. Equivariance identifies them
up to the same scalar at every point: on the noncompact side transport
the basepoint equality by the connected transvection group. Thus the
displayed fields are the duals of the compact generators up to
nonzero scale. The displayed formulas have real coefficients on the
given real form; complex generation implies real generation by taking
real parts. No descent to arbitrary quotients is asserted.
\end{proof}

\paragraph{Products of compact and noncompact factors.}
Let $M=\mathbb R^a\times M_1\times\cdots\times M_s$ be the de Rham
decomposition of a connected simply connected globally Riemannian
symmetric space. The $M_j$ may be of compact or noncompact type, with
both types allowed in the same product. The tensor-product theorem of
Matveev and Nikolayevsky \cite[Theorem~1]{MN2026Top} gives
\[
 \K^\bullet(M)=\K^\bullet(\mathbb R^a)\otimes_{\R}
       \bigotimes_{j=1}^s\K^\bullet(M_j)
\]
The maps from the factor algebras are the pullbacks along the cotangent
projections. Thus one may take the union of generating sets of the
factors, including the noncompact generators given in
Corollary~\ref{cor:noncompact-dual-generators} when such factors occur.
Products involving several factors require no additional algebra
generators.

The EIII lift is written in the $\Phi$ convention: to express its
multiple in the signed $H_3$ convention, subtract the radial Noether
term $\beta Q(\mu,\mu)Q(z,\mu)$ from $Q(z,H_3)$ and add $\alpha B_z$.
For EIX write $q_2(x)=Q(x,x)$ and $f_6=aU_6+bq_2^3$ with $a\ne0$,
where $U_6$ is the signed primitive sextic \suppref{S18}. The radial term
contributes $6bq_2^2\mu$ after transport. Thus the displayed field
represents the primitive class of $P_5$. The generator and top-slot
claims are precisely those of Theorems~\ref{thm:r115-eiii},
\ref{thm:r122-evii}, \ref{thm:eix-allgrade-r6},
Corollary~\ref{cor:r138-hermitian-top} and
Theorem~\ref{thm:eix-topslot-first-defect}, with their stated hypotheses.
For comparison, the quadratic top-slot theorem of
\cite{MN2026Top} and the projective-space generation results of
\cite{DN2026Projective} concern the quadratic and rank-one controls,
not a deduction of these three exceptional primitive fields.

\subsection*{Direct EII/EVI descent in the standard compact models}
\begin{theorem}[EII and EVI]\label{thm:mr159-eii-evi-direct}
On the standard compact pairs $E_6/(SU(6)\cdot SU(2))$ and
$E_7/(\Spin(12)\cdot SU(2))$, with full actual isotropy and the
simultaneous ineffective central quotient, equipped with the
irreducible symmetric metric up to positive scale, one has
$\K^p_{\R}=\mathcal{D}^p_{\R}=W^p$ for every $p\geq0$ (constants in degree
zero). In particular neither pair has a first top-slot defect.
Here $W^p$ is the span of translates of tensors whose spatial jet
of order $p-1$ vanishes at a basepoint, as in Section~\ref{sec:topslot}.
\end{theorem}
\begin{proof}
The moment image is a normal 76-dimensional complete intersection
for EII. For EVI it is the normal 124-dimensional image, not the
larger 130-dimensional variety. In EII the flat of four strongly
orthogonal odd roots contains an ordinary regular element. Thus
$\dim\overline{G\mathfrak a}=72+4=76$ and its closure equals
$V(P_5,P_9)$: Kostant freeness makes this a flat complete
intersection over the four remaining scalar invariants. Each
closed adjoint-quotient fibre is a normal integral complete
intersection of dimension 72. Its rank-deficient locus has
dimension at most 70, so the rank-deficient locus in the total
76-dimensional space has dimension at most 74. The complete
intersection is $S_2$ and the smooth locus proves $R_1$; normality
and the positive grading imply irreducibility since all components
would meet the origin. This removes the extra N-regularity
premise of the earlier EII route. The EVI proof instead uses the
actual $3A_1$ Levi with zero nodes $\{2,5,7\}$, the corresponding
normal $E_6$ Richardson closure and Broer's same-variety
criterion. The restriction of ambient adjoint traces of degrees
$2,6,8,12$ generates the scalar invariants: their nonzero Jacobian
in the actual four-flat implies independence, and induction in
the distinct basic degrees gives generation. The root and scalar
calculations for these two moment images are detailed in \suppref{S75};
the same-pair identification is recorded in \suppref{S86}.

For these two pairs there is also a direct compact Killing-to-moment descent.
Let $\mathfrak a$ be the rational rotated Cartan subspace and
$P$ the parabolic of an integral cocharacter generic in
$\mathfrak a$, with Levi $L_0$ and nilradical $\mathfrak n$.
The unmarked incidence $G\times_P(\mathfrak a+\mathfrak n)$
is closed in the trivial bundle over $G/P$, hence its moment
projection is proper. Conjugation in increasing positive
cocharacter weight eliminates all nonzero $\operatorname{ad}s$
components in $s+\mathfrak n$. For $\mathfrak a$-regular (restricted-regular) $s$, this leaves $s$;
for a parameter in the open part of a flat $T$ it leaves
$s+\mathfrak n_s$, with $\mathfrak n_s=\mathfrak n\cap\mathfrak z_{\g}(s)$.
Thus the proper image is exactly $\overline{G\mathfrak a}$, and
the part over $T$ has dimension at most
\[
 \dim G-\dim L_0+\dim T,
\]
since the closed residual parabolic image has dimension at most
$\dim L_s-\dim L_0$, where $L_s=Z_G(s)$. Flats of codimension at
least two contribute no missing divisor. At every generic mirror
one needs an actual odd nilpotent in the residual parabolic image
of full orbit dimension. The literal mirror enumeration has 24
mirrors in each case: 12 long and 12 short. For EII the residual
nonzero factors have types $A_1$ and $A_1+A_1$, with odd nilpotent
orbit dimensions 2 and 4. For EVI the full residual systems are
$A_1^4$ and $A_3+A_1$, with orbit dimensions 2 and 8. These
witnesses exhaust the respective dense residual orbits. The
family-specific binding further checks the actual Weyl lifts
and full torus fixed subgroup in EII, and actual root witnesses
in EVI (orthogonal root supports after the indicated reflection
in the short case). Hence, under these verified source
identifications, the complement of the reached locus has
codimension at least two.

A Killing tensor gives a regular homogeneous polynomial on the
complex associated cotangent bundle by finite-dimensional
algebraization of its compact transvection module. On a maximal
compact flat, geodesic conservation implies invariance under
right translation by the compact flat torus: the one-parameter
flow of a rationally independent vector is dense in that torus,
and continuity gives the identity for all flat vectors. Zariski
density extends the identity to the complex flat torus.
There are no additional geometric generic Weyl sheets: outside
the finitely many proper intersections with other ambient Weyl
translates of $\mathfrak a$, a conjugate parameter in the flat
must come from its ambient Weyl normalizer. Its action preserves
the projected $F_4$ root system and lengths, hence belongs to
the actual restricted Weyl group. The fibre over a generic $s$
is therefore $L_0/(L_0\cap H)$, where $H$ is the full complex
isotropy. The connected central flat torus together with
$(L_0\cap H)^0$ generates $L_0$ by the Lie algebra identity.
The scheme fibre is smooth because the differential on
$\mathfrak m\oplus\mathfrak m$ is $(\xi,\eta)\mapsto[\xi,s]+\eta$,
with kernel the four-flat; its reduced dimension is four.
In EII, the computed fixed torus has component group
$(\mathbb Z/2)^2$ on the simply connected cover, but the quotient
fibre is the flat torus modulo its full two-torsion and is
geometrically integral. One must not replace the full fixed
subgroup by its identity component.

The polynomial is constant on the entire geometric generic fibre.
It lies in the original moment fraction field: otherwise $1$ and
the polynomial would be linearly independent over that field and
remain independent after scalar extension to its algebraic
closure. Normality and generic reachability of every prime
divisor then remove its poles. Indeed a negative valuation would
give an identity $\pi^j f=u$ at a DVR with $j>0$ and $u$ a unit;
pullback at a reached point of the divisor contradicts this
identity. Intersecting the height-one local rings gives the
moment coordinate ring. Dilation and real descent give equality
in each real degree, and equal isotropy rank gives top-slot
spanning by pure powers of Killing fields vanishing somewhere.
This direct argument requires the actual normality and mirror
parents, not a general assertion of scalar flatness or a
normalization theorem for a different image.
For EII and EVI the image dimensions are $76$ and $124$, respectively, and the exceptional complements have dimension at most $74$ and $122$. The proper incidence and the $48$ mirror witnesses used in the two cases are detailed in the electronic proof supplement \suppref{S83, S84, S85, S86, S76, S77, S78}.
\end{proof}

\clearpage
\section{Spanning by top-slot Killing tensors}\label{sec:topslot}
The generator problem has a local counterpart. A degree-$p$ Killing tensor is called \emph{top-slot at $o$} if its spatial jet of order $p-1$ at $o$ vanishes. Write
\[
 L_o^p=\ker(j_o^{p-1}|_{\K^p}),\qquad
 W^p=\operatorname{span}_{g\in U}gL_o^p.
\]
Matveev and Nikolayevsky \cite[Theorem 3(a) and Remark 1]{MN2026Top} prove $W^2=\K^2$ for compact irreducible symmetric spaces and ask whether the corresponding equality persists in higher degree. The normalization theorem gives a way to address this question through the real moment image. Unlike the space $L_o^\bullet$, the sum of its translates has no immediate reason to be closed under multiplication.

\begin{proposition}[Moment-cone and parity criteria]\label{prop:top-cone}
Let $M=U/K$ be a compact normal symmetric space as in Theorem~\ref{thm:main}, and identify the real moment image with $C_m=\Ad(U)\m_{\R}$. Set $C_k=\Ad(U)\mathfrak k_{\R}$.
\begin{enumerate}
\item If $C_m\subseteq C_k$, then $\mathcal{D}_{\R}^p\subseteq W^p$ for every $p$. In particular, if $\K^\bullet=\mathcal{D}_{\R}$, the top-slot spaces span in every degree. Equal rank of $U$ and $K$ suffices for the cone inclusion.
\item A nonzero $U$-invariant Killing tensor of odd degree obstructs $W^p=\K^p$ in that degree. In particular an odd-degree nonzero isotropy-invariant homogeneous polynomial on $\m_{\R}$ gives such an obstruction.
\end{enumerate}
\end{proposition}
\begin{proof}
Equip $\Sym^p\uf$ with the positive inner product induced by the ambient invariant form. The kernel of the moment-polynomial map $\mu_p:\Sym^p\uf\to \mathcal{D}_{\R}^p$ is the orthogonal complement of $\operatorname{span}\{x^p:x\in C_m\}$, by evaluation. Thus the images of those pure powers span $\mathcal{D}_{\R}^p$. If $x\in C_k$, its Killing vector field has a zero, so its $p$-th power is top-slot there. Equal rank makes $C_k=\uf$ by conjugacy of maximal tori.

For the second assertion, the geodesic symmetry $s_o$ acts trivially on $L_o^p$: its action on the first possible nonzero jet is multiplication by $(-1)^{2p}$, and the $p$-jet determines a Killing tensor. Haar averaging onto the $U$-invariants commutes with $s_o$, which normalizes the transvection action. It also has the same value on each translate of a tensor. Every $U$-invariant degree-$p$ tensor on a symmetric space is parallel and transforms under $s_o$ by $(-1)^p$ (evaluate at $o$). Consequently the averaging projection annihilates $W^p$ for odd $p$ and fixes every invariant tensor. This proves the obstruction, including for the span over all points rather than just a particular transitive group.
\end{proof}

For an irreducible compact symmetric pair with its connected isotropy
(and more generally whenever the polar restriction is the full stated
reflection quotient), Chevalley restriction identifies the invariant
polynomials with $\R[\af_{\R}]^{W_{\rm res}}$. All invariant homogeneous
degrees are even if and only if $-\mathrm{Id}\in W_{\rm res}$.
Indeed the forward implication follows by separation of finite-group
orbits: if $-\mathrm{Id}\notin W_{\rm res}$, choose a vector outside
all proper subspaces $\ker(w+\mathrm{Id})$. Its orbit and that of its
negative differ, so the odd part of a separating invariant is
nonzero. The reverse implication is immediate. Thus the parity
obstruction in Proposition~\ref{prop:top-cone} is read directly from
the restricted root system. It is a necessary criterion for full
spanning, not a sufficient one for spaces with extra generators.

\begin{figure}[htbp]
\centering
\begin{tikzpicture}[x=9mm,y=9mm,rd]
  \begin{scope}
    \node[font=\small] at (0,2.12) {\textbf{$A_2$ (EIV)}};
    \fill[rootlong!12] (0,0)--(30:1.8) arc(30:90:1.8)--cycle;
    \foreach \a in {0,60,...,300}{
       \draw[gray,dashed] (\a+30:1.75)--(\a+210:1.75);
       \draw[rootshort] (0,0)--(\a:1.42);
       \fill[rootshort] (\a:1.42) circle (1.7pt);
    }
    \foreach \a in {0,120,240}{\fill[rootmid] (\a+47:.91) circle (2pt);}
    \foreach \a in {60,180,300}{\fill[rootmid] (\a-47:.91) circle (2pt);}
    \draw[rootlong,line width=.8pt] (227:.91) circle (2.6pt);
    \node[font=\scriptsize,above right=0pt] at (47:.91) {$s$};
    \node[font=\scriptsize,below left=0pt] at (227:.91) {$-s$};
    \node[font=\scriptsize,align=center] at (0,-2.08) {$-1\notin W$; degrees $2,3$};
  \end{scope}
  \begin{scope}[xshift=53mm]
    \node[font=\small] at (0,2.12) {\textbf{$C_2$ (CI)}};
    \fill[rootlong!12] (0,0)--(0:1.8) arc(0:45:1.8)--cycle;
    \foreach \a in {0,45,90,135}{\draw[gray,dashed] (\a:1.75)--(\a+180:1.75);}
    \foreach \a in {0,90,180,270}{\draw[rootlong] (0,0)--(\a:1.42);\fill[rootlong] (\a:1.42) circle (2pt);}
    \foreach \x in {-1,1}{\foreach \y in {-1,1}{\draw[rootshort] (0,0)--(.71*\x,.71*\y);\fill[rootshort] (.71*\x,.71*\y) circle (1.7pt);}}
    \foreach \a in {0,90,180,270}{\fill[rootmid] (\a+22:.91) circle (2pt);\fill[rootmid] (\a-22:.91) circle (2pt);}
    \draw[rootlong,line width=.8pt] (202:.91) circle (2.6pt);
    \node[font=\scriptsize,above right=0pt] at (22:.91) {$s$};
    \node[font=\scriptsize,below left=0pt] at (202:.91) {$-s$};
    \node[font=\scriptsize,align=center] at (0,-2.08) {$-1\in W$; degrees $2,4$};
  \end{scope}
\end{tikzpicture}
\caption{Weyl orbits of a generic real polar vector and its negative (circled point). In type $A_2$ the orbit does not contain the negative; in type $C_2$ it does. Dashes denote mirrors. The odd invariant of $A_2$ yields a top-slot obstruction, whereas the absence of odd invariants is only a necessary condition in general.}
\label{fig:topslot-weyl}
\end{figure}
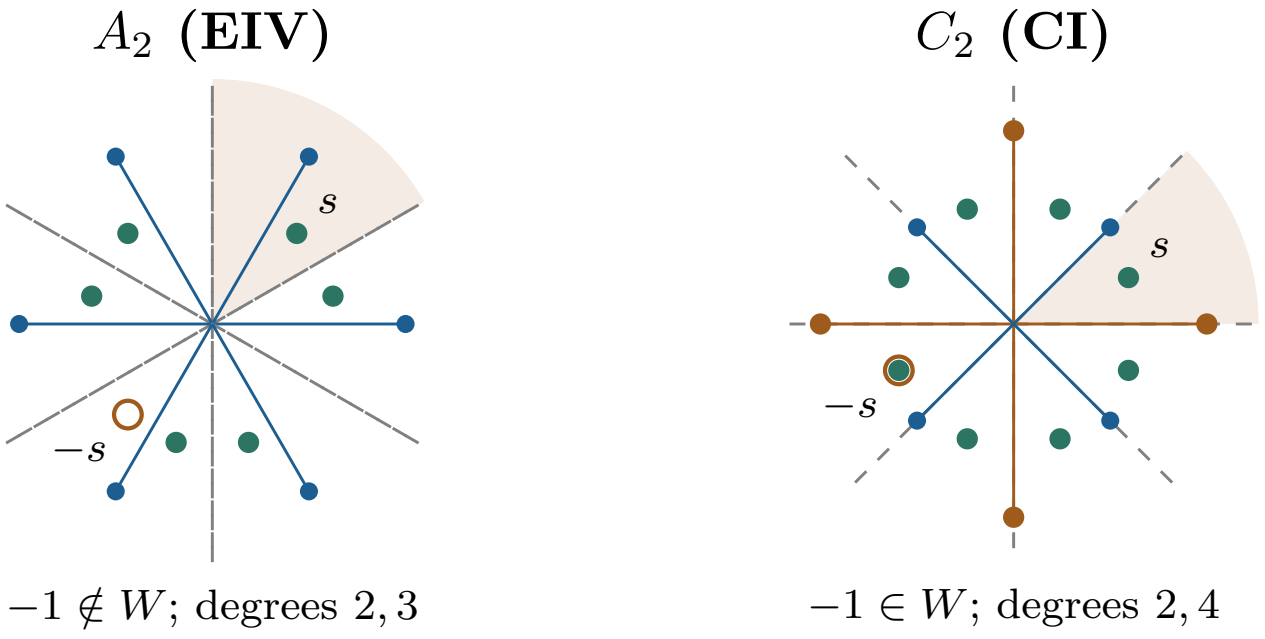

Figure~\ref{fig:topslot-weyl} exhibits the distinction geometrically.

For group type the moment presentation in Theorem~\ref{thm:r64-typeii}
turns the Weyl condition into a spanning criterion
\suppref{S11, S9}.

\begin{theorem}[Top-slot spanning for group type]\label{thm:top-typeii}
Let \(K\) be a compact connected semisimple group with a positive bi-invariant metric,
and let \(W\) be its Weyl group. Then \(W^p=\K^p(K)\) in every degree if and only if
\(-\mathrm{Id}\in W\). For simple \(K\), spanning fails in some degree precisely for
\(A_\ell\) with \(\ell\ge2\), \(D_\ell\) with \(\ell\ge5\) odd, and \(E_6\).
This holds for all finite central forms of \(K\).
\end{theorem}
\begin{proof}
Use the positive invariant pairing to identify the two copies of the Lie algebra
with their duals for the \(K\times K\) action by left and inverse right translation.
The moment and isotropy cones consist, respectively, of pairs
\((\Ad_h x,-x)\) and \((\Ad_h x,x)\). If \(-\mathrm{Id}\in W\), then \(x\) and
\(-x\) are conjugate for every \(x\). The cones coincide, so the Noether exhaustion
of Theorem~\ref{thm:r64-typeii} and Proposition~\ref{prop:top-cone} give spanning.

If \(-\mathrm{Id}\notin W\), choose a regular Cartan element \(x\) outside
\(\bigcup_{w\in W}\ker(w+\mathrm{Id})\). Each of these kernels is proper, so such
an \(x\) exists. Its Weyl orbit and that of \(-x\) are distinct. Taking the odd
part of a separating invariant and then a nonzero homogeneous component gives
an odd invariant. Chevalley restriction extends it to an adjoint invariant,
hence to a parallel Killing tensor on \(K\). The parity criterion gives a defect
in its degree. The simple types listed in the theorem are exactly those with
an odd basic invariant degree, equivalently with \(-\mathrm{Id}\notin W\).
The usual low-rank identifications are understood, in particular
\(B_1=C_1=A_1\), \(B_2=C_2\), \(D_3=A_3\), and \(D_2=A_1\times A_1\).
\end{proof}

\begin{corollary}[First top-slot defect for group type]\label{cor:top-typeii-first-defect}
In the setting of Theorem~\ref{thm:top-typeii}, let \(d_j\) be the least odd basic
invariant degree of the \(j\)th simple ideal, with \(d_j=\infty\) if there is none.
Set \(d=\min_j d_j\), with the empty minimum equal to \(\infty\). If \(d=\infty\),
spanning holds in every degree. If \(d<\infty\), then
\[
 W^p=\K^p(K)\quad(p<d),\qquad
 \K^d(K)/W^d\simeq\R^{m_d},\qquad
 m_d=\#\{j:d_j=d\},
\]
where the quotient is trivial under the connected translation action. For a simple
negative type, \(m_d=1\), and
\[
\begin{array}{c|ccc}
\text{type} & A_\ell\ (\ell\ge2) & D_\ell\ (\ell\ge5\text{ odd}) & E_6\\
\hline
d & 3 & \ell & 5 .
\end{array}
\]
\end{corollary}
\begin{proof}
We use the two-cone estimate of \suppref{S10}.
In degree \(p\), let \(I_{m,p}\) and \(I_{k,p}\) be the parts of the real
vanishing ideals \(I_m\) and \(I_k\) of the moment and isotropy cones.
Let \(T^p\) be the image in \(\mathcal{D}^p_\R\) of the span of isotropy powers.
Then \(T^p\subseteq W^p\). The positive induced inner product on
\(\operatorname{Sym}^p(\mathfrak k\oplus\mathfrak k)\) identifies
\((\mathcal{D}^p_\R/T^p)^*\) with \(I_{m,p}^{\perp}\cap I_{k,p}\), since the
pullback on homogeneous moment polynomials has kernel \(I_{m,p}\) and the span of isotropy powers
has orthogonal complement \(I_{k,p}\). Projection to
\(I_{k,p}/(I_{k,p}\cap I_{m,p})\) is injective on that intersection.
By Theorem~\ref{thm:r64-typeii}, \(\mathcal{D}^p_\R=\K^p(K)\), giving an injection
\[
 (\K^p(K)/W^p)^*\lhook\joinrel\longrightarrow
 \bigl((I_k+I_m)/I_m\bigr)_p.
\]

Write \(q_i\) for the real basic invariants and \(e_i=\deg q_i\). In coordinates
\((L,R)\) on the actual moment target, the group-type presentation gives
\(I_k=(q_i(L)-q_i(R))_i\) and \(I_m=(q_i(L)-(-1)^{e_i}q_i(R))_i\).
Thus \((I_k+I_m)/I_m\) is generated by the classes of \(q_i(R)\) for odd
\(e_i\). Its graded part below the least odd degree \(d\) is zero.
In degree \(d\) those classes are independent by restriction to
\((x,-x)\) and algebraic independence of the basic invariants. There are
\(m_d\) of them, since the invariant algebra of the direct sum is the tensor
product of the invariant algebras of the simple ideals. The corresponding
parallel odd tensors give \(m_d\) independent classes in \(\K^d(K)/W^d\):
averaging fixes these tensors and annihilates \(W^d\) by the parity argument in
Proposition~\ref{prop:top-cone}. This attains the upper bound and proves
triviality of the quotient representation.

These arguments apply to arbitrary positive scalings on the simple ideals.
For a finite central quotient of a simply connected semisimple group, deck
transformations fix the left- and right-invariant fields. Theorem~\ref{thm:r64-typeii}
therefore gives descent of all Killing tensors on the cover. The covering
is a local isometry and identifies the spatial jet conditions, hence both
the point top slots and their spans. In particular this argument applies
to a central subgroup coupling different simple factors.
\end{proof}

For $AI$ and $AII$ in rank at least two, the odd cubic $\operatorname{tr}((-ix)^3)$ is nonzero on the compact tangent space: the diagonal entries $1,1,-2$ suffice, each repeated twice in $AII$. These families are therefore negative already in degree three, whereas their rank-one spheres are positive. The same parity obstruction comes from a basic odd invariant of degree five in $EI$ and degree three in $EIV$; their restricted Weyl types are $E_6$ and $A_2$ respectively. This distinction is independent of whether the moment image is normal.

In $BDI$, write $p\le q$ for the two orthogonal block sizes. A tangent moment has at most $p$ nonzero rotation planes; the isotropy permits $\lfloor p/2\rfloor+\lfloor q/2\rfloor$ such planes. Except when $p=q$ is odd this is sufficient to conjugate every tangent moment into the isotropy algebra (the equal-rank case is automatic; in the unbalanced odd case a zero axis corrects orientation). Subject to the Noether exhaustion of Proposition~\ref{prop:r117-bdi}, this gives all-degree spanning. If $p=q$ is odd, the Pfaffian of a tangent block matrix restricts to a nonzero multiple of the determinant of its square off-diagonal block. It is an odd invariant of degree $p$, proving the opposite conclusion for the nonflat spaces.

For the remaining equal-rank Noether cases, Proposition~\ref{prop:top-cone} applies: $CI$, $EV$, $EVIII$, $FI$, $GI$, and the standard $AIII$ and signed $DIII$ models of Theorem~\ref{thm:mr147-classical-core}. For the standard compact $EII$ and $EVI$ pairs use Theorem~\ref{thm:mr159-eii-evi-direct}. The spaces with additional generators require a different argument: top-slot lifts must be multiplied at the same basepoint.

\begin{lemma}[Diagonal incidence]\label{lem:top-diagonal}
Let $V$ be a finite-dimensional complex $U$-module and $\psi:V\to\K^a_{\C}$ an equivariant map. Suppose $V_0\subset V$ is $K$-stable, $\psi(V_0)\subset L_o^a\otimes\C$, and for a dense subset of the real moment cone one has
\[
 \sum_{g:\,x\in\Ad_g\mathfrak k_{\R}}gV_0=V.
\]
Then $\mathcal{D}^s\psi(V)\subset W^{a+s}\otimes\C$ for every $s\ge0$. At equal rank it is sufficient that the translates of $V_0$ under the normalizer of a common maximal torus span $V$.
\end{lemma}
\begin{proof}
Consider the diagonal translates of $V_0\otimes\mu_s(\Sym^s\mathfrak k_\C)$ inside $V\otimes \mathcal{D}^s$. For a linear functional $F$ annihilating them, $v\mapsto F(v\otimes\mu_s(x^s))$ vanishes on every $gV_0$ with $x\in\Ad_g\mathfrak k_{\R}$, hence on $V$ for generic $x$. By continuity and the evaluation argument of Proposition~\ref{prop:top-cone}, $F=0$. The multiplication map sends each of these diagonal translates into the top-slot span, by vanishing of the two jets at the same point. For the last assertion conjugate $x$ into the common torus: every normalizer translate is admissible. No assertion about products of top-slot tensors at different points is used.
\end{proof}

For proper moment images it is often unnecessary to span the whole
coefficient module at each momentum. The following form of the incidence
argument also allows a polynomial correction to a top-slot lift.
\begin{lemma}[Evaluation and mixed lifts]\label{lem:top-mixed-evaluation}
Let $V$ be a finite-dimensional real orthogonal $U$-module and let
$\psi:V\to\K^a$ be equivariant. Suppose $\mathcal{D}_{\R}^p\subset W^p$ for all $p$.
Let $V_0\subset V$ be a subspace such that
$\psi(V_0)\subset L_o^a+\mathcal{D}_{\R}^a$. For a real cotangent point $\zeta$,
write $e(\zeta)\in V$ for the Riesz vector of evaluation of $\psi$,
and put $x=\mu(\zeta)$. If on a dense set of cotangent points
\[
 e(\zeta)\in\sum_{g:\,x\in\Ad_g\mathfrak k_{\R}}gV_0,
\]
then $\mathcal{D}_{\R}^s\psi(V)\subset W^{a+s}$ for all $s\geq0$.
\end{lemma}
\begin{proof}
Let $T_s:V\otimes\Sym^s\uf\to\K^{a+s}$ be multiplication by the
moment polynomials, and let $J_s$ be the span of the simultaneous
translates of $V_0\otimes\Sym^s\mathfrak k_{\R}$. Multiplying a
corrected top-slot lift by an isotropy moment polynomial gives a
top-slot tensor at the same point. Its correction belongs to
$\mathcal{D}_{\R}^{a+s}\subset W^{a+s}$, so $T_s(J_s)\subset W^{a+s}$.
The evaluation vectors $e(\zeta)\otimes x^s$ on a dense set span
$(\ker T_s)^\perp$. By hypothesis they belong to $J_s$, whence
$T_s(J_s)=\im T_s$.
\end{proof}

This formulation is particularly useful when the missing generators
are adjoint-valued cubics. In the Hermitian case the isotropy center
provides a distinguished coefficient whose lower jets can be cancelled
by a moment polynomial.
\begin{proposition}[Hermitian adjoint cubic extension]\label{prop:top-hermitian-cubic}
Let $U/K$ be a compact irreducible Hermitian symmetric space with
simple $\uf$, rank at least two, and signed-permutation restricted
Weyl group, and suppose its Cartan subspace admits a strongly
orthogonal noncompact root frame of equal root lengths. Assume that
its complex Killing algebra is generated as
a $\mathcal{D}$-module by $1$ and a genuine adjoint-valued cubic Killing
covariant with nonzero primitive adjoint class. Then $W^p=\K^p$
for every $p$.
\end{proposition}
\begin{proof}
Normalize $z\in\mathfrak z(\mathfrak k_{\R})$ so that
$J=\operatorname{ad}z|_{\m_{\R}}$ satisfies $J^2=-1$. Set
\[
 A(x)=(\operatorname{ad}x)^3z,\qquad
 F(x)=-[z,A(x)],\qquad \Phi([g,x])=\Ad_g F(x).
\]
In fact the Killing identity is intrinsic. Put $C(x)=[x,Jx]$.
Then $A=-[x,C]$ and $F=[Jx,C]=J[x,C]$, since $J$ vanishes on
$\mathfrak k_{\R}$. By Jacobi,
$[x,F]=[Jx,[x,C]]$. Applying the derivation $J$ to the
isotropy-valued bracket $[x,[x,C]]$ yields
$0=[Jx,[x,C]]+[x,J[x,C]]=2[x,F]$.
Thus $\Phi$ is constant along the actual geodesic
$[g\exp(tx),x]$ and is Killing. Invariance of the pairing also gives
$(x,F(x))=(C(x),C(x))$.
A maximal strongly orthogonal noncompact root frame gives orthonormal
Cartan-subspace vectors $X_i$, their partners $Y_i=JX_i$, and commuting
rank-one triples. On their span $F(\sum t_iX_i)=\lambda\sum t_i^3X_i$
with a common $\lambda>0$, since the frame uses roots of equal length.
This section calculation identifies the cubic, rather than proving its
Killing property. In the
same moving trivialization any adjoint-valued cubic Killing covariant
is $\Ad_g h(x)$. The isotropy symmetry and geodesic equation give
$h(x)\in\m_{\C}$ and $[x,h(x)]=0$. Its restriction to the Cartan
subspace is a signed-permutation equivariant cubic, hence a linear
combination of $F(x)$ and $\|x\|^2x$. These maps are independent in
rank at least two. The second is a moment polynomial, so the nonzero
primitive class forces a nonzero coefficient of $F$. Consequently
$1$ and the components of $\Phi$ also generate the Killing algebra
as a $\mathcal{D}$-module.

Consider the cubic
\[
 T_z=(z,\Phi)+(\mu_{\mathfrak k},[\mu_{\mathfrak m},[\mu_{\mathfrak m},z]])
\]
where the pairing is the positive invariant form. In moving coordinates
$[\exp Y,x]$ both terms are odd in the spatial variable $Y$ and their
linear terms are respectively $-(Y,A(x))$ and $(Y,A(x))$. Hence
$T_z\in L_o^3$. The Hermitian isotropy has maximal rank, so the Noether
sector spans by Proposition~\ref{prop:top-cone}.

Apply Lemma~\ref{lem:top-mixed-evaluation} with $V=\uf$,
$\psi(v)=(v,\Phi)$ and $V_0=\R z$. At each cotangent point $\mu$ and
$\Phi$ belong to a common compact Cartan subalgebra. Transport a fixed
Cartan contained in the isotropy to that subalgebra. All its Weyl
normalizer translates are admissible for the same $\mu$; their images
of $z$ span the Cartan by irreducibility of the Weyl reflection
representation. In particular they span the actual evaluation vector
$\Phi$. The lemma gives every moment-polynomial multiple of every
component of $\Phi$ in the corresponding top-slot span, and module
exhaustion gives the assertion.
\end{proof}
\begin{corollary}[Top-slot spanning for EIII and EVII]\label{cor:r138-hermitian-top}
Under the respective generator hypotheses of Theorems~\ref{thm:r115-eiii}
and~\ref{thm:r122-evii}, $W^p=\K^p$ for every $p$ on EIII and EVII.
\end{corollary}
\begin{proof}
For EIII, the two noncompact strongly orthogonal roots in the signed
source have coroot coordinates $(1,1,1,2,1,0)$ and $(1,0,1,0,0,0)$.
They have squared length two and inner product zero for the Cartan
form; their sums and differences are not roots. In the corresponding
commuting compact triples $A_i,B_i,C_i$ with $[A_i,B_i]=2C_i$ and
$JA_i=B_i$, put $x=uA_1+vA_2$. Their common squared length for $-B$
is $c=48$. Then $F(x)=4(u^3 A_1+v^3 A_2)$ and
$(x,F)=4c(u^4+v^4)$. In particular this quartic is not a multiple of
$\|x\|^4$ (compare $(u,v)=(1,0)$ and $(1,1)$). The signed-permutation
restricted Weyl group of EIII and the nonzero adjoint head identify
$H_3=\alpha\Phi+\beta\|\mu\|^2\mu$ with $\alpha\ne0$ by the preceding
proposition. The identification does not require a historical PBW
normalization. The signed calculation is recorded in
\suppref{S37}.

For EVII, no unknown nonzero coefficient is necessary. The actual
R348 definition of $I_3$ is the $Q=-B$ gradient of
$q_4(x)=Q(C(x),C(x))$, transported by $g$. For $y\in\m_{\R}$,
\[
 \begin{split}
 dq_4(x)[y]&=2Q(C,[y,Jx]+[x,Jy])\\
 &=2Q([Jx,C],y)+2Q(-J[C,x],y)=4Q(F,y).
 \end{split}
\]
Thus $I_3=4\Phi$ in the actual metric, and the corrected top-slot
coefficient is
\[
 Q(z,I_3)+4Q(\mu_{\mathfrak k},[\mu_{\mathfrak m},[\mu_{\mathfrak m},z]]).
\]
The module exhaustion in Theorem~\ref{thm:r122-evii} and
Lemma~\ref{lem:top-mixed-evaluation} now apply directly (the
commuting actual evaluation vectors lie in one compact Cartan).
This identification holds before restriction to the section \suppref{S38}. The factor four
must not be replaced by one in the $I_3$ convention.
\end{proof}
Both applications use the stated generator theorems and multiplication of top-slot tensors based at a common point.
The common mixed-lift argument is proved in Proposition~\ref{prop:top-hermitian-cubic} using Lemma~\ref{lem:top-mixed-evaluation}.

\begin{proposition}[Quadratic generation and the actual moment field]\label{prop:r138-quadratic-top}
Suppose $C_m\subseteq C_k$, the real Killing algebra is generated in
degrees one and two by the actual linear momenta and quadratic Killing
tensors, and every quadratic Killing function is rational in the
actual moment. Then $W^p=\K^p$ for every $p$.
\end{proposition}
\begin{proof}
Let $V=\K^2$ be the real coefficient space with an invariant positive
inner product, and let $V^+$ be the fixed subspace of the origin
symmetry $s_o$. Use an inner product invariant also under $s_o$,
which normalizes the transvection action. For $T\in V^+$, its first
spatial jet vanishes by parity. Extend its value at $o$ from
$\m_{\R}$ to $\uf$ by orthogonal projection, obtaining a quadratic
moment polynomial $Q_T$. This is fixed by $s_o$, and
$T-Q_T\in L_o^2$. The choice $T\mapsto Q_T$ is linear.

Let $M_{s,r}:\Sym^s\uf\otimes\Sym^r V\to\K^{s+2r}$ be the
multiplication map using the moment on the first factor, and let
$J_{s,r}$ be the span of simultaneous translates of
$\Sym^s\mathfrak k_{\R}\otimes\Sym^r V^+$. On a dense open set
of real cotangent points, all elements of a basis of $V$ have
simultaneous rational expressions in the moment. These can be chosen
real: conjugation and averaging preserve the functions, and the
real cotangent source is Zariski dense in its complexification.
For such a point $\zeta$ put $x=\mu(\zeta)$ and choose $g$ so that
$x\in\Ad_g\mathfrak k_{\R}$. The symmetry at $go$ fixes $x$,
so the rational expressions give the same evaluation at $\zeta$
and at its image under the symmetry. The Riesz evaluation vector
$e_V(\zeta)$ therefore belongs to $gV^+$. The evaluation vector
$x^s\otimes e_V(\zeta)^r$ belongs to $J_{s,r}$. These vectors on
the dense open set span $(\ker M_{s,r})^\perp$, proving that
$M_{s,r}(J_{s,r})=\im M_{s,r}$.

Prove inclusion of these images in $W^{s+2r}$ by induction on $r$,
simultaneously for all $s$. For $r=0$ this is Proposition~\ref{prop:top-cone}.
For each product based at $o$ replace its $r$ fixed quadratic factors
by their corrected lifts $T-Q_T$. The product vanishes to spatial
order at least $s+2r$. Each term of the difference is a product
with fewer than $r$ quadratic factors and a correspondingly higher
moment-polynomial degree, so belongs to the asserted span by
induction. The same holds for all translates, and the evaluation
argument gives the whole image. Generation finishes the proof.
\end{proof}
The same-field assumption is substantive: an integral extension
such as $\C[u^2]\subset\C[u]$ alone does not make evaluation invariant
under a symmetry fixing the base field of moment coordinates.

\begin{corollary}[Top-slot spanning for FII]\label{cor:r138-fii-top}
In the signed model of Theorem~\ref{thm:fii-source}, $W^p=\K^p$ in
all degrees. Furthermore the image of the individual top slot
$L_o^2$ in $(\K^2_{\C}/\mathcal{D}_2)$ is exactly the $\Spin(9)$-module
$\C\oplus\C^9$ of dimension ten.
\end{corollary}
\begin{proof}
Equal rank gives the cone inclusion. Theorem~\ref{thm:fii-source}
is a same-field normalization and gives generation in degrees at
most two. Proposition~\ref{prop:r138-quadratic-top} proves the first
claim. For the second, in the actual minimal representation write
$S=\Delta_{16}$ and $V_{26}=\C\oplus\C^9\oplus S$.
Since $\Sym^2 V_{52}=1\oplus324\oplus1053$ contains no $V_{26}$,
the nonzero quadratic coefficient map induces an isomorphism
$V_{26}^*\simeq\K^2_{\C}/\mathcal{D}_2$. The origin symmetry acts on the
first two summands by $+1$ and on $S$ by $-1$. The positive summands
have lifts by the correction in the preceding proof.

For the converse, a lift of any nonzero odd primitive coefficient
would give lifts of the whole spin summand, by isotropy equivariance
and irreducibility. Complete reducibility and averaging allow a
$\Spin(9)$-equivariant odd quadratic moment correction for this
summand. Its coefficient source is $\mathfrak{spin}(9)\otimes S$,
since that is the odd part of the symmetric square of the adjoint.
Passing to its moment image cannot create new equivariant maps.
There is only one equivariant map $\mathfrak{spin}(9)\otimes S\to S$
up to scalar: $\operatorname{End}(S)$ is the multiplicity-free sum
of the exterior powers of the nine-dimensional module of orders
zero through four, as follows from the Clifford basis. It is the
spin action. In the notation of Theorem~\ref{thm:fii-source},
the actual first spatial derivatives of the primitive and this
possible correction are respectively, up to a common nonzero
normalization of the correction,
\[
 A_y(s)=q(s)y-\sum_j h_j(s)\Gamma_j y,
 \qquad C_y(s)=[U_y,U_s]|_S s.
\]
The displayed formula for $U_s$ gives
\[
 C_y(s)=-3q(s)y-\sum_j h_j(s)\Gamma_j y
        +3(y^ts)s+\sum_j(y^t\Gamma_js)\Gamma_js.
\]
Take a real unit $s$ with $\Gamma_0s=s$. The eight vectors
$\Gamma_js$, $1\le j\le8$, are an orthonormal basis of the
negative eigenspace of $\Gamma_0$. For $y$ in the positive
eigenspace perpendicular to $s$, one has $(A_y,C_y)=(0,-4y)$.
For $y$ in the negative eigenspace, one has $(A_y,C_y)=(2y,-y)$.
No scalar makes both derivatives agree. Both candidate odd terms
have zero origin value, so these first jets are independent of the
moving-frame choice. The odd summand is therefore excluded. This
uses the actual Clifford action, not merely the abstract branching
of $V_{26}$; the signed calculation is in
\suppref{S35}, building on the same-moment criterion of
\suppref{S36}.
\end{proof}

\begin{lemma}[Mixed-degree restriction at a fixed factor]\label{lem:r138-product-jet}
Let $M_1,M_2$ be compact symmetric spaces with their product
metric. Let $T$ be a homogeneous Killing tensor of total degree
$p$ on the product, with spatial jet of order $p-1$ zero at
$(o_1,o_2)$. If $a+b=p$ and $b>0$, then its component of fibre
bidegree $(a,b)$, evaluated at $(o_2,v_2)$ in the second factor,
vanishes identically on $T^*M_1$ for every $v_2$.
The assertion also holds for the pullback of an ambient top-slot
tensor by a totally geodesic product immersion through its basepoint.
\end{lemma}
\begin{proof}
One may use the product decomposition of the Killing algebra in
\cite[Theorem 1]{MN2026Top}, but the needed separation in fibre
degree also follows directly from the maximal-flat argument of
Lemma~\ref{lem:centralizer}. In the product of compact maximal
flats the total geodesic flow is translation with the two
independent tangent velocities. A nonconstant Fourier mode has
frequency a nonzero linear form in the combined velocities.
Since the restriction of $T$ is polynomial in those velocities,
its coefficient is zero by the same argument as in that lemma.
Thus $T$ is invariant under translation in either maximal flat
separately, at fixed velocities. Every pair of geodesics lies in
such a pair of flats; equivalently the two separate geodesic
Hamiltonians Poisson commute with $T$. Each of their brackets
has a fixed bidegree shift, so the same is true for each
bihomogeneous component separately.

Fixing $(o_2,v_2)$ therefore gives a genuine rank-$a$ Killing
tensor on the first factor, not just a coefficient of an arbitrary
total-degree tensor. Its spatial derivatives through order $p-1$
vanish at $o_1$, by the assumed jet of $T$. Since $a\le p-1$,
uniqueness from the $a$-jet gives the asserted zero (for $a=0$,
use constancy). A totally geodesic immersion preserves the
Killing equation and pulls back the spatial vanishing, which
proves the last assertion. This lemma is a statement at the
\emph{fixed second basepoint}; the mixed component need not vanish
as a tensor on the whole product.
\end{proof}
This is the geometric mechanism for excluding arbitrary lower-jet
Noether corrections in a mixed generator: a proper bidegree may
carry a non-Noether tensor of lower rank on a totally geodesic
factor, even though its origin value would have to vanish as above.

We illustrate the same evaluation argument in $CII$. Write $q\ge r$ for the quaternionic block dimensions, $d=q-r$, and $V=E\oplus F$ for the complex symplectic standard module, with $\dim E=2r$ and $\dim F=2q$. Assume the actual wedge realization and exhaustive module presentation of Propositions~\ref{prop:r121-cii-normalization} and~\ref{prop:r127a-cii-direct}. The extra degree-$2r$ functions are the coefficients of the column wedge $\Phi$, and $\K^\bullet_{\C}=\mathcal{D}+\sum_{\alpha} \mathcal{D}\Phi_{\alpha}$.
\begin{proposition}[Quaternionic stable range]\label{prop:top-cii}
Under these hypotheses the top-slot tensors span in every degree for $q\ge2r$. For $q-r\le1$ the same conclusion follows from the normal-image case. In particular these criteria cover all quaternionic projective spaces and the rank-two family, subject to the stated generator and compact-realization hypotheses.
\end{proposition}
\begin{proof}
Use the coefficient module $H=\Lambda^{4r}V$ and
$H_0=\Lambda^{4r}F$. In the local wedge description the first $2r$
columns are in $E^*$ at $o$. Projecting to $\Lambda^{4r}F^*$
therefore vanishes to spatial order $2r$.

Use the compact real form of $H$ in Proposition~\ref{prop:r127a-cii-direct}
(or complexify the orthogonal statement of Lemma~\ref{lem:top-mixed-evaluation}).
The evaluation vector $e(\zeta)$ is the Riesz vector of the actual
column volume, and $H_0$ provides the required top-slot lifts.
It remains to establish the incidence condition for this vector.

For a generic real cotangent point $\zeta$, the skew-Hermitian
quaternionic moment matrix $x=\mu(\zeta)$ has quaternionic rank $2r$ and kernel dimension $d$.
The actual column wedge realization (equivalently its minor
identity with $S_x=\Omega x$) puts $e(\zeta)$ in
$\Lambda^{4r}((\ker x)^\perp)$. Indeed the covector column space
of the symmetric matrix $S_x$ annihilates $\ker x$, and the
realized wedge is a volume on this space. When $d\ge r$, choose a
quaternionic $r$-plane $E'$ inside $\ker x$ and set $F'=(E')^\perp$.
Choose $g\in\operatorname{Sp}(r+q)$ carrying $E$ to $E'$.
Then $x\in\Ad_g\mathfrak k_{\R}$ and $e(\zeta)\in gH_0$, so the
same translate works for every $s$. Lemma~\ref{lem:top-mixed-evaluation}
now gives all $\mathcal{D}^s\Phi_{\alpha}$ in the top-slot span. Equal rank treats the
Noether sector, and the assumed module presentation exhausts the algebra.
The complex equality descends to the real spaces.
\end{proof}
The stronger full-coefficient criterion of Lemma~\ref{lem:top-diagonal}
works for $d\ge2r$, but can fail even in the new positive range:
the multidegree with $a_j=2$, $b_j=0$, $c=2r$ has plane-allocation
capacity $d-r<r$ when $r\le d<2r$. This failure does not contradict
the evaluation argument. When $2\le d<r$, the indicated $H_0$ is
zero, and this positive proof does not decide that range. The
negative theorem below uses the genuine product restriction and
orientation difference instead; the symbolic-power criterion is
retained as an independent local statement.
\begin{proposition}[Pure wedge jets and mixed-lift criterion; conditional on the actual CII presentation]
\label{prop:top-cii-mixed}
Put $a=2r$, $b=2q$, $k=2a$ and $j_0=\max(0,k-b)$. In the actual
wedge realization, the span of the values and spatial derivatives of
$\Phi$ through order $l$ at $o$ is
\[
 T_l=\bigoplus_{j\ge\max(j_0,a-l)}
       \Lambda^jE^*\otimes\Lambda^{k-j}F^*,
\]
where $j\le a$. Consequently the pure coefficient top-slot space
is precisely $\Lambda^{4r}F$; the greatest possible order of vanishing
of a nonzero pure coefficient is $\min(2r,2d)$.

Let $\mathcal{D}$ be the actual moment ring, $\mathcal{N}$ its normalization, and $\mathfrak j\subset \mathcal{D}$
the ideal generated by the linear isotropy moment components. Let
$P_x$ denote the reduced degree-$r$ polynomial of squared nonzero
eigenvalues in the CII presentation, and put
$e=P_x(0)$, $\Delta=e\,\operatorname{disc}(P_x)$. For $F_0\in \mathcal{N}_p$,
$p\ge1$, one has
\[
 F_0\in L_o^p\otimes\C\quad\Longleftrightarrow\quad
 eF_0\in J_p=(\mathfrak j^p:\Delta^\infty)\subset \mathcal{D}.
\]
In particular, with $H=\mathcal{N}_a/\mathcal{D}_a$ and $a=2r$, the kernel of the map
\[
 H\longrightarrow \mathcal{D}_{2a}/(e\mathcal{D}_a+(J_a)_{2a}),\qquad
 [F_0]\longmapsto[eF_0]
\]
is the image of $L_o^a\otimes\C$ in $H$. Its $G$-span is $H$ if and only
if $W^a\otimes\C=\mathcal{N}_a$. A failure is thus sufficient for a negative
answer; success in this degree alone does not establish the all-degree
spanning property.
\end{proposition}
\begin{proof}
At the basepoint the columns of the wedge are those of
$\operatorname{diag}(1_E,C)$, with arbitrary $C:E\to F$ after
complexification. They span the exterior block with $E$-count $a$.
An off-diagonal spatial infinitesimal action changes that count by
one, so derivatives through $l$ have the displayed lower bound on
$j$. Conversely, in an elementary wedge in the block with count $j$
choose $a$ of its $k-j$ vectors in $F^*$ as columns of $C$. Choose
an off-diagonal symplectic infinitesimal transformation sending the
missing $a-j$ vectors in $E^*$ to the remaining $F^*$ vectors. The
opposite block is determined by symplecticity but imposes no further
condition on the chosen block. In order $a-j$ the component with
minimal $E$-count is the desired elementary wedge with nonzero
coefficient $\pm(a-j)!$. All other components have larger count and
are already spanned by induction. This proves the formula and its
annihilator assertion. In particular, when $2\le d<r$ there are no
nonzero pure coefficients in the top slot, but actual Noether
corrections can in principle cancel the lower jets.

The ideal $\mathfrak j$ is prime: setting the linear isotropy coordinates to
zero cuts out the tangent linear space, which is contained in $Y$,
so $\mathcal{D}/\mathfrak j=\C[\mathfrak p]$. The actual CII relations give $e\mathcal{N}\subset \mathcal{D}$.
On $\Delta\ne0$ one has $\mathcal{D}_\Delta=\mathcal{N}_\Delta$ and the moment matrices
are semisimple, by the squarefree annihilator $xP_x(x^2)=0$. After
ordering the nonzero squared eigenvalues and choosing their square
roots by a finite etale cover, spectral projectors give an algebraic
isomorphism of the ordered open with the parameter space times
$G/(GL_2^r\times\operatorname{Sp}(d)_\C)$: the eigenspaces are paired
symplectically, and the zero eigenspace is symplectic. The inverse
assigns to such a decomposition the operator with the prescribed
scalar values. This is the actual reduced image on the open, not a
marked family with a different tangent normal space. Smoothness
therefore descends, and the tangent linear space is regularly embedded
on this open. The associated graded of its ideal is the symmetric
algebra of the conormal bundle over the domain $\C[\mathfrak p]_\Delta$.
Each homogeneous piece is torsion-free. Multiplication by a function
outside $\mathfrak j_\Delta$ cannot kill a nonzero leading class. Hence every
$\mathfrak j_\Delta^p$ is $\mathfrak j_\Delta$-primary, and its contraction to $\mathcal{D}$ is both
the symbolic power $\mathfrak j^{(p)}$ and $(\mathfrak j^p:\Delta^\infty)$.

At a regular tangent point $x$ the moment differential is
$(Y,Z)\mapsto[Y,x]+Z$ with $Y,Z\in\mathfrak p$. Its rank is
$2\dim\mathfrak p-r=\dim Y$, since the kernel of the bracket map on
$\mathfrak p$ is the Cartan subspace. Modulo the tangent linear
space this is the surjective normal differential from spatial
variables. The conormal map is injective, as are its symmetric
powers. The exact order along the tangent space at its generic point
therefore equals the spatial jet order of the pullback. Lower Taylor
coefficients are polynomials in the fibre variable, so generic
vanishing is equivalent to their vanishing identically. Since $e$ is
a unit at the generic tangent point, multiplication by it does not
change the order. The symbolic-power criterion follows. Taking the
quotient by $e\mathcal{D}_p$ allows precisely the actual Noether corrections;
for $p=a$ this proves the asserted kernel description. Equal rank
already puts $\mathcal{D}_a$ in the top-slot span, giving the final equivalence.
\end{proof}
The residual homogeneous ideal test above is not needed for the
following final result. In particular, the absence of a pure wedge
coefficient in the local top slot alone would not prove it.

\begin{theorem}[Complete CII top-slot classification]\label{thm:mr147-cii-top}
On the standard compact simply connected CII space, let $r=\min(p,q)$,
$d=|p-q|$, $a=2r$, and $m=4r+2d$. Then
\[
 W_o^k=\K^k\quad\text{for every }k\ge0
 \quad\Longleftrightarrow\quad d\le1\ \text{or}\ d\ge r.
\]
If $2\le d<r$, the first failure degree is $a$;
$L_o^a\subsetneq \mathcal{D}_a$, $W_o^a=\mathcal{D}_a$, and
\[
 (\K^a/W_o^a)_{\C}\simeq\bigoplus_{j=2}^{d}P_{2j}(\C^m),
 \qquad
 \dim_{\R}(\K^a/W_o^a)=\binom{m}{2d}-\binom{m}{2}.
\]
Here $P_{2j}$ is the kernel of symplectic contraction on
$\Lambda^{2j}\C^m$. No assertion for the full higher-degree
negative quotients is made.
\end{theorem}
\begin{proof}
The exhaustive CII algebra and real wedge model are those of
Theorem~\ref{thm:mr147-classical-core}. The equal-rank moment-cone
argument proves the result for $d\le1$, and the evaluation-image
argument of Proposition~\ref{prop:top-cii} proves it for $d\ge r$:
one and the same quaternionic $r$-plane in the kernel of a generic
moment accommodates both the isotropy moment and the volume
coefficient. Thus this proof does not multiply top-slot tensors at
different basepoints or assume full coefficient incidence.

Suppose $2\le d<r$. In $V=E\oplus F$ split the quaternionic
spaces into an active pair of ranks $(d,2d)$ and a frozen pair of
ranks $(r-d,r-d)$. Their direct-sum orbit is the actual totally
geodesic product of the corresponding Grassmannians. Its block
moment is $x_a\oplus x_f$, and the actual column wedge restricts,
up to a fixed permutation sign, to $\Phi_a\wedge\Phi_f$, of
bidegree $(2d,2(r-d))$. Every degree-$a$ top-slot tensor can be
written $Q+\langle v,\Phi\rangle$ by exhaustion. Apply the
mixed-degree restriction lemma \ref{lem:r138-product-jet}, fixing
a full-rank tangent momentum in the frozen factor. Since $2d<a$,
the active component vanishes identically:
\[
 Q_{2d,2(r-d)}(x_a,x_f)+\langle v,\Phi_a\wedge\Phi_f\rangle=0.
\]
This handles arbitrary Noether corrections. In the active
$6d$-dimensional complex symplectic space take $2d-2$ complete
Darboux pairs of frame columns, with Gram scalars in equal pairs;
on four unused orthogonal Darboux planes use the four columns
$e_A,e_B+t f_A,e_C,e_D+t f_C$, and on the second branch
$-e_A,e_B-t f_A,e_C,e_D+t f_C$. For nonzero generic $t$ the
skew Gram has paired nonzero eigenvalues, so the doubled spectrum
is in the actual CII moment family. The Pfaffian Cauchy--Binet
identity of Proposition~\ref{prop:r127a-cii-direct} identifies the
physical volume with the oriented frame wedge with the same sign
convention. At $t=0$ the symmetric Grams coincide, while the volumes
are opposite and the frame plane has radical dimension four.
Subtracting the two limiting identities annihilates the active
radical-four volume wedged with the frozen volume. Symplectic
transitivity on planes of fixed dimension and radical gives every
active radical-four volume line. There is no division at the
singular limit.

Compact isotropy rotations preserve the local top slot, and the
resulting coefficient identities extend polynomially to complex
isotropy. For a full $4r$-plane with radical four, its symplectic
orthogonal $2d$-plane has radical four as well. In the irreducible
orbit of these orthogonals there is a dense open with injective
projections to both $E,F$ and nondegenerate projected forms:
for nonemptiness take the graph between two symplectic $2d$-planes
of a map antisymplectic on two Darboux planes and symplectic on the
others. On this open choose the active $E_a$ to be the projected
plane and extend the projected $F$-plane to a symplectic $4d$-plane.
The frozen complement is then exactly of the required rank. Thus
the annihilation extends to all radical-four volume lines by
closedness. The signed exterior calculation in
\suppref{S59, S60} identifies their span
with $\ker C^{2r-1}$, where $C$ is symplectic contraction. The
polynomial contraction identity of the normalized CII presentation
therefore returns the remaining coefficient function to $\mathcal{D}_a$.
This proves $L_o^a\subset \mathcal{D}_a$. The inclusion is strict: a power
of a nonzero tangent linear moment has nonzero value at $o$.
By $G$-stability of $\mathcal{D}_a$ and equal-rank moment-cone spanning,
$W_o^a=\mathcal{D}_a$.

The independently proved degree-$a$ primitive quotient in
\suppref{S60} is exactly the multiplicity-one sum of
$P_{2j}$ for $2\le j\le d$ in this range: the contraction removes
the scalar and second exterior components, and the actual two-branch
orientation difference has nonzero projection to each remaining
primitive summand (the Johnson contraction matrix calculation).
There is no additional kernel by complete reducibility. Its dimension
telescopes using $\dim P_{2j}=\binom m{2j}-\binom m{2j-2}$.
The quotient is positive for $d\ge2$. In smaller degrees exhaustion
gives only moment polynomials, and the equal-rank argument spans them.
Real descent follows from the actual real jet kernels. The three
comparisons use the same standard signed CII models \suppref{S61, S62}.
\end{proof}

The other proper-image families require the actual local lifts of their generators, and are not decided by the Noether cone alone. In particular the absence of odd invariants is not used as a sufficient condition in the presence of hidden generators.

\begin{theorem}[First top-slot defect for EIX]\label{thm:eix-topslot-first-defect}
Let $M=U/K$ be the standard simply connected compact symmetric space
of type EIX, with its symmetric metric up to a positive constant.
With the actual intrinsic normalization and low-degree comparison
of Theorem~\ref{thm:r120-eix-vertical} and Proposition~\ref{prop:r122-eix-finite},
one has
\[
 W^j=\K^j_{\R}=\mathcal{D}^j_{\R}\quad(0\leq j<5),\qquad
 L_o^5\subseteq \mathcal{D}^5_{\R},\qquad W^5=\mathcal{D}^5_{\R}
\]
with the constants convention in degree zero. Moreover,
$\K^5_{\R}/W^5$ is the real compact adjoint module of $U$, so its
complexification is the $248$-dimensional adjoint representation of $E_8$.
In particular the first failure of top-slot spanning occurs in degree five.
\end{theorem}
\begin{proof}
We give the argument in the actual compact source of the preceding EIX
normalization theorem. The product restriction and mixed-jet argument
use the compact root model and quintic calculation detailed in
\suppref{S91, S92, S93, S94, S95}.

The low-degree comparison and the grading give
$\K^j_{\R}=\mathcal{D}^j_{\R}$ for $j<5$ and
\[
 \K^5_{\R}=\mathcal{D}^5_{\R}+\{\langle v,\Phi\rangle:v\in\uf\},\qquad
 \Phi([g,x])=\Ad_g\operatorname{grad} f_6(x)
\]
where $f_6$ is the genuine real nonradial isotropy-invariant sextic,
chosen using the common compact invariant metric. Indeed, the comparison $D'_j=\mathcal{N}_j$ for $j\leq5$, with
$D'=\mathcal{D}[P_5]$, implies that the degree-five generator does not
contribute below degree five, and contributes only through its linear
span in degree five. The real form follows by conjugation, since the
actual moment components and the primitive gradient can be chosen real.
A nonzero change of scale and the addition of a radial sextic change
neither the generated space nor its quotient by ordinary moments.
This argument uses only the already proved low-degree comparison, not
$D'=\mathcal{N}$ in every degree.

Use the actual compact root model with roots of squared length two and
involution determined by $\gamma=e_7+e_8$. Set
$\beta=e_2-e_8$. The root algebra perpendicular to $\beta$ and the
compact root $\mathfrak{su}(2)$ for $\beta$ commute, are involution-stable,
and give a totally geodesic immersion of the compact product
$M_1\times S^2$ through $o$, where $M_1$ has type EVII. In this actual
root model the perpendicular subsystem is $E_7$ and the common
$\beta,\gamma$-perpendicular subsystem is $E_6$. One may see the first
claim from the 62 integer and 64 half-roots perpendicular to $\beta$:
the half-roots link the $D_6$ and $A_1$ integer subsystems. The common
perpendicular subsystem has 40 integer and 32 half-roots and rank six.
The involution on the root $\mathfrak{su}(2)$ fixes its Cartan line.
The two restricted tangent algebras form a Lie triple system, giving
the asserted immersion (global injectivity is not required).
The common normalized invariant form restricts to the same normalized
root form on each factor, rather than to two independently scaled raw
Killing forms. With the induced metrics the ambient moment on the
product is therefore exactly $\mu_1+\mu_2$.

The four pairwise perpendicular odd roots
$e_1+e_7,e_1-e_7,e_2+e_8,\beta$ give commuting compact root triples
and a common orthonormal maximal flat. The first three directions
belong to $M_1$ and the fourth belongs to $S^2$. In their coordinates
$t_1,\ldots,t_4$, the restricted Weyl action of EIX contains the signed
permutations and the reflection in $(1,1,1,1)$; the EVII factor has
the signed-permutation action in the first three coordinates.
These are the restricted root directions in the compact model above.
Thus, with the sum over
\emph{ordered} pairs in the middle term,
\[
 f_6|_{\af_{\R}}=A\sum_i t_i^6+B\sum_{i\ne j}t_i^4t_j^2
       +C\sum_{i<j<k}t_i^2t_j^2t_k^2 .
\]
The reflection takes $e_1$ to $(1,-1,-1,-1)/2$, so invariance implies
$64A=4A+12B+4C$, that is, $C=15A-3B$. In particular
$c=4B-2C=10(B-3A)$ is nonzero: its vanishing would make the displayed
polynomial $A(\sum_i t_i^2)^3$, hence radial on the whole tangent space
by compact polar conjugacy. Let $J$ be the real EVII invariant quartic
whose flat restriction is $\frac14\sum_{i=1}^3t_i^4$ and set
$\Psi([g_1,x_1])=\Ad_{g_1}\operatorname{grad}J(x_1)$.
On the product, the component of the transported quintic of bidegree
$(3,2)$ in the two fibre variables belongs to the first Lie factor and is
\[
 \Phi_{3,2}=\|x_2\|^2\bigl(c\Psi+2C\|x_1\|^2\mu_1\bigr).
\]
Indeed the terms of $f_6$ contributing to this component are precisely
$t_4^2(B\sum_{i=1}^3t_i^4+C\sum_{i<j\leq3}t_i^2t_j^2)$,
whereas the fourth gradient component has odd fourth-coordinate degree.
At regular flat points invariant gradients are tangent to the flat.
The formula consequently follows on the flat by differentiation, and
then on the whole product by compact polar conjugacy and continuity,
with its independent fibre scalings and transported moment maps.

The components of $\Psi$ are genuine cubic Killing integrals: invariance
of $J$ gives $[x_1,\operatorname{grad}J(x_1)]=0$ by pairing with the
isotropy Lie algebra, so their transported values are constant along
geodesics. Moreover the equivariant map from the compact simple first
Lie factor $\uf_1$ to $\K^3(M_1)_{\R}/\mathcal{D}^3_{\R}(M_1)$ induced by
$v_1\mapsto\langle v_1,\Psi\rangle$ is injective. If it were zero, pairing
all its components with the linear moment components would express
$\langle\mu_1,\Psi\rangle$ as the pullback of an ambient homogeneous
quartic on $\uf_1$. Compact averaging gives an invariant representative
with the same pullback. The adjoint invariant degrees of $E_7$ imply
that every such quartic is a scalar multiple of the square of the norm.
But Euler's identity gives $4J$, whose flat restriction is
$\sum_{i=1}^3t_i^4$, not radial. The map is thus nonzero, and its kernel
is an ideal of the compact simple Lie algebra, hence zero.

Let $T=Q(\mu)+\langle v,\Phi\rangle\in L_o^5$ with $Q$ an arbitrary
homogeneous ordinary moment polynomial of degree five. Pull back to
the product and select bidegree $(3,2)$. After fixing the second
basepoint and a nonzero second fibre vector, the result on $M_1$ is
\[
 Q_{3,2}(\mu_1,\mu_2)+\|x_2\|^2
       \bigl(c\langle v_1,\Psi\rangle
           +2C\|x_1\|^2\langle v_1,\mu_1\rangle\bigr)
\]
where $v_1$ is the orthogonal projection to $\uf_1$.
This is a cubic Killing tensor on $M_1$: its first and last terms
are ordinary cubic moment polynomials there, and the middle term is
Killing as just proved. Total geodesy preserves the covariant spatial
jets on tangent arguments, the product splitting is parallel, and
the second fibre vector is parallel along the first-factor slice.
It follows from $j_o^4 T=0$ that the cubic has zero spatial third jet.

For clarity, the required smooth finite-type uniqueness follows from
the symbol of the differentiated Killing equation. In bidegree $(k,p)$
of the derivative and tensor variables $x,y$, its homogeneous symbol
is $E=\sum_i y_i\partial_{x_i}$. With the Fischer inner product its
adjoint is $F=\sum_i x_i\partial_{y_i}$ and $[E,F]$ acts by $p-k$.
For $Ef=0$ this gives
$(p-k)\|f\|^2=\|Ff\|^2$, so the symbol is injective for $k>p$.
Ricci commutation expresses the remaining ordered derivatives through
lower ones. The injective symbol at $k=p+1$ therefore expresses all
$(p+1)$st derivatives in the finite list of jets of order at most $p$.
Along any path that list solves a homogeneous linear first-order
system with smooth coefficients. Zero initial data give zero on a
connected manifold. Applying this for $p=3$ shows the displayed cubic
vanishes. Modulo ordinary cubic moment polynomials this gives
$c\|x_2\|^2[\langle v_1,\Psi\rangle]=0$, hence $v_1=0$.
No factorization theorem for arbitrary product Killing tensors has
been used, and no restriction on the choice of the correction $Q$
has been made.

Apply this exclusion also to every isotropy translate of $T$, which
remains in $L_o^5$. The $K$-span of the actual first Lie factor equals
$\uf$: the decomposition under the compact EIX isotropy has the three
pairwise inequivalent irreducible summands of dimensions $133,3,112$.
The first-factor algebra meets the common $E_6$ root algebra and
contains the noncompact root plane for $e_1+e_7$. Its Cartan direction
$\gamma+\beta/2$ is perpendicular to $\beta$ and has nonzero pairing
$3/2$ with $\gamma$, so it has nonzero projection to the isotropy
$\mathfrak{su}(2)$ summand as well. Complete reducibility and
multiplicity one now give the full span. Thus $v$ is perpendicular
to $\uf$ and vanishes. We have proved $L_o^5\subseteq \mathcal{D}^5_{\R}$,
so $W^5\subseteq \mathcal{D}^5_{\R}$ by invariance. The compact EIX pair has
equal isotropy rank, hence Proposition~\ref{prop:top-cone} gives the
reverse inclusion and the assertion in degrees below five.

Finally the equivariant map $\uf\to\K^5_{\R}/\mathcal{D}^5_{\R}$ induced by
$v\mapsto\langle v,\Phi\rangle$ is onto by low-degree exhaustion.
Were it zero, pairing its moment representatives with the linear
moments and averaging would make $\langle\mu,\Phi\rangle=6f_6$ the
pullback of an invariant ambient sextic on $\uf$. The adjoint invariant
degrees of $E_8$ are $2,8,12,14,18,20,24,30$, so every such sextic
is radial, contrary to the actual primitive $f_6$. Simplicity makes
this nonzero adjoint quotient map injective. This proves the exact
real quotient and the minimality of degree five.
\end{proof}

\begin{theorem}[Reduction to the compact irreducible question]\label{thm:top-dual-product}
For connected simply connected globally Riemannian symmetric spaces, top-slot spanning in every degree is invariant under Cartan duality. For the de Rham decomposition it holds if and only if it holds for every nonflat irreducible factor and the entire Euclidean block has dimension different from one.
\end{theorem}
\begin{proof}
Use the normal cotangent coordinates and the local-to-global extension theorem of \cite[\S\S2--4]{MN2026Top}. For duals the Hamiltonians satisfy $H'(X,P)=H(iX,P)$. The substitution $F(X,P)\mapsto F(iX,P/i)$ is complex symplectic, sends $H$ to $-H'$, preserves homogeneous fibre degree and spatial vanishing order, and intertwines the infinitesimal isometry actions by Poisson brackets with linear Killing Hamiltonians. Thus it identifies the complexified top-slot spaces and their generated Lie-algebra submodules. The latter are the spans of the translates by the connected isometry groups. This yields the real spanning equivalence, not just an abstract algebra isomorphism.

The graded tensor-product theorem for the de Rham factors \cite[Theorem 1]{MN2026Top} then proves the product assertion: products of top-slot tensors at individually chosen points vanish to the sum of their orders at the product point. Conversely restrict to one horizontal factor with all other momenta zero. In the graded tensor product this is the projection onto that factor's Killing algebra, independent of the other basepoints because degree-zero factors are constants. A top-slot jet restricts to a top-slot jet at the corresponding point, so surjectivity of that projection gives the converse.

For the flat block $\R^n$ with $n\ge2$, use the positive pairing $-\tfrac12\operatorname{tr}(AB)+b\cdot c$ on $\mathfrak{so}(n)\oplus\R^n$. The momentum at $(x,p)$ has dual vector $(px^t-xp^t,p)$. For independent $x,p$ the skew part has image $\operatorname{span}(x,p)$, so the corresponding affine Killing field has a zero. The generic powers of such momenta already span the Noether tensors by evaluation duality, and the constant-curvature generation theorem exhausts the Killing tensors. On the line they are constant and no nonzero positive-degree tensor is top-slot. The point is vacuous. The flat block must be kept intact: the plane is positive although the line is negative.
\end{proof}
The reduction shows precisely which remaining compact cases are needed for a complete answer to the higher-degree question. It does not apply without further argument to non-simply connected quotients or to general locally symmetric spaces.

\section*{Acknowledgements}
The author used OpenAI's ChatGPT to help explore proof strategies, develop and check computations, and draft and edit parts of the manuscript and its supplementary materials. The author takes responsibility for the mathematical claims and the final text.

\clearpage
\appendix
\section{Electronic proof supplement: evidence guide}
\label{sec:electronic-proof-guide}

This guide identifies the electronic evidence cited in the classification article. The labels S1--S95 are unchanged. The entries are descriptive scientific titles, rather than a second bibliography. The accompanying source index describes the evidence supplied with this version.

The labels S1--S95 are indexed in \texttt{source\_index.tsv} on the arXiv ancillary-files page for this version. The index distinguishes supporting data, scoped excerpts, and comparisons already proved in the article. The item \texttt{proof\_evidence.tar.gz} contains the indexed evidence; paths in the index are relative to its extracted directory. The EIX first-defect transition certificate and its independent character calculation are described in \texttt{eix-first/README.md} inside that archive. The original process logs and superseded drafts are not part of this deposit.
\begin{description}
\item[\textup{[S1]}]\hypertarget{proof-supp-S1}{} \emph{EIX research supplement to this manuscript}. Finite support, partial-parabolic and dual comparisons.

\item[\textup{[S2]}]\hypertarget{proof-supp-S2}{} \emph{Earlier EIX comparisons: stabilizer multiplicity and relative cohomology}. Stabilizer multiplicity and relative cohomology.

\item[\textup{[S3]}]\hypertarget{proof-supp-S3}{} \emph{EIX all-degree generation and complete finite-head comparison}. 29 November 2026.

\item[\textup{[S4]}]\hypertarget{proof-supp-S4}{} \emph{Independent verification of the degree-17 EIX certificate and least-defect argument}. 29 November 2026.

\item[\textup{[S5]}]\hypertarget{proof-supp-S5}{} \emph{Minimal-cone ideal-order identities and Richardson one-point comparison}. 29 November 2026.

\item[\textup{[S6]}]\hypertarget{proof-supp-S6}{} \emph{EI17 direct vanishing certificate by four rational quintic Lie-covariant witnesses}. 29 November 2026.

\item[\textup{[S7]}]\hypertarget{proof-supp-S7}{} \emph{Intrinsic Dynkin--Springer nilfibre and linear Koszul comparison}. 28 November 2026. Sections 2--3 of the intrinsic Dynkin--Springer source.

\item[\textup{[S8]}]\hypertarget{proof-supp-S8}{} \emph{The family \(11000000\) and the last possible first-defect key}. 29 November 2026.

\item[\textup{[S9]}]\hypertarget{proof-supp-S9}{} \emph{Group-type top-slot classification, first defect and finite central forms}. 29 November 2026.

\item[\textup{[S10]}]\hypertarget{proof-supp-S10}{} \emph{Top-slot defect and products in characteristic zero}. 25 November 2026. The two-cone estimate and parity obstruction; the exact first-defect quotient uses Noether generation (S49). Evidence map: \texttt{bindings/S10.md}.

\item[\textup{[S11]}]\hypertarget{proof-supp-S11}{} \emph{Group-type top-slot criterion and first defect}. 29 November 2026. Uses the Noether generation theorem (S49) and the two-cone estimate (S10); see also S9. Evidence map: \texttt{bindings/S11.md}.

\item[\textup{[S12]}]\hypertarget{proof-supp-S12}{} \emph{EIII intrinsic all-degree generation: signed source and symbolic certificates}. 24 November 2026.

\item[\textup{[S13]}]\hypertarget{proof-supp-S13}{} \emph{EIII R4: determinant saturation without upper Hilbert tables}. 24 November 2026. Determinant saturation and local filtration certificates.

\item[\textup{[S14]}]\hypertarget{proof-supp-S14}{} \emph{Algebraic replacement of the EIII chiral head step}. 24 November 2026. The algebraic replacement and its independent source.

\item[\textup{[S15]}]\hypertarget{proof-supp-S15}{} \emph{Marked Springer scheme fibre transfer}. 24 November 2026. Marked Springer source.

\item[\textup{[S16]}]\hypertarget{proof-supp-S16}{} \emph{EIX Levi convergence}. 24 November 2026. Independent Levi comparison.

\item[\textup{[S17]}]\hypertarget{proof-supp-S17}{} \emph{BDI moment image and Hilbert series}. 13 November 2026.

\item[\textup{[S18]}]\hypertarget{proof-supp-S18}{} \emph{EIX signed trace gradients, vertical normalization and adjoint multiplicities}. 24 November 2026.

\item[\textup{[S19]}]\hypertarget{proof-supp-S19}{} \emph{Independent review of the EIX and EVII normalization arguments}. 24 November 2026.

\item[\textup{[S20]}]\hypertarget{proof-supp-S20}{} \emph{EIX local normalization along the $F_4$ branch and $E_7(a_4)$, and the tensor square}. 24 November 2026.

\item[\textup{[S21]}]\hypertarget{proof-supp-S21}{} \emph{Independent review of additional EIX and EVII normalization calculations}. 24 November 2026.

\item[\textup{[S22]}]\hypertarget{proof-supp-S22}{} \emph{EVII normalized zero fibre and supporting calculations}. 24 November 2026.

\item[\textup{[S23]}]\hypertarget{proof-supp-S23}{} \emph{EVII six-sheet global section comparison}. 24 November 2026.

\item[\textup{[S24]}]\hypertarget{proof-supp-S24}{} \emph{EVII shifted-head all-degree comparison}. 24 November 2026.

\item[\textup{[S25]}]\hypertarget{proof-supp-S25}{} \emph{EVII all-degree generation and the 134-dimensional generator head}. 24 November 2026.

\item[\textup{[S26]}]\hypertarget{proof-supp-S26}{} \emph{Finite primitive generator criterion from Springer--Koszul cohomology}. 24 November 2026.

\item[\textup{[S27]}]\hypertarget{proof-supp-S27}{} \emph{CII direct signed compact pullback}. 24 November 2026. Independent compact pullback argument; not a general quotient theorem.

\item[\textup{[S28]}]\hypertarget{proof-supp-S28}{} \emph{Corrected graph differential and 427 remaining possible keys}. 24 November 2026.

\item[\textup{[S29]}]\hypertarget{proof-supp-S29}{} \emph{Three all-degree types and 376 necessary first-defect keys}. 24 November 2026.

\item[\textup{[S30]}]\hypertarget{proof-supp-S30}{} \emph{Absolute moment-head certificates for the EIX normalization}.

\item[\textup{[S31]}]\hypertarget{proof-supp-S31}{} \emph{Intrinsic EIII all-degree proof: five-parabolic trace--Koszul bound and exact character tables}. 22--24 November 2026.

\item[\textup{[S32]}]\hypertarget{proof-supp-S32}{} \emph{Six absolute moment-head zeros and the $A_4+A_2$ finite Koszul bound}. 25 November 2026.

\item[\textup{[S33]}]\hypertarget{proof-supp-S33}{} \emph{DIII R8: universal ordered base change and a short divisor proof}. 25 November 2026. Additional conditional comparison; not needed to enlarge the accepted DIII scope.

\item[\textup{[S34]}]\hypertarget{proof-supp-S34}{} \emph{DIII R7: ordered parabolic deformation and an independent all-degree normality proof}. 25 November 2026. Reduced signed normality and ordered linear base changes, with [S57].

\item[\textup{[S35]}]\hypertarget{proof-supp-S35}{} \emph{FII quadratic top-slot and primitive image}. 25 November 2026.

\item[\textup{[S36]}]\hypertarget{proof-supp-S36}{} \emph{Same-moment quadratic criterion and EIX negative comparison}. 25 November 2026.

\item[\textup{[S37]}]\hypertarget{proof-supp-S37}{} \emph{EIII central cubic top-slot comparison}. 25 November 2026.

\item[\textup{[S38]}]\hypertarget{proof-supp-S38}{} \emph{EVII central cubic and top-slot comparison}. 25 November 2026.

\item[\textup{[S39]}]\hypertarget{proof-supp-S39}{} \emph{Central isotropy cubic and mixed top-slot lift}. Internal proof in the article: the proposition "Hermitian adjoint cubic extension" and the lemma "Evaluation and mixed lifts". No separate supplement is required for this comparison.

\item[\textup{[S40]}]\hypertarget{proof-supp-S40}{} \emph{EIX: complete remaining beta moment-head certificates and absolute-to-local transfer}.

\item[\textup{[S41]}]\hypertarget{proof-supp-S41}{} \emph{Five high-weight types by exact raw marked support}. 25 November 2026.

\item[\textup{[S42]}]\hypertarget{proof-supp-S42}{} \emph{Absolute head return of genuine Cartan products}. 25 November 2026.

\item[\textup{[S43]}]\hypertarget{proof-supp-S43}{} \emph{Absolute head 287, first-defect 231 and reduced-curve criterion}. 25 November 2026.

\item[\textup{[S44]}]\hypertarget{proof-supp-S44}{} \emph{Marked stable division, absolute head 273 and first-defect 228}. 25 November 2026.

\item[\textup{[S45]}]\hypertarget{proof-supp-S45}{} \emph{Detached boundary, absolute head 271 and first-defect 228}. 25 November 2026.

\item[\textup{[S46]}]\hypertarget{proof-supp-S46}{} \emph{Next-layer head comparison: 270 absolute and 228 first-defect keys}. 25 November 2026.

\item[\textup{[S47]}]\hypertarget{proof-supp-S47}{} \emph{Two-prime lifting: 269 absolute and 227 first-defect keys}. 25 November 2026.

\item[\textup{[S48]}]\hypertarget{proof-supp-S48}{} \emph{Actual DIII zero-fibre split criterion}. 25 November 2026. Zero-fibre split criterion in the stated DIII scope, [S57].

\item[\textup{[S49]}]\hypertarget{proof-supp-S49}{} \emph{All-rank Killing tensors and finite quotients}. 16 November 2026. Theorem 2.6, pp. 4--9; all-degree Noether exhaustion.

\item[\textup{[S50]}]\hypertarget{proof-supp-S50}{} \emph{All-degree classification of the seven classical families}. 25 November 2026.

\item[\textup{[S51]}]\hypertarget{proof-supp-S51}{} \emph{AI all-degree classification: R6 scope and proof comparison}. 25 November 2026.

\item[\textup{[S52]}]\hypertarget{proof-supp-S52}{} \emph{AII all-degree classification: R4 and R12 scope}. 25 November 2026.

\item[\textup{[S53]}]\hypertarget{proof-supp-S53}{} \emph{AIII all-degree classification: R7 scope}. 25 November 2026.

\item[\textup{[S54]}]\hypertarget{proof-supp-S54}{} \emph{BDI all-degree classification: extended R4 (B) scope}. 25 November 2026.

\item[\textup{[S55]}]\hypertarget{proof-supp-S55}{} \emph{CI all-degree classification: R7 and R7B scope}. 25 November 2026.

\item[\textup{[S56]}]\hypertarget{proof-supp-S56}{} \emph{CII all-degree classification: signed frame and compact realization}. 25 November 2026.

\item[\textup{[S57]}]\hypertarget{proof-supp-S57}{} \emph{DIII all-degree classification: R33 scope}. 25 November 2026.

\item[\textup{[S58]}]\hypertarget{proof-supp-S58}{} \emph{Real forms, global forms and low-rank models}. 25 November 2026.

\item[\textup{[S59]}]\hypertarget{proof-supp-S59}{} \emph{CII product restriction excludes all mixed lifts}. 25 November 2026.

\item[\textup{[S60]}]\hypertarget{proof-supp-S60}{} \emph{Johnson contraction and all-degree primitive defect}. 14 November 2026.

\item[\textup{[S61]}]\hypertarget{proof-supp-S61}{} \emph{CII top-slot classification: family comparison}. 26 November 2026.

\item[\textup{[S62]}]\hypertarget{proof-supp-S62}{} \emph{CII top-slot classification: final scope}. 26 November 2026.

\item[\textup{[S63]}]\hypertarget{proof-supp-S63}{} \emph{EIX finite head comparison A/D/E}. 26 November 2026.

\item[\textup{[S64]}]\hypertarget{proof-supp-S64}{} \emph{EIX finite certificate comparisons (C29, F30, D40, D41)}. 26 November 2026.

\item[\textup{[S65]}]\hypertarget{proof-supp-S65}{} \emph{EIX four omega-five absolute and first-defect exclusions}. 26 November 2026.

\item[\textup{[S66]}]\hypertarget{proof-supp-S66}{} \emph{EIX degree-35 and degree-38 comparisons}. 26 November 2026.

\item[\textup{[S67]}]\hypertarget{proof-supp-S67}{} \emph{AI all-degree classification}. 14 November 2026. In the scope of [S51].

\item[\textup{[S68]}]\hypertarget{proof-supp-S68}{} \emph{AII all-degree classification}. 13 November 2026. Reduced-ring core, [S52].

\item[\textup{[S69]}]\hypertarget{proof-supp-S69}{} \emph{Smooth reached locus and rigorous fpqc descent}. 13 November 2026. Descent repair, [S52].

\item[\textup{[S70]}]\hypertarget{proof-supp-S70}{} \emph{CI full-family all-degree proof}. 13 November 2026. In the scope of [S55].

\item[\textup{[S71]}]\hypertarget{proof-supp-S71}{} \emph{Symplectic nilpotent parity source and proof scope}. 13 November 2026. Parity and proof scope, [S55].

\item[\textup{[S72]}]\hypertarget{proof-supp-S72}{} \emph{Uniform polynomial section of the spectral quotient}. 13 November 2026. Reached-origin scope, [S57].

\item[\textup{[S73]}]\hypertarget{proof-supp-S73}{} \emph{Unlocalized arbitrary-label comparison and physical all-degree proof}. 25 November 2026. Generic comparison and signed R33 parent, [S57].

\item[\textup{[S74]}]\hypertarget{proof-supp-S74}{} \emph{Support radical and all-degree classification}. 13 November 2026. Extended R4 (B), not the shorter R4 (A); see [S54].

\item[\textup{[S75]}]\hypertarget{proof-supp-S75}{} \emph{EII and EVI root binding and normality of the actual images}. 26 November 2026. Actual normal images of dimensions 76 and 124, not the 130-dimensional EVI closure.

\item[\textup{[S76]}]\hypertarget{proof-supp-S76}{} \emph{Proper incidence, actual mirrors and direct compact descent}. 26 November 2026. Primary incidence and compact-descent argument; [S83] is the independent review.

\item[\textup{[S77]}]\hypertarget{proof-supp-S77}{} \emph{EII Weyl lifts and fixed-torus components}. 26 November 2026. Actual EII family input.

\item[\textup{[S78]}]\hypertarget{proof-supp-S78}{} \emph{EVI residual mirror witnesses}. 26 November 2026. Actual EVI family input.

\item[\textup{[S79]}]\hypertarget{proof-supp-S79}{} \emph{EIX degree-36 and degree-37 first-defect comparisons}. 26 November 2026.

\item[\textup{[S80]}]\hypertarget{proof-supp-S80}{} \emph{EIX degree-36 first-defect and mixed degree-31 comparisons}. 26 November 2026.

\item[\textup{[S81]}]\hypertarget{proof-supp-S81}{} \emph{EIX ordinary-moment degree-28 and degree-37 comparisons}. 26 November 2026.

\item[\textup{[S82]}]\hypertarget{proof-supp-S82}{} \emph{EIX degree-23 and degree-24 ordinary-moment surjections}. 26 November 2026.

\item[\textup{[S83]}]\hypertarget{proof-supp-S83}{} \emph{EII and EVI: independent proof of incidence, mirror coverage and compact descent}. 26 November 2026. Independent review using the same-pair normality input and actual root witnesses. Evidence map: \texttt{bindings/S83.md}.

\item[\textup{[S84]}]\hypertarget{proof-supp-S84}{} \emph{EII: family-specific compact descent}. 26 November 2026. EII family statement, not an additional independent common proof. Evidence map: \texttt{bindings/S84.md}.

\item[\textup{[S85]}]\hypertarget{proof-supp-S85}{} \emph{EVI: family-specific descent for the small image}. 26 November 2026. EVI family statement, not an additional independent common proof. Evidence map: \texttt{bindings/S85.md}.

\item[\textup{[S86]}]\hypertarget{proof-supp-S86}{} \emph{EII and EVI: precise family scopes and shared proof dependencies}. 26 November 2026. Only EII and EVI; neither arbitrary metrics nor arbitrary quotient forms. Evidence map: \texttt{bindings/S86.md}.

\item[\textup{[S87]}]\hypertarget{proof-supp-S87}{} \emph{Degree-36 omega-four ordinary moment factor}. 27 November 2026.

\item[\textup{[S88]}]\hypertarget{proof-supp-S88}{} \emph{EIX finite absolute and first-defect comparisons}. 27 November 2026.

\item[\textup{[S89]}]\hypertarget{proof-supp-S89}{} \emph{EIX degree-39 first-defect comparison}. 27 November 2026.

\item[\textup{[S90]}]\hypertarget{proof-supp-S90}{} \emph{Independent comparison of the first-defect support in MR163}. 27 November 2026.

\item[\textup{[S91]}]\hypertarget{proof-supp-S91}{} \emph{EIX top-slot comparison: R12}.

\item[\textup{[S92]}]\hypertarget{proof-supp-S92}{} \emph{EIX mixed quintic top-slot proof: F}.

\item[\textup{[S93]}]\hypertarget{proof-supp-S93}{} \emph{EIX independent R12/F review, including A--C}. 27 November 2026. Independent source, not a second primary proof.

\item[\textup{[S94]}]\hypertarget{proof-supp-S94}{} \emph{EIX top-slot scope and source comparison}. 27 November 2026. Sections 2--3 of the relevant record.

\item[\textup{[S95]}]\hypertarget{proof-supp-S95}{} \emph{EIX top-slot classification: row-22 source binding}. 27 November 2026. EIX family scope only.
\end{description}
\end{document}